\documentclass[11pt,a4paper]{amsart}
\usepackage[foot]{amsaddr}

\usepackage[latin1]{inputenc}

\usepackage{color}

\usepackage{hyperref}

\hypersetup{colorlinks=true}

\usepackage{amsmath,amsfonts,amsthm,amssymb,mathtools} 
\usepackage[margin=2cm,bottom=3cm,top=2cm,footskip=1.5cm]{geometry}

 \newcommand\R{{\mathbb R}}
\newcommand\Z{{\mathbb Z}} \newtheorem{thm}{Theorem}

\newtheorem{rmq}{Remark}[section] \newtheorem{lemma}{Lemma} %
\newtheorem{cor}{Corollary} \newtheorem{prop}{Proposition}

\newcommand\E{{\mathcal{E}}}

\newcommand{\dd}{\,\mathrm d}
\newcommand{\Ai}{\operatorname{Ai}}

\DeclareMathOperator{\supp}{supp}
\DeclareMathOperator{\dist}{dist}
\newcommand{\Fh}{\mathcal F_h}
\newcommand{\G}{\mathcal G}
\newcommand{\lgam}{\lambda_\gamma}
\newcommand{\mug}{\mu_\gamma}
\newcommand{\dg}{\delta_\gamma}
\newcommand{\kap}{\varkappa_n}
\newcommand{\sU}{\mathsf U}
\newcommand{\sY}{\mathsf Y}
\newcommand{\sD}{\mathsf D}
\newcommand{\sK}{\mathsf K}

\newcommand{\sS}{\mathcal S}
\newcommand{\sm}{\mathsf p}
\newcommand{\fu}{\mathfrak u}
\newcommand{\thst}{\vartheta_*}
\newcommand{\Pgl}{\Pi_{h,\mathrm{gl}}}
\newcommand{\lt}{\ell^2}

\newcommand{\dXX}{d_{\scriptscriptstyle X,X'}}
\begin{document}

\title{Sharp spectral projector estimates on the ball and bilinear restriction estimates}

\author{Oana Ivanovici${}^{1}$}
\address{${}^{1}$Sorbonne Universit\'e, CNRS, LJLL, F-75005 Paris, France}
\email{oana.ivanovici@math.cnrs.fr}

\author{Fabrice Planchon$^{2,3}$}
\address{$^{2}$Sorbonne Universit\'e, CNRS, IMJ-PRG, F-75005 Paris, France}
\address{$^{3}$Institut universitaire de France (IUF), France}
\email{fabrice.planchon@sorbonne-universite.fr}

\thanks{
   The authors were partially supported by ERC grant ANADEL 757 996.}

\begin{abstract}
We prove the bounds conjectured by Smith and Sogge for Dirichlet spectral projectors on the unit ball and in the isotropic Friedlander model on a half-space in every dimension $n\geq3$. We obtain the $L^2\to L^p$ bound $h^{-(3n-2)/(6n+4)}$, without logarithmic loss, for semi-classical spectral projectors of width $h$ at the exponent $p=\frac{6n+4}{3n-4}$ where the two conjectured bounds coincide. The other exponents follow by interpolation. The proof in the glancing region uses only eigenmodes, which are related to Airy functions in both geometries, and suitable bilinear estimates. In dimension three, $L^2$ bilinear estimates relying on transversality suffice, since $p>4$.

In higher dimensions we prove a bilinear estimate of independent interest for two transversal families of waves, with possibly different phases within each family. It holds for every $q>(d+3)/(d+1)$, $d=n-2$, uniformly in the number of phases. In particular, it gives a proof of Tao's bilinear restriction estimate for the paraboloid in the full open range, without induction on scales or a wave packet decomposition.
\end{abstract}

\maketitle

\section{Introduction and main results}\label{sec:intro}

Let $\Omega$ be a smooth compact Riemannian manifold with boundary, of dimension $n\ge2$, and let $-\Delta_D$ be its Dirichlet Laplacian. For $\tau_0>0$, $C_*>0$ and $0<h\le h_0$, let $\Pi_h$ be the spectral projector of $h\sqrt{-\Delta_D}$ on $[\tau_0-C_*h,\tau_0+C_*h]$. Its range is spanned by the eigenfunctions whose frequencies lie in an interval of fixed width around $\tau_0/h$, and we would like to know how much such combinations of eigenfunctions can concentrate. This is what the norms $\|\Pi_h\|_{L^2\to L^{\tilde p}}$ measure. On manifolds with boundary, spectral cluster estimates were obtained in a seminal work by Smith and Sogge~\cite{SS}. They proved the full range of estimates on surfaces and, in higher dimensions, estimates for $\tilde p\ge5$ if $n=3$ and $\tilde p\ge4$ if $n\ge4$. For general $\tilde p$ they conjectured~\cite{SS} the bound $\|\Pi_h\|_{L^2\to L^{\tilde p}}\lesssim h^{-\sigma(\tilde p)}$ with
\begin{equation}\label{eq:SS}
 \sigma(\tilde p)=\max\Bigl\{\Bigl(\frac23+\frac{n-2}2\Bigr)\Bigl(\frac12-\frac1{\tilde p}\Bigr),\ n\Bigl(\frac12-\frac1{\tilde p}\Bigr)-\frac12\Bigr\},\qquad 2\le\tilde p\le\infty .
\end{equation}
Smith and Sogge~\cite{SS} reflect the metric across the boundary and use estimates for metrics of low regularity. In their work and in the proof of the Strichartz estimates in~\cite{BSS-Strichartz}, the time intervals become shorter as the angle with the boundary decreases. Near tangency, summing the estimates over these intervals may lead to a loss (see the discussion in~\cite{ILP,ILLP}).

Near a strictly convex boundary these losses concern the glancing region, where the rays are tangent to the boundary or travel along it with many reflections. The counterexamples to Strichartz estimates in~\cite{doi,doi2} exploited this geometry by propagating a cusp singularity along the boundary. For the wave equation in the so-called Friedlander model~\cite{Friedlander}, the parametrix of~\cite{ILP} provided a dispersion estimate which is uniform in the distance from the source to the boundary, with a sharp loss of $1/4$ in the exponent of $h/t$, and this in the presence of an arbitrarily large number of caustics. These results were later extended to the general strictly convex case, see~\cite{ILLP}, and the two-dimensional model was analysed further in~\cite{ILP-Strichartz,ILP2}. In this paper we would like to estimate $\Pi_h$ in every dimension $n\ge3$, and we do this at the exponent where the two expressions in~\eqref{eq:SS} coincide,
\begin{equation}\label{eq:exponents}
 p=p_n=\frac{6n+4}{3n-4},\qquad \sigma_n=\sigma(p_n)=\frac{3n-2}{6n+4},\qquad \kap=\frac1{3n+2},
\end{equation}
so that $\frac12-\frac1p=3\kap$ and $\sigma_n=3n\kap-\frac12$.
We consider two different geometries, the isotropic Friedlander model on a half-space and the unit ball, and in both cases we get the upper bound $h^{-\sigma_n}$, without logarithmic loss. In particular, this means $p_3=22/5$ and $\sigma_3=7/22$, while the critical exponent on compact three-dimensional manifolds without boundary is $4$~\cite{Sogge}.

We may guess the exponent $p_n$ by comparing two different cases: first, in Euclidean space, the spectral projector of $\sqrt{-\Delta}$ onto $[h^{-1}-1,h^{-1}+1]$, applied to a Dirac mass at the origin, yields a function of size $h^{-(n-1)}$ on a ball of radius $h$, with an $L^2$ norm comparable to $h^{-(n-1)/2}$, and the ratio of its $L^p$ and $L^2$ norms is at least $c h^{-(n(\frac12-\frac1p)-\frac12)}$. Second, let $d=n-2$: if we take a gallery mode near the boundary, which is concentrated at distance $O(h^{2/3})$ from the boundary, and combine it with a tangential wave packet, of unit length and of width $h^{1/2}$ in the $d$ boundary directions normal to its propagation, we get a function of $L^2$ norm one concentrated on a set of volume $h^{\frac23+\frac{d}2}$, for which the ratio is at least $c h^{-(\frac23+\frac{d}2)(\frac12-\frac1p)}$. These two exponents coincide when $p=p_n$, while the second one is larger when $p<p_n$.
For concentration near the boundary, we refer to Grieser's thesis
for the disc~\cite{Gr} and~\cite{NG} for the three-dimensional
ball. We give a rigorous construction of the second example
on the ball in every dimension $n\ge3$ in
Remark~\ref{rem:sharpness}.

After completing this paper, we learned of two independent works carried out in parallel with ours. For the isotropic Friedlander model in dimension $n\ge3$, Masserini~\cite[Theorem~1.2]{Mas} proves~\eqref{eq:SS} for a smoothed spectral projector, with an additional factor $h^{-\varepsilon}$ for every $\varepsilon>0$ when $2\le\tilde p\le p_n$. His proof uses the Airy--Poisson formula introduced in~\cite{ILP-Schwartz} (see also~\cite[Appendix~A.3]{ILP2}) and differs significantly from ours.
On the unit ball in dimension $n\ge3$, Guo, Miao, Song, Zhang and Zheng~\cite{GMSZZ} prove~\eqref{eq:SS} for spectral projectors. Their proof shares some features with ours and relies not only on the explicit form of the eigenfunctions on the ball but also on a Fourier integral representation of spherical harmonics on $S^{n-1}$.
\subsection{The two models and the main result}
Let $n\ge3$, recall $d=n-2$.
For small $h>0$ we consider, depending on the underlying geometry, the semi-classical Dirichlet Laplacian
\begin{equation}\label{eq:model}
 P_h=\begin{cases}
 -h^2\Delta_F=-h^2\partial_x^2-(1+x)h^2\Delta_y&\text{on }\Omega_n=\{(x,y):x>0,\ y\in\R^{n-1}\},\\
 -h^2\Delta&\text{on }B^n=\{z\in\R^n:|z|<1\}\,,
 \end{cases}
\end{equation}
with Lebesgue measure in both cases. Note that the first one is the Friedlander model of~\cite{ILP,ILP-Strichartz}.
Let us recall where it comes from: near a point of a strictly convex boundary we may take boundary normal coordinates $(x,y)$, and after conjugation by a nonvanishing factor, the Laplacian reads $\partial_x^2+R(x,y,\partial_y)$, up to terms of lower order, and strict convexity means that the principal symbol of $-\partial_xR(0,y,\partial_y)$ is positive for $\eta\ne0$. Assuming that the principal parts of $\partial_xR(0,0,\partial_y)$ and $R(0,0,\partial_y)$ are proportional, we obtain the model if we freeze the tangential coefficients at $y=0$, keep the constant and linear terms in $x$, and normalise the tangential part to $(1+x)\Delta_y$ \cite[Section~2]{ILLP}. On the other hand, the unit ball is the simplest bounded strictly convex domain. Like in the Friedlander model, the normal modes are given by one-dimensional equations, here because of the rotational symmetry, but the normal coefficient is no longer affine in the distance to the boundary, and the tangential frequencies are discrete.

The main difficulty in proving spectral cluster estimates in the
presence of a strictly convex boundary comes from rays hitting the
boundary at small angles. A useful feature of both models is that
we may localise in the angle of incidence by means of orthogonal
spectral projectors. Indeed, separation of variables allows us to
localise simultaneously in $\tau$, the spectral
variable of $\sqrt{P_h}$, and in the tangential frequency $\rho$
(Sections~\ref{sec:modes} and~\ref{sec:ball-modes}).
In the Friedlander model we set $\rho=|\eta|$, where $\eta$ is the
Fourier variable dual to $y$ under the semi-classical Fourier
transform $\Fh f(\eta)=(2\pi h)^{-(n-1)/2}
\int e^{-iy\cdot\eta/h}f(y)\dd y$.
On the ball we expand in spherical harmonics and set
$\rho=h(\ell+\frac d2)$ for harmonics of degree $\ell$.
This choice simplifies the radial equation and differs
from the usual tangential frequency $h\sqrt{\ell(\ell+d)}$
by a lower order term. In both models we associate with each
 mode the parameter
\begin{equation}\label{eq:defect}
 \alpha=\frac{\tau^2}{\rho^2}-1>0\,.
\end{equation}
At the level of geometric optics, $\sqrt\alpha$ is the tangent
of the angle of incidence of a ray, measured from the tangent plane to the boundary. We shall refer to the modes with
$\alpha\le\alpha_{\max}$ as glancing modes, for some small $\alpha_{\max}>0$ depending only on $n$, to be chosen later. For an interval $I\subset(0,\infty)$ we denote by $\Pi_h(I)=\mathbf 1_I(\sqrt{P_h})$ the full spectral projector
and by $\Pgl(I)$ the orthogonal projector onto the modes such that
\begin{equation}\label{eq:band}
 \tau\in I,\qquad 0<\alpha\le\alpha_{\max}.
\end{equation}
\begin{thm}\label{th:main}
  Let $n\ge3$ and $\Omega$ be either the half-space $\Omega_n$
or the unit ball $B^n$, with $P_h$ as in~\eqref{eq:model}
and $p_n,\sigma_n$ as in~\eqref{eq:exponents}. For any compact set $K_0\subset(0,\infty)$ and $C_*>0$, there exist  $h_0,C>0$ depending only on $n,K_0,C_*$ such that, for every $\tau_0\in K_0$, $0<h\le h_0$ and $f\in L^2(\Omega)$,
\begin{equation}\label{eq:main}
 \|\Pi_h(I)f\|_{L^{p_{n}}(\Omega)}\le Ch^{-\sigma_n}\|f\|_{L^2(\Omega)}\,,\qquad I=[\tau_0-C_*h,\tau_0+C_*h],
\end{equation}
and the same estimate holds for $\Pgl(I)$.
\end{thm}
For a general domain with smooth boundary, the desired spectral
cluster estimates in the interior and, near the boundary, away
from the glancing region may be deduced from the results
of~\cite[Sections~2.2--2.5 and Appendix~B]{IPSch}. In our two models we proceed differently: we prove~\eqref{eq:main} separately for the glancing and
non-glancing modes, choosing $\alpha_{\max}>0$ sufficiently
small, depending only on $n$.
For $\alpha>\alpha_{\max}$,
we extend the spectral clusters across the boundary
and apply
Sogge's classical spectral cluster estimates on manifolds
without boundary~\cite{Sogge} (see Sections~\ref{sec:away} and~\ref{sec:ball-proof}). Most of our work deals therefore with the glancing part~\eqref{eq:band}, which we treat on the whole tangential space $\R^{n-1}$
in the Friedlander model and up to the centre on the ball.

Because $P_{h/\tau_0}=\tau_0^{-2}P_h$, we may divide $h$,
$\tau$, $\rho$ and the endpoints of $I$ by $\tau_0$ without
changing either spectral projector. Indeed, $\alpha$ is
invariant under this rescaling and the spectral interval becomes
$[1-C_*(h/\tau_0),1+C_*(h/\tau_0)]$. As $h/\tau_0\simeq h$ uniformly for $\tau_0\in K_0$,
 we assume
that $\tau_0=1$ from now on.

\begin{cor}
Under the assumptions of Theorem~\ref{th:main}, for $2\le\tilde p\le\infty$ and $\sigma(\tilde p)$ given by~\eqref{eq:SS},
$$
 \|\Pi_h(I)f\|_{L^{\tilde p}(\Omega)}\le Ch^{-\sigma(\tilde p)}\|f\|_{L^2(\Omega)}.
$$
The same bound holds for $\Pgl(I)$.
\end{cor}
\begin{proof}
We interpolate~\eqref{eq:main} with the $L^2$ bound and the $L^2\to L^\infty$ bound $Ch^{-(n-1)/2}$. On the ball we know the latter from~\cite[Section~7]{SS}, since $I/h$ has bounded length, and it also holds for $\Pgl(I)=\Pi_h(I)\Pgl(I)$. In the Friedlander model Section~\ref{sec:away} gives this bound for $\alpha>\alpha_{\max}$, and we are left with $\alpha\le\alpha_{\max}$. We use the Cauchy--Schwarz inequality in $(k,\theta)$ in~\eqref{eq:extension}, and then~\eqref{eq:density}, to get
$$
 \|\sU_\tau[c]\|_\infty^2\lesssim h^{-d}\frac{\sqrt\gamma}h\|c\|^2 .
$$
By~\eqref{eq:band-transfer} and $|I|=2C_*h$ we have $\|u_\gamma\|_\infty\lesssim h^{-(n-1)/2}\gamma^{1/4}\E_\gamma$, and we may sum over dyadic $\gamma$.
\end{proof}

\begin{rmq}\label{rem:sharpness}
On the ball, the exponent in~\eqref{eq:SS} is attained along a sequence $h\to0$, even for $\Pgl(I)$ when $2\le\tilde p\le p_n$. To see this we let $\ell$ tend to infinity and choose $h$ so that the first radial mode $v_k$ of degree $\ell$ in~\eqref{eq:radial} has $\tau_k=1$. We first check that $\alpha$ is small. We test the Rayleigh quotient with $\chi(x/h^{2/3})$, $0\ne\chi\in C^\infty_0(0,1)$, and get $1\le e^{2h^{2/3}}(\rho^2+Ch^{2/3})$. Thus $\alpha\lesssim h^{2/3}$ and, by Lemma~\ref{lem:apriori}, $\int(1-e^{-2x})|v_k|^2\dd x\le\alpha$. As for the tangential variables, we take $Y=(\omega_1+i\omega_2)^\ell$, and we see in polar coordinates that the mean of $1-\omega_1^2-\omega_2^2$ with respect to $|Y|^2\dd\omega$ is $d/(2\ell+n)$. Since $\ell\simeq h^{-1}$, a fixed fraction of the $L^2$ mass of $r^{-d/2}v_kY$ lies where $x\le Ch^{2/3}$ and $1-\omega_1^2-\omega_2^2\le Ch$. This set has volume $O(h^{2/3+d/2})$, and we get the lower bound from H\"older's inequality. The same example is given in~\cite[Proposition~3.9]{GMSZZ}. For $p_n\le\tilde p\le\infty$, the bound for the full projector is sharp by concentration at an interior point~\cite{SS}. On the ball one may take radial Dirichlet eigenfunctions of degree zero with frequencies tending to infinity.
\end{rmq}

\subsection{Dyadic localisation in \texorpdfstring{$\alpha$}{\unichar{945}}}
Besides measuring the angle of incidence, the parameter $\alpha$
also measures how far a glancing ray travels into the domain
before turning back towards the boundary. To see this, recall
that separation of variables leaves us with an equation in the
normal variable only. In the Friedlander model we keep the normal
coordinate $x$, whereas on the ball we set $x=-\log r$, where
$r$ is the distance to the centre, and factor out $r^{-d/2}$
from the radial eigenfunction. In both cases the resulting equation
reads
$$
 -h^2v''=V(\rho,\tau,x)v,\qquad v(0)=0,
$$
where
$$
 V(\rho,\tau,x)=
 \begin{cases}
  \tau^2-(1+x)\rho^2 & \text{in the Friedlander model},\\
  \tau^2e^{-2x}-\rho^2 & \text{on the ball}.
 \end{cases}
$$
The zero $x_*$ of $V$ is therefore
$x_*=\alpha$ in the Friedlander model and
$x_*=\frac12\log(1+\alpha)$ on the ball. In particular,
$x_*\simeq\alpha$ in the glancing region in both models.
In the Friedlander model the normal modes are given explicitly by Airy
functions. On the ball they are given by Bessel functions, a fact
we shall not use. Instead, we obtain a uniform Airy approximation
near $x=x_*$ for all glancing modes
(Proposition~\ref{prop:profiles}).

We now perform a dyadic decomposition in $\alpha$, writing
$\alpha\sim\gamma$ for $\gamma\le\alpha<2\gamma$. Thus we
group together modes for which the normal frequency at the
boundary is of size $\sqrt\gamma$ and $x_*\simeq\gamma$. Here and below
$I=[1-C_*h,1+C_*h]$. For each dyadic $\gamma\le\gamma_0$,
we denote by $u_\gamma$ the contribution of the modes with
$\tau\in I$ and $\alpha\sim\gamma$. In the Friedlander model we write
\begin{equation}\label{eq:cell}
 u_\gamma(x,y)=\frac1{(2\pi h)^{(n-1)/2}}\sum_{k\ge1}\int_{\R^{n-1}}e^{iy\cdot\eta/h}e_k(x,|\eta|)f_{\gamma,k}(\eta)\dd\eta,
 \qquad \E_\gamma^2=\sum_k\|f_{\gamma,k}\|_{L^2}^2=\|u_\gamma\|_{L^2(\Omega_n)}^2,
\end{equation}
where $e_k(\cdot,\rho)$ are the normal modes to be defined in~\eqref{eq:modes}, with frequencies $E_k(\rho)$. We set $\alpha_k(\rho)=E_k(\rho)^2/\rho^2-1$ and assume that $f_{\gamma,k}$ is supported in
\begin{equation}\label{eq:cell-support}
 E_k(|\eta|)\in I,\qquad \gamma\le\alpha_k(|\eta|)<2\gamma .
\end{equation}
On the ball, with the notation of Section~\ref{sec:ball-modes}, we have
\begin{equation}\label{eq:cell-ball}
 u_\gamma(r\omega)=r^{-d/2}\sum_{k}v_k(-\log r)Y_k(\omega),\qquad \E_\gamma^2=\sum_k\|Y_k\|_{L^2(S^{n-1})}^2=\|u_\gamma\|_{L^2(B^n)}^2,
\end{equation}
where we sum over the radial modes $k$ with $\tau_k\in I$ and $\gamma\le\alpha_k<2\gamma$, and $Y_k$ is an arbitrary spherical harmonic of degree $\ell_k$. To write $\Pgl(I)f=\sum_{\gamma\le\alpha_{\max}}u_\gamma$, we restrict the last dyadic interval to $\gamma\le\alpha\le\alpha_{\max}$. In both models the sum defining $u_\gamma$ has $O(\lgam)$ terms and vanishes unless $\gamma\ge c_0h^{2/3}$, where
\begin{equation}\label{eq:scales}
 \lgam=\frac{\gamma^{3/2}}h,\qquad \dg=\frac h{\sqrt\gamma}=\frac\gamma\lgam,\qquad \mug=\lgam^{-1/3},\quad \gamma\mug^2=h^{2/3}.
\end{equation}
For fixed $\tau\in I$, the tangential parameters of consecutive Friedlander modes with $\alpha_k\sim\gamma$ are separated by distances comparable to $\dg$.
On the ball the possible values of $\rho$ form a grid of
step $h$, but each interval of length $\dg$ contains only
a bounded number of the $\rho_k$ with $\tau_k\in I$ and
$\alpha_k\sim\gamma$.
When $\gamma\simeq h^{2/3}$ the number $\lgam$ is bounded, and only gallery modes occur in $u_\gamma$.

\begin{thm}\label{th:cells}
Let $n\ge3$. There exists a dyadic $\gamma_0>0$ such that,
for every $C_*>0$, there exist $h_0,C>0$ such that,
for every $0<h\le h_0$, every dyadic $\gamma\le\gamma_0$
and every axis-parallel unit cube $K\subset\R^{n-1}$,
the functions $u_\gamma$ defined by~\eqref{eq:cell}
and~\eqref{eq:cell-ball} satisfy
\begin{equation}\label{eq:cell-bound}
 \|u_\gamma\|_{L^p(\R_+\times K)}
 \le Ch^{-\sigma_n}w_n(\gamma)\E_\gamma,\qquad
 \|u_\gamma\|_{L^p(B^n)}
 \le Ch^{-\sigma_n}w_n(\gamma)\E_\gamma,
\end{equation}
respectively, with
\begin{equation}\label{eq:weights}
 w_n(\gamma)=\lgam^{-\kap/2}+\gamma^{\kap/2}\quad(n\ge4),
 \qquad w_3(\gamma)=\lgam^{-1/44}+\gamma^{1/22}.
\end{equation}
When $n=3$, the first estimate also holds with $\R^2$
in place of $K$.
\end{thm}
We will take $\alpha_{\max}=\gamma_0/2$, and for both theorems we may assume $C_*=1$. Indeed, if we split $I$ into $O(1+C_*)$ disjoint intervals of length at most $2h$ and divide $h,\tau,\rho$ by their respective centres, this does not change $\alpha$, and $\lgam$ is only multiplied by a factor comparable to one. We then sum by orthogonality and Cauchy--Schwarz.

We now explain how Theorem~\ref{th:cells} yields the estimate~\eqref{eq:main} for $\Pgl(I)$.
The squares of the weights~\eqref{eq:weights} are uniformly
summable over $c_0h^{2/3}\le\gamma\le\gamma_0$. Indeed, we
have two geometric series, one dominated by its term at
$\gamma\simeq h^{2/3}$ and the other by its term at
$\gamma=\gamma_0$. By orthogonality and Cauchy--Schwarz we
may therefore sum over $\gamma$ without logarithmic loss.
In the Friedlander model, for $n\ge4$, this only gives a local
estimate in the tangential variables, uniform over unit cubes; we then pass from local to global by a
localisation in $y$ (Section~\ref{sec:global}), which requires attention as the coefficient of $\Delta_y$ is unbounded.

\subsection{Outline of the proofs}

We prove Theorem~\ref{th:cells} directly from the eigenmodes,
without a parametrix or a sum over reflections. In the Friedlander
model for $n\ge4$, a change of variables from $\rho$ to $\tau$
followed by Cauchy--Schwarz in $\tau$ (Section~\ref{sec:band})
reduces the problem to estimating, at fixed $\tau\in I$,
\[
 U(x,y)=\sum_{\alpha_k(\rho_{k})\sim\gamma} v_k(x)Y_k(y),\qquad
 Y_k(y)=(2\pi h)^{-d/2}\int_{S^d}
 e^{i\rho_k y\cdot\theta/h}c_k(\theta)\dd\theta,
\]
where $\rho_k=\rho_k(\tau)$ is the tangential frequency,
$v_k$ the \emph{normal profile} (the normalised Airy mode)
and $\|c\|^2=\sum_k\|c_k\|_{L^2(S^d)}^2$. We first try to estimate each term separately. Since $p<4$, the classical Airy bounds give $\|v_k\|_p\lesssim\gamma^{-3\kap}$.
Let $K$ be an axis-parallel unit cube. We have $\|Y_k\|_{L^2(K)}\lesssim\|c_k\|_2$, and we interpolate this local bound with the Stein--Tomas
estimate at $2(d+2)/d>p$, to get
\[
 \|v_kY_k\|_{L^p(\R_+\times K)}
 \lesssim\gamma^{-3\kap}h^{-3d\kap/2}\|c_k\|_2
 =h^{-\sigma_n}\lgam^{-2\kap}\|c_k\|_2\,,
\]
which is enough for gallery modes, since there are only $O(1)$ terms. However for
$\gamma\gg h^{2/3}$ we may have $\lgam$ terms, and if we sum them by
Cauchy--Schwarz we get
$h^{-\sigma_n}\lgam^{1/2-2\kap}\|c\|$, with a loss of a positive power of $\lgam$.

We have used the oscillations of each $Y_k$, but not the fact that different modes
oscillate differently, both in $x$ and in $y$. To take advantage of this we estimate instead
$$
 U^2=\sum_{k,l}v_kv_lY_kY_l
$$
in $L^q$, $q=p/2$, and look for almost orthogonality among
the products in this sum.
Let us explain where it comes from. Consider two plane waves with directions $\theta,\theta'$ at an angle of order $b$. Their product has the
semi-classical frequency $\zeta=\rho_k\theta+\rho_l\theta'$, and
\[
 0\le\rho_k+\rho_l-|\zeta|
 =\frac{\rho_k\rho_l|\theta-\theta'|^2}{\rho_k+\rho_l+|\zeta|}
 \lesssim b^2.
\]
If we know $\zeta$, we know $\rho_k+\rho_l$ up to $O(b^2)$, and only some
pairs of normal profiles may contribute. On the ball we take $U=r^{d/2}u_\gamma=\sum_kv_kY_k$,
where the normal profiles are now the functions $v_k$
in~\eqref{eq:cell-ball}, and decompose each $Y_k$ into spherical harmonics concentrated near
oriented great circles. There we have to work more to
get the same restriction on $\rho_k+\rho_l$, up to exponentially decaying
tails (Sections~\ref{sec:sphere} and~\ref{sec:ball-proof}).

In both models, if $c_{kl}=0$ unless $\rho_k+\rho_l$ lies in a
fixed interval of length $W$, Lemma~\ref{lem:gram} gives
\[
 \Bigl\|\sum_{k,l}c_{kl}v_kv_l\Bigr\|_{L^2(\dd x)}^2
 \lesssim\frac{\G_\gamma(W)}{\gamma}\sum_{k,l}|c_{kl}|^2,\qquad
 \G_\gamma(W)=\min\Bigl\{\lgam,\sqrt{\lgam\max(1,W/\dg)}\Bigr\}.
\]
Without any restriction on $\rho_k+\rho_l$ we would have
$\lgam$ instead of $\G_\gamma(W)$, while for
$\dg\le W\le\gamma$ we gain $(W/\gamma)^{1/2}$ where the dependence on $W$ is crucial. For instance,
replacing $(W/\dg)^{1/2}$ by $(W/\dg)^{3/4}$ in the above
bound would only allow us to prove~\eqref{eq:main} by this
argument for $\gamma\lesssim h^{1/3}$:
the square root gain allows us to treat the whole glancing
region without having to sum over reflections.

To take full advantage of this gain we decompose $U^2$ according
to the angle between the two directions, where a direction is a
point of $S^d$ in the Friedlander model and an oriented great circle of
$S^{n-1}$ on the ball.
We perform a Whitney decomposition and are left with
products $U_AU_B$, where $U_A$ is the contribution of a set $A$ of
directions, $A,B$ have diameter $O(b)$ and are at distance
comparable to $b\gtrsim\sqrt h$, except at the smallest scale where
they may touch. If $\E_A$ denotes the $L^2$ norm of the data
associated with $A$ and $s=\min(q,2)$, we will prove that
\[
 \|U_AU_B\|_{L^s}\lesssim
 \Bigl(\frac{\G_\gamma(b^2)}{\gamma}\Bigr)^{1-1/s}
 h^{-d+(d+1)/s}b^{d-(d+2)/s}\E_A\E_B\,,
\]
where, when $n\ge4$, we have $s=q$ with a norm over $\R_+\times K$ in the Friedlander model, whereas in dimension three $s=2$
and we need interpolation with a different bound at $s=+\infty$ to reach $q=11/5$.
In either case, summing over pairs of directions and then over
dyadic angles yields precisely the weights~\eqref{eq:weights}
(Lemma~\ref{lem:sum}).

We now explain how we prove the above bound on $U_AU_B$. Let us begin with the ball, and with the Friedlander model for $n\ge4$, where $U_A=\sum_kv_kY_{k,A}$ and we may separate the variables. We interpolate between $L^1$ and $L^2$ in $x$ (Lemma~\ref{lem:twonorms}). The $L^1_x$ norm is easy to bound: the normal profiles are almost orthogonal, and we use Cauchy--Schwarz. For the $L^2_x$ norm we split the sum over $(k,l)$ according to $\rho_k+\rho_l$, in intervals of length $b^2$, and we apply Lemma~\ref{lem:gram} in each interval. To add up the results we use the frequencies in the tangential variable. In the Friedlander model, let $e\in A$. We have $\theta\cdot e=1+O(b^2)$ for all $\theta\in A\cup B$, so in the direction $e$ the semi-classical frequency of $Y_{k,A}Y_{l,B}$ is $\rho_k+\rho_l+O(b^2)$, and the Fourier supports have bounded overlap, which allows us to sum by Lemma~\ref{lem:grid}. Here we localise to $K$ with a smooth cutoff whose Fourier transform is supported in a fixed ball, and this only moves the semi-classical frequencies by $O(h)\lesssim b^2$. On the ball we use the azimuthal frequency in the same way, up to exponentially decaying tails.

The normal variable is gone, and for separated directions we still have to prove that
\[
 \bigl\||Y_A|_{\lt}|Y_B|_{\lt}\bigr\|_{L^s}
 \lesssim h^{-d+(d+1)/s}b^{d-(d+2)/s}\E_A\E_B,\qquad
 |Y_A|_{\lt}^2=\sum_k|Y_{k,A}|^2\,,
\]
where the norm is over $\R^{d+1}$ in the Friedlander model and over $S^{n-1}$ on the ball. On $S^2$, the product of two of the above spherical harmonics is localised near the two points where their great circles meet, and we show that these products are almost orthogonal. At the smallest scale $b\simeq\sqrt h$ the directions may no longer be separated, but the estimate is easier: we use concentration near great circles on the ball, and localisation to $K$ in the Friedlander model.

In the Friedlander model with $n=3$ we argue in a different way. We do not fix $\tau$, and $U_A$ is the part of $u_\gamma$ with $\eta/|\eta|\in A$. For separated directions we use Plancherel's formula in $y$ and the transversality of two circles, and then Lemma~\ref{lem:gram} with $W\simeq b^2$ for each pair of frequencies $\tau,\tau'$ (Section~\ref{sec:dim3}). If $b\simeq\sqrt h$ transversality may fail, and we use the width $O(h)$ of the spectral interval.

The last case is that of separated directions in dimension $n\ge4$. After rescaling, what we need is a bilinear restriction estimate for two transversal families of waves, where the phase may vary within each family. We prove it in Section~\ref{sec:trans} for every $q>(d+3)/(d+1)$, uniformly in the number of phases. In particular, we recover Tao's theorem for the paraboloid in the full open range~\cite{Tao}, and we use neither induction on scales nor a wave packet decomposition. The proof relies on a Cotlar--Stein type argument: by duality we have to bound an operator, which we cut into time intervals, and we show that two pieces are almost orthogonal when their time intervals are well separated. Here we use dispersion in one family of waves, and transversality between the two families. We then have to sum over the dyadic time scales, and this is where we need $q>(d+3)/(d+1)$. In a companion note~\cite{IPendpoint}, we sum in a different way and reach the endpoint $q=(d+3)/(d+1)$. In our applications $q=p_n/2$, which is strictly above the endpoint. We apply the estimate to plane waves in Section~\ref{sec:planewaves} and to spherical harmonics in Section~\ref{sec:sphere-n}.
\subsection{Notation}
We denote by $s'$ the conjugate exponent of $s$ and write
$A\lesssim B$ if $A\le CB$ with $C$ independent of $h$,
$\gamma$, the data and the summation indices, as well as $A\simeq B$ if $A\lesssim B\lesssim A$. We set $q=\frac p2$ and,
for a finite family $F=(F_k)$ of functions,
$|F|_{\lt}=(\sum_k|F_k|^2)^{1/2}$ pointwise.
\section{Dyadic localisation in the Friedlander model}\label{sec:modes}
\subsection{Airy functions and normal modes}\label{sec:airy}
Let $-\omega_1>-\omega_2>\cdots$ be the zeros of the Airy function. We use the following classical facts \cite[\S\S9.2, 9.7, 9.9]{DLMF}: for $k\ge1$ and $z\ge1$,
\begin{equation}\label{eq:airy-facts}
\begin{gathered}
 \omega_k\simeq k^{2/3},\qquad \omega_{k+1}-\omega_k\simeq k^{-1/3},\qquad |\Ai'(-\omega_k)|\simeq\omega_k^{1/4},\\
 |\Ai(z)|+z^{-1/2}|\Ai'(z)|\lesssim z^{-1/4}e^{-\frac23z^{3/2}},\qquad
 \Ai(-z)=\sum_\pm e^{\pm\frac23iz^{3/2}}a_\pm(z),\quad |a_\pm^{(j)}(z)|\le C_jz^{-\frac14-j}.
\end{gathered}
\end{equation}
Indeed, by~\cite[(9.2.14), (9.7.5)]{DLMF} we may take, with the principal branches,
$$
 a_\pm(z)=e^{\mp i\pi/3}e^{\mp\frac23iz^{3/2}}\Ai(ze^{\mp i\pi/3})
 =\frac{e^{\mp i\pi/4}}{2\sqrt\pi}z^{-1/4}\bigl(1+O(z^{-3/2})\bigr).
$$
The expansion is uniform in a sector about the positive real axis, so Cauchy's formula on circles of radius $cz$, $c$ small, gives the bounds on the derivatives. By~\cite[(9.9.6)--(9.9.7), (9.9.18), (9.9.20)]{DLMF}, $\omega_k=(\frac38\pi(4k-1))^{2/3}+O(k^{-4/3})$, which gives the spacing in~\eqref{eq:airy-facts}, and $|\Ai'(-\omega_k)|\simeq k^{1/6}$.
For $|\eta|=\rho>0$, the normal modes of the Friedlander model and the corresponding frequencies $E_k(\rho)$ are given by
\begin{equation}\label{eq:modes}
 e_k(x,\rho)=\frac{(\rho/h)^{1/3}}{|\Ai'(-\omega_k)|}\Ai\bigl((\rho/h)^{2/3}x-\omega_k\bigr),\qquad
 E_k(\rho)^2=\rho^2\bigl(1+\alpha_k(\rho)\bigr),\quad \alpha_k(\rho)=(h/\rho)^{2/3}\omega_k .
\end{equation}
The functions $e_k(\cdot,\rho)$, $k\ge1$, form an orthonormal basis of $L^2(\R_+)$, and
\begin{equation}\label{eq:mode-ode}
 -h^2\partial_x^2e_k+\rho^2(1+x)e_k=E_k(\rho)^2e_k,\qquad e_k(0,\rho)=0 .
\end{equation}
If we set $z=(\rho/h)^{2/3}x-\omega_k$ the equation becomes $v''=zv$, and its solutions which decay at infinity are the multiples of $\Ai$. For the normalisation we need $\int_0^\infty\Ai(t-\omega_k)^2\dd t=\Ai'(-\omega_k)^2$, and this is what we get by integrating $\frac{\dd}{\dd t}\{(t-\omega_k)\Ai^2-\Ai'^2\}=\Ai^2$. Finally, completeness follows from the compactness of the resolvent. 
In~\eqref{eq:cell}, $P_h$ is multiplication by $E_k(\rho)^2$. We may therefore write $\Pgl(I)f=\sum_{\gamma\le\alpha_{\max}}u_\gamma$, with the restrictions~\eqref{eq:cell-support} and $\alpha_k\le\alpha_{\max}$.

\subsection{The modes with \texorpdfstring{$\alpha_k\sim\gamma$}{\unichar{945}\unichar{8342} \unichar{8764} \unichar{947}}}
Let us first count the modes which occur in $u_\gamma$. On $\supp f_{\gamma,k}$ we have $\rho=|\eta|\in[\frac12,2]$ by~\eqref{eq:cell-support}, hence $\omega_k=(\rho/h)^{2/3}\alpha_k\simeq\lgam^{2/3}$, which means that $k\simeq\lgam$. We therefore sum over $O(\lgam)$ indices $k$, and $u_\gamma=0$ unless $\gamma\ge c_0h^{2/3}$. In the sequel we would rather use the frequency $\tau$ than $\rho$. For each $k$ the function $E_k$ increases from $0$ to $\infty$, so for $\tau\in I$ there is a unique $\rho_k(\tau)$ with $E_k(\rho_k(\tau))=\tau$. For fixed $\tau$ we write $\alpha_k^\tau$ for the value of $\alpha_k(\rho)$ in~\eqref{eq:modes} at $\rho=\rho_k(\tau)$. Thus
$$
 e_k^\tau=e_k(\cdot,\rho_k(\tau)),\qquad \alpha_k^\tau=\alpha_k(\rho_k(\tau))=\frac{\tau^2}{\rho_k(\tau)^2}-1,\qquad
 \frac{\alpha_k^\tau}{(1+\alpha_k^\tau)^{1/3}}=\frac{h^{2/3}\omega_k}{\tau^{2/3}} ,
$$
where the last identity is~\eqref{eq:modes} with $\rho=\tau(1+\alpha)^{-1/2}$. It tells us how these numbers vary when $\alpha_k^\tau\sim\gamma$. If $\tau$ is fixed and $k$ increases, then $\alpha_k^\tau$ increases and $\rho_k(\tau)$ decreases, with steps comparable to $h^{2/3}k^{-1/3}\simeq\dg$. If $k$ is fixed, $\alpha_k^\tau$ varies only by $O(h)$ for $\tau\in I$. We now turn to the size of the modes. With $t_+=\max(t,0)$, the bounds~\eqref{eq:airy-facts} give, uniformly for $\tau\in I$,
\begin{align}
 |e_k^\tau(x)|^2&\lesssim\gamma^{-1/2}\bigl(h^{2/3}+|x-\alpha_k^\tau|\bigr)^{-1/2}
 \exp\Bigl[-c\Bigl(\frac{(x-\alpha_k^\tau)_+}{h^{2/3}}\Bigr)^{3/2}\Bigr],\label{eq:envelope}\\
 \sup_x\sum_{\gamma\le\alpha_k^\tau<2\gamma}|e_k^\tau(x)|^2&\lesssim\frac{\sqrt\gamma}h=\frac\lgam\gamma,\label{eq:density}
\end{align}
where we get~\eqref{eq:density} if we compare the sum of~\eqref{eq:envelope} with an integral. We may do this since the $\alpha_k^\tau$ are separated by distances comparable to $\dg$ and the largest term is $\gamma^{-1/2}h^{-1/3}\lesssim\sqrt\gamma/h$.

For fixed $\tau$, the modes $e_k^\tau$ solve equations with different $\rho_k$, and they are orthogonal to each other for the weight $1+x$. Indeed, in~\eqref{eq:mode-ode} we have $E_k=E_l=\tau$: if we multiply the equation of $e_k^\tau$ by $e_l^\tau$, do the same with $k$ and $l$ exchanged, subtract and integrate, we are left with $(\rho_k^2-\rho_l^2)\int(1+x)e_k^\tau e_l^\tau\dd x=0$. We also need to know the norm of $e_k^\tau$ for this weight. For a normalised mode we know from~\eqref{eq:mode-ode} that $h^2\int|e_k'|^2+\rho^2\int x|e_k|^2=\rho^2\alpha_k$, and we claim that $2h^2\int|e_k'|^2=\rho^2\int x|e_k|^2$. If we replace $e_k(x)$ by $s^{1/2}e_k(sx)$ we do not change the norm or the Dirichlet condition. The two terms of the sum are multiplied by $s^2$ and $s^{-1}$ respectively, and the derivative of the sum has to vanish at $s=1$, by~\eqref{eq:mode-ode} again. This proves the claim. Hence $\int_0^\infty x|e_k|^2\dd x=\frac23\alpha_k$ and
\begin{equation}\label{eq:ortho}
 \int_0^\infty(1+x)e_k^\tau e_l^\tau\dd x=m_k\delta_{kl},\quad m_k=1+\tfrac23\alpha_k^\tau;\qquad
 \Bigl\|\sum_kc_ke_k^\tau\Bigr\|_{L^2(\dd x)}^2\le\sum_km_k|c_k|^2 .
\end{equation}
Finally, let us differentiate $E_k(\rho)^2=\rho^2+\rho^{4/3}h^{2/3}\omega_k$ with respect to $\rho$. For $\alpha_k^\tau\sim\gamma$, we obtain the Jacobian of the change of variables $\rho=\rho_k(\tau)$,
\begin{equation}\label{eq:flux}
 J_k(\tau)=\frac{\dd\rho_k}{\dd\tau}=\frac\tau{\rho_k(\tau)m_k}\simeq1 .
\end{equation}

\subsection{The change of variables \texorpdfstring{$\rho=\rho_k(\tau)$}{\unichar{961}=\unichar{961}\unichar{8342}(\unichar{964})}}\label{sec:band}
In polar coordinates $\eta=\rho\theta$, $\theta\in S^d$, the change of variables $\rho=\rho_k(\tau)$ gives $\dd\eta=\rho_k^dJ_k\dd\tau\dd\theta$. For $\tau\in I$ and a family $c=(c_k)$ of functions in $L^2(S^d)$, indexed by the $k$ with $\gamma\le\alpha_k^\tau<2\gamma$, we define the extension at frequency $\tau$ by
\begin{equation}\label{eq:extension}
 \sU_\tau[c](x,y)=\sum_ke_k^\tau(x)\sY_k[c_k](y),\qquad
 \sY_k[c_k](y)=\frac1{(2\pi h)^{d/2}}\int_{S^d}e^{i\rho_k(\tau)y\cdot\theta/h}c_k(\theta)\dd\theta,
\end{equation}
and $\|c\|^2=\sum_k\|c_k\|_{L^2(S^d)}^2$. Since $y$ has $d+1$ coordinates, we may rewrite~\eqref{eq:cell} as
\begin{equation}\label{eq:band-transfer}
 u_\gamma=\frac1{(2\pi h)^{1/2}}\int_{I}\sU_\tau[c(\tau)]\dd\tau,\qquad
 c_k(\tau,\theta)=\rho_k^dJ_kf_{\gamma,k}(\rho_k\theta),\qquad
 \int_{I}\|c(\tau)\|^2\dd\tau\simeq\E_\gamma^2 .
\end{equation}
If $\mathcal X$ is a measurable subset of $\Omega_n$ and $\|\sU_\tau[c]\|_{L^p(\mathcal X)}\le M\|c\|$ uniformly in $\tau\in I$, Minkowski's inequality and the Cauchy--Schwarz inequality on $I$ give
\begin{equation}\label{eq:band-bound}
 \|u_\gamma\|_{L^p(\mathcal X)}\lesssim M\,\E_\gamma\,,
\end{equation}
since $h^{-1/2}|I|^{1/2}=O(1)$.

\section{An \texorpdfstring{$L^2$}{L2} estimate for sums of products of normal modes}\label{sec:gram}

In both models the normal profiles solve $-h^2v''=V(\rho,\tau,x)v$, where the potential and its zero $x_*(\rho,\tau)$ in $x$ are
\begin{equation}\label{eq:potentials}
 V=\tau^2-\rho^2(1+x),\quad x_*=\frac{\tau^2}{\rho^2}-1\quad\text{(Friedlander)};\qquad
 V=\tau^2e^{-2x}-\rho^2,\quad x_*=\log\frac\tau\rho\quad\text{(ball)}.
\end{equation}
We prove the Gram bound under assumptions which cover both cases. Throughout this section $c_0h^{2/3}\le\gamma\le\gamma_0$ and we write $\lambda=\lgam$, $\delta=\dg$, $\mu=\mug$, so that $\lambda\gtrsim1$, $h\le\delta$ and $\gamma\mu^2=h^{2/3}$.

\subsection{Assumptions and statement}\label{sec:G}
We fix $C_0\ge1$, $x_0>0$ and a neighbourhood $\mathcal N\Subset(0,\infty)^2$ of $(1,1)$ on which we assume \emph{(G2)}. A \emph{family of profiles} consists of parameters $(\rho_k,\tau_k)$ and functions $g_k$ on $\R_+$, indexed by a finite set, with the following properties.
\begin{itemize}
\item[(G1)] \emph{Parameters.} $|\tau_k-1|\le C_0h$, $|\rho_k-1|\le C_0\gamma$, and every interval of length $\delta$ contains $\rho_k$ for at most $C_0$ indices $k$.
\item[(G2)] \emph{Potential.} $V$ is real and smooth, with bounded derivatives, for $(\rho,\tau)\in\mathcal N$ and $|x|\le2x_0$, and $-\partial_\rho V\simeq1$, $-\partial_xV\simeq1$. For every $(\rho,\tau)\in\mathcal N$ the function $V(\rho,\tau,\cdot)$ has a zero $x_*(\rho,\tau)$ in $(-x_0,x_0)$. At the parameters of the family we require $C_0^{-1}\gamma\le x_k\le C_0\gamma$, where $x_k=x_*(\rho_k,\tau_k)$.
\item[(G3)] \emph{Profiles.} $g_k=g_k^\sharp+g_k^\flat$, where
\[
 g_k^\sharp(x)=\mathbf 1_{[0,x_0]}(x)\,h^{-1/6}\gamma^{-1/4}A_k(x)\Ai\bigl(h^{-2/3}\zeta_k(x)\bigr),\qquad
 \sum_k\|g_k^\flat\|_{L^2}^2\le C_0,\quad \sup_x\sum_k|g_k^\flat(x)|^2\le\frac{C_0}\gamma ,
\]
the amplitudes $A_k$ are bounded by $C_0$ in $C^2([-x_0,x_0])$, and $\zeta_k=\zeta(\rho_k,\tau_k,\cdot)$ is the Langer variable of the potential,
\begin{equation}\label{eq:langer}
 \zeta(\rho,\tau,x)=\operatorname{sgn}(x-x_*)\Bigl(\frac32\Bigl|\int_{x_*}^x\sqrt{|V(\rho,\tau,s)|}\dd s\Bigr|\Bigr)^{2/3},\qquad x_*=x_*(\rho,\tau).
\end{equation}
\item[(G4)] \emph{Synthesis.} $\|\sum_kc_kg_k\|_{L^2(\R_+)}\le C_0(\sum_k|c_k|^2)^{1/2}$ for all coefficients $c_k$.
\end{itemize}
By (G2), the zero $x_*$ is a smooth function of $(\rho,\tau)$; differentiating $V(\rho,\tau,x_*)=0$ we get $-\partial_\rho x_*=\partial_\rho V/\partial_xV\simeq1$ and $|\partial_\tau x_*|\lesssim1$. We can therefore count the $x_k$ by counting the $\rho_k$. Indeed, if we replace $\tau_k$ by $1$ we move $x_k$ by $O(h)$, with $h\le\delta$, and then we may integrate $\partial_\rho x_*(\rho,1)$ between any two parameters. From (G1) we now see that each interval of length $\delta$ contains a bounded number of the $x_k$, hence a family has $O(\lambda)$ elements. Later on we will compare phases along segments whose endpoints are, up to $O(\delta)$, parameters of the two families or half-sums of two such parameters: by (G1) and $\delta\lesssim\gamma$, all these segments stay within $O(\gamma)$ of $(1,1)$, hence in $\mathcal N$ if $\gamma_0$ is small enough. Let us also recall why $\zeta$ is smooth. Since $V/(x_*-x)$ extends to a smooth positive function, the substitution $s=x_*+t(x-x_*)$ in~\eqref{eq:langer} shows that $\zeta/(x-x_*)$ extends to a smooth positive function as well, with $\zeta(\partial_x\zeta)^2=-V$~\cite[\S2.8]{OW}. On the oscillating side $x<x_*$ we use the action and the momentum
\begin{equation}\label{eq:action}
 \sS(\rho,\tau,x)=\int_x^{x_*}\sqrt{V(\rho,\tau,s)}\dd s=\tfrac23|\zeta|^{3/2},\qquad \sm(\rho,x)=\sqrt{V(\rho,1,x)}=-\partial_x\sS(\rho,1,x).
\end{equation}
The action is $(x_*-x)^{3/2}$ times a smooth function. Hence, if we differentiate $\partial_\rho\sS$ or $\partial_\tau\sS$ another $j$ times, in $x$, we get $O((x_*-x)^{1/2-j})$. We will also need two derivatives of the momentum in $\rho$: for $\gamma_0$ small and $0<x_*(\rho,1)-x\lesssim\gamma$, with $V$ and its derivatives evaluated at $(\rho,1,x)$,
\begin{equation}\label{eq:momentum}
 -\partial_\rho\sm=\frac{-\partial_\rho V}{2\sm}\simeq\frac1\sm,\qquad
 -\partial_\rho^2\sm=\frac{(\partial_\rho V)^2}{4\sm^3}-\frac{\partial_\rho^2V}{2\sm}\simeq\frac1{\sm^3},
\end{equation}
and each time we differentiate in $x$, these bounds are multiplied by at most $C(x_*-x)^{-1}$.

\begin{lemma}[Gram bound]\label{lem:gram}
Let $(\rho_k,\tau_k,g_k)_k$ and $(\rho'_l,\tau'_l,g'_l)_l$ be two families of profiles satisfying \emph{(G1)--(G4)} with the same potential and neighbourhood $\mathcal N$. We assume that $\gamma_0$ is small enough depending on $c_0$, $x_0$, $\mathcal N$ and the constants in \emph{(G1)--(G2)}. There is $C$, depending only on $c_0$, $x_0$, $\mathcal N$ and the constants in \emph{(G1)--(G4)}, such that, for every $W>0$, every interval $\mathbf I$ of length $W$ and all coefficients $c_{kl}$ which vanish unless $\rho_k+\rho'_l\in\mathbf I$,
\begin{equation}\label{eq:gram}
 \Bigl\|\sum_{k,l}c_{kl}\,g_kg'_l\Bigr\|_{L^2(\R_+)}^2\le\frac C\gamma\,\G_\gamma(W)\sum_{k,l}|c_{kl}|^2,\qquad
 \G_\gamma(W)=\min\Bigl\{\lambda,\sqrt{\lambda\max(1,W/\delta)}\Bigr\}.
\end{equation}
\end{lemma}

Equivalently,~\eqref{eq:gram} bounds the operator norm of the Gram matrix of the products $g_kg'_l$ with $\rho_k+\rho'_l\in\mathbf I$.

Without the restriction on $\rho_k+\rho'_l$ the factor would be $\lambda$; with it we gain up to $\sqrt\lambda$. We shall use that $\G_\gamma(CW)\le\sqrt C\,\G_\gamma(W)$ for $C\ge1$.

\begin{rmq}[The Friedlander model]\label{rem:gram-F}
For $\tau\in I$ the modes $e_k^\tau$ with $\alpha_k^\tau\sim\gamma$ and parameters $(\rho_k(\tau),\tau)$ form a family of profiles for $V=\tau^2-\rho^2(1+x)$, with constants independent of $\tau$, $h$ and $\gamma$. We take $2x_0<1$ and $\mathcal N$ small enough about $(1,1)$ for \emph{(G2)} to hold. Property \emph{(G1)} follows from Section~\ref{sec:modes} and $\rho_k(\tau)=\tau(1+\alpha_k^\tau)^{-1/2}=1+O(\gamma)$. Here $\zeta=\rho^{2/3}(x-x_*)$, so that~\eqref{eq:modes} is the formula of \emph{(G3)} with the constant amplitude $A_k=h^{-1/6}\gamma^{1/4}\rho_k^{1/3}/|\Ai'(-\omega_k)|\simeq1$, because $|\Ai'(-\omega_k)|\simeq\lambda^{1/6}=h^{-1/6}\gamma^{1/4}$. The part of $e_k^\tau$ beyond $x_0$ is $O(e^{-c/h})$ in $L^2$ and $L^\infty$ and is put in $g_k^\flat$. Finally \emph{(G4)} is~\eqref{eq:ortho}. The two families may be taken at two different frequencies $\tau,\tau'\in I$.
\end{rmq}

\subsection{Proof of Lemma~\ref{lem:gram}: reductions}
As $|\zeta_k(x)|\simeq|x-x_k|$, we get from~\eqref{eq:airy-facts} the pointwise estimate
\begin{equation}\label{eq:env-g}
 |g_k^\sharp(x)|^2\lesssim\gamma^{-1/2}\bigl(h^{2/3}+|x-x_k|\bigr)^{-1/2}
 \exp\Bigl[-c\Bigl(\frac{(x-x_k)_+}{h^{2/3}}\Bigr)^{3/2}\Bigr],
\end{equation}
and we now sum over $k$ as we did for~\eqref{eq:density}. Since the $x_k$ have bounded multiplicity at the scale $\delta$, we get $\sup_x\sum_k|g_k^\sharp(x)|^2\lesssim\gamma^{-1/2}(h^{-1/3}+\sqrt\gamma/\delta)\lesssim\lambda/\gamma$, and by (G3) the same holds for the $g_k$. Then we use Cauchy--Schwarz in $k$ at fixed $x$, and (G4) for the sum over $l$:
\begin{equation}\label{eq:free}
 \Bigl\|\sum_{k,l}c_{kl}g_kg'_l\Bigr\|_2^2\le\Bigl(\sup_x\sum_k|g_k(x)|^2\Bigr)\sum_k\Bigl\|\sum_lc_{kl}g'_l\Bigr\|_2^2
 \lesssim\frac\lambda\gamma\sum_{k,l}|c_{kl}|^2 .
\end{equation}
If $\lambda$ is bounded or if $W\ge\gamma$, we are done. In general,~\eqref{eq:free} still takes care of the $g_k^\flat$: in the products $g_k^\flat g'_l$ and $g_k^\sharp g_l'^\flat$, let us put the factor $g^\flat$ in the pointwise sum, which by (G3) is then at most $C_0/\gamma$. As for the other factor, the synthesis of the $g_k^\sharp$ is bounded, because of (G4) and $\sum_k\|g_k^\flat\|_2^2\le C_0$. Hence these products contribute at most $C\gamma^{-1}\sum|c_{kl}|^2$, which is better than what we need. From now on we only consider the products $g_k^\sharp g_l'^\sharp$, and we write again $g_kg'_l$ for them; moreover $\lambda$ is large and $W<\gamma$. Let $J=\lceil W/\delta\rceil$.
When $J>\lambda$ we have $W/\delta>\lambda-1$, and~\eqref{eq:free} is again good enough. When $J\le\lambda$ we may as well suppose that $\mathbf I$ has length $J\delta$, and the bound we are looking for is $C\sqrt{\lambda J}/\gamma$. The two families play the same role, so that after splitting the coefficients according to the sign of $x_k-x'_l$ we may assume that $c_{kl}=0$ unless $x_k\le x'_l$. Set
\begin{equation}\label{eq:core}
 \thst=\max\bigl\{\mu,\sqrt{J/\lambda}\bigr\},\qquad B=\gamma\thst^2=\max\{h^{2/3},J\delta\}.
\end{equation}
Let $\chi$ be a smooth function equal to one on $(-\infty,C_1]$ and to zero on $[2C_1,\infty)$, with $C_1$ large, and let $\chi_k(x)=\chi((x_k-x)/B)$. On the support of $\chi_k$ we have $x_k-x\le2C_1B$: either $x$ is within $O(B)$ of the smaller zero $x_k$, or $x>x_k$ and we may use the exponential in~\eqref{eq:env-g}. We first estimate the sum of the $\chi_kg_kg'_l$, without using oscillations, and then turn to the sum of the $(1-\chi_k)g_kg'_l$, for which both factors oscillate.

\subsection{The region near the smaller zero of the two potentials}\label{sec:core}
Let us start with $J\ge\lambda^{1/3}$, for which $B=J\delta\ge h^{2/3}$. All we have to do here is count the $x_k$. If $x_k<x$ we have the exponential in~\eqref{eq:env-g}, and otherwise we sum over the $x_k$ with $0\le x_k-x\le2C_1B$, to get
\[
 \sup_x\sum_k|\chi_k(x)g_k(x)|^2\lesssim\gamma^{-1/2}\bigl(h^{-1/3}+\sqrt B/\delta\bigr)\lesssim\frac{\lambda\thst}\gamma=\frac{\sqrt{\lambda J}}\gamma ,
\]
and we conclude with the first inequality in~\eqref{eq:free}.
The ordering of $x_k$ and $x'_l$ is what allows us to cut only one factor.

If $J<\lambda^{1/3}$, then $B=h^{2/3}$ and we have to look at the Gram matrix. From~\eqref{eq:env-g} we know that $|\chi_kg_kg'_l|\lesssim\gamma^{-1}\mu^{-1}\exp(-c|(x_k-x)/h^{2/3}|^{3/2})$. Consider two pairs $(k,l)$ and $(k',l')$. For any $x$, one of the distances $|x-x_k|$, $|x-x_{k'}|$ is at least $\frac12|x_k-x_{k'}|$; we keep half of the exponential for this distance, and we integrate the other half, over a length $O(h^{2/3})$. Since $\gamma^{-2}\mu^{-2}h^{2/3}=\gamma^{-1}$, the corresponding entry of the Gram matrix is at most $C\gamma^{-1}\exp(-c'|(x_k-x_{k'})/h^{2/3}|^{3/2})$. Now, there are $O(h^{2/3}/\delta)=O(\lambda^{1/3})$ values $x_{k'}$ in each interval of length $h^{2/3}$, and because of the restriction on $\rho_{k'}+\rho'_{l'}$ each $k'$ has only $O(J)$ partners $l'$. Schur's test then gives $CJ\lambda^{1/3}/\gamma$, which is at most $C\sqrt{\lambda J}/\gamma$ as $J<\lambda^{1/3}$.

\subsection{The oscillating region}\label{sec:osc}
We now come to the sum of the $(1-\chi_k)g_kg'_l$. On the support of $1-\chi_k$ the two distances $x_k-x\le x'_l-x$ are at least $C_1B$. We use smooth dyadic partitions of unity in both of them, and we may then restrict ourselves to
\begin{equation}\label{eq:dyadic}
 x_k-x\simeq\gamma\vartheta_1^2,\qquad x'_l-x\simeq\gamma\vartheta_2^2,\qquad \thst\lesssim\vartheta_1\lesssim\vartheta_2\lesssim1 ,
\end{equation}
with $\vartheta_1,\vartheta_2$ dyadic, and we put $L_1=\gamma\vartheta_1^2$. If $C_1$ is large, the arguments of the two Airy functions are at most $-1$, which allows us to use the last formula in~\eqref{eq:airy-facts}. With~\eqref{eq:action}, each factor becomes a sum over a sign of an amplitude times $e^{\pm i\sS/h}$.

\subsubsection{Bands and reference phases}
We divide $\mathbf I$ into $J$ intervals $\mathbf I_\iota$ of length $\delta$, with midpoints $2\rho_\iota$. We assign each common endpoint to just one interval. We say that a pair $(k,l)$ belongs to the $\iota$-th \emph{band} if $\rho_k+\rho'_l\in\mathbf I_\iota$. For a pair $i=(k,l)$ of the band $\iota$ we set $\fu_i=(\rho_k-\rho_\iota)/\delta$. Then $\rho_k=\rho_\iota+\delta\fu_i$ and $|\rho'_l-(\rho_\iota-\delta\fu_i)|\le\delta/2$. In a given band each $k$ has a bounded number of partners, hence, by (G1), there is a bounded number of $\fu_i$ in each interval of length one.

It would be convenient to have two parameters which are exactly symmetric about $\rho_\iota$: when the signs agree, the sum of the two momenta would then be an even function of $\fu$, and we will use this in Section~\ref{sec:same}. In the phases, and only there, we therefore replace $\tau_k,\tau'_l$ by $1$ and $\rho'_l$ by $\rho_\iota-\delta\fu_i$. What is the effect of this substitution? Each parameter moves by $O(\delta)$, and since $\delta/L_1\lesssim\lambda^{-1/3}$ we do not lose~\eqref{eq:dyadic}.
Moreover $\sS/h$ changes by $O(\delta\sqrt\gamma\,\vartheta_2/h)=O(1)$, and the same is true of its derivatives under $L_1\partial_x$, so the exponential of this change may go into the amplitude. In the rest of this section $\epsilon_1,\epsilon_2$ denote the two signs in the Airy expansions. For each $\epsilon=(\epsilon_1,\epsilon_2)\in\{\pm1\}^2$ the product contains a term $b_i^\epsilon e^{i\Phi_i^\epsilon}$, where
\begin{equation}\label{eq:amp}
 \Phi_i^\epsilon=\frac1h\Bigl[\epsilon_1\sS(\rho_\iota+\delta\fu_i,1,x)+\epsilon_2\sS(\rho_\iota-\delta\fu_i,1,x)\Bigr],\qquad
 \bigl|(L_1\partial_x)^jb_i^\epsilon\bigr|\lesssim\frac1{\gamma\sqrt{\vartheta_1\vartheta_2}}\quad(j\le2),
\end{equation}
and $b_i^\epsilon$ is supported in an interval of length $O(L_1)$. To see this, recall that each factor has an amplitude of size $(\gamma\vartheta)^{-1/2}$: this is what we get when we multiply $h^{-1/6}\gamma^{-1/4}$ by $(h^{-2/3}\gamma\vartheta^2)^{-1/4}$. Each derivative in $x$ then gives at most a factor $C(\gamma\vartheta^2)^{-1}$, and $\chi_k$ varies only where $\vartheta_1\simeq\thst$.

\subsubsection{Extension and integration by parts}
We will integrate by parts in $x$, and boundary terms at $x=0$ would be a nuisance. To avoid them we extend each amplitude to $x<0$ by
\[
 b(x)=\chi_e(x/L_1)\bigl[6\,b(-x)-8\,b(-2x)+3\,b(-3x)\bigr],\qquad x<0,
\]
where $\chi_e$ is smooth, equal to one near $0$ and supported in $[-\epsilon_e,\infty)$, with $\epsilon_e$ small. The coefficients were chosen so that $6(-1)^j-8(-2)^j+3(-3)^j=1$ for $j=0,1,2$, which makes the extension $C^2$, and~\eqref{eq:amp} is still true.
The phases keep the same formulas. For $x<0$ we have $|x|\le\epsilon_e L_1$, hence~\eqref{eq:dyadic} is still true as well. Now, the norm on $\R_+$ of a sum $\sum_ic_ib_i^\epsilon e^{i\Phi_i^\epsilon}$ is at most the norm on $\R$ of its extension: this is the one we will estimate, and the entries of all Gram matrices below are computed for the extended functions.

Let $i,j$ be two pairs with the same $\epsilon,\vartheta_1,\vartheta_2$; they may belong to different bands. We set $\Phi=\Phi_i^\epsilon-\Phi_j^\epsilon$. If, on the common support and for some $\sD\ge0$,
\[
 |L_1\Phi'|\gtrsim\sD,\qquad |L_1^m\Phi^{(m)}|\lesssim\sD\quad(m=2,3),
\]
then
\begin{equation}\label{eq:entry}
 \Bigl|\int b_i^\epsilon\,\overline{b_j^\epsilon}\,e^{i\Phi}\dd x\Bigr|\le\frac{C\vartheta_1}{\gamma\vartheta_2}(1+\sD)^{-2}.
\end{equation}
Indeed, the case $\sD\le1$ follows from~\eqref{eq:amp}, as we integrate over a length $O(L_1)$. When $\sD>1$, we use $e^{i\Phi}=(i\Phi')^{-1}\partial_xe^{i\Phi}$ and integrate by parts twice. The amplitude $b\bar b$ is then replaced by $\partial_x((i\Phi')^{-1}\partial_x(b\bar b/(i\Phi')))$, which is smaller by a factor $\sD^{-2}$. We are left with finding $\sD$ in each case, and for this we go back to~\eqref{eq:action}: $h\Phi'$ is the difference, between the two pairs, of the combinations $-\epsilon_1\sm(\rho_\iota+\delta\fu,x)-\epsilon_2\sm(\rho_\iota-\delta\fu,x)$ of the momenta.

\subsubsection{Dissymmetric scales or opposite signs}
We fix a band and $\epsilon,\vartheta_1,\vartheta_2$, and suppose that $\vartheta_1\le c_1\vartheta_2$ with $c_1$ small, or that $\epsilon_1\ne\epsilon_2$. Let us differentiate the two momenta in $\fu$. According to~\eqref{eq:momentum} we get something of size $\delta/(\sqrt\gamma\,\vartheta_1)$ for the first one and $\delta/(\sqrt\gamma\,\vartheta_2)$ for the second one. If $\vartheta_1\le c_1\vartheta_2$ the first one wins, and if $\epsilon_1\ne\epsilon_2$ the absolute values add up: there is no cancellation. Each momentum is monotone in $\rho$, hence it stays in its range between $\fu_i$ and $\fu_j$ and we may integrate on this segment. We may also differentiate in $x$, and by~\eqref{eq:momentum} we get at most a factor $C/L_1$ each time. Now $L_1\delta/(h\sqrt\gamma\,\vartheta_1)=\vartheta_1$, so that~\eqref{eq:entry} holds with $\sD=c\vartheta_1|\fu_i-\fu_j|$. Schur's test tells us that, for the sum over the band, the squared norm comes with the factor $C\vartheta_1(\gamma\vartheta_2)^{-1}\sum_{m\ge0}(1+m\vartheta_1)^{-2}\lesssim(\gamma\vartheta_2)^{-1}$. We still have to sum over $\vartheta_1$ and $\vartheta_2$, for which we simply add the norms, and over the $J$ bands, for which we use Cauchy--Schwarz. For the squared norm we end up with
\[
 \frac{CJ}\gamma\Bigl(\sum_{\vartheta_2\gtrsim\thst}\frac{1+\log(\vartheta_2/\thst)}{\sqrt{\vartheta_2}}\Bigr)^2\lesssim\frac J{\gamma\thst}\le\frac{\sqrt{\lambda J}}\gamma ,
\]
where we used that $\sum_{m\ge0}(1+m)2^{-m/2}<\infty$ and $\thst\ge\sqrt{J/\lambda}$.

\subsection{Comparable scales and equal signs}\label{sec:same}
We are left with $\epsilon_1=\epsilon_2$ and $c_1\vartheta_2\le\vartheta_1\lesssim\vartheta_2$. There are finitely many such ratios, so we may fix one of them, as well as the sign, and write $\vartheta=\vartheta_2$, $L=\gamma\vartheta^2$. On the supports we have $|\rho_k-\rho'_l|\lesssim|x_k-x'_l|+h\lesssim L$, hence $|\fu_i|\lesssim\lambda\vartheta^2$, and $x_*(\rho_\iota,1)-x\simeq L$.
Now that the signs are equal, the derivative in $\fu$ of the sum of the two momenta does vanish, at $\fu=0$, and what we can prove depends on the distance to this point. For this reason we take $\mathsf s$ dyadic and group the pairs of each band into classes, defined by
\begin{equation}\label{eq:classes}
 \sK\le1+|\fu_i|<2\sK,\qquad \sK=\mathsf s\,\vartheta\sqrt{\lambda J}.
\end{equation}
Only the classes with $\frac12<\sK\lesssim\lambda\vartheta^2$ are nonempty, and in a given class there are $O(\sK)$ pairs of each band.

\subsubsection{One band}
The squared norm of the sum over one band and one class is at most
\begin{equation}\label{eq:class}
 \frac C\gamma\min\Bigl\{\sK,\frac{\lambda\vartheta}\sK\Bigr\}\sum_i|c_i|^2 .
\end{equation}
The first bound does not require any oscillation: if we integrate the absolute values, \eqref{eq:amp} tells us that each entry is at most $C/\gamma$, and we apply Schur's test to the $O(\sK)$ pairs of the class. If $\sK\le2$ the second bound follows, since $\lambda\vartheta\gtrsim\lambda^{2/3}$ and hence $\sK^2\lesssim\lambda\vartheta$. We may now suppose that $\sK>2$, and then $|\fu_i|\ge\sK-1\ge\sK/2$ for all the pairs of the class.
For two pairs $i,j$ in this class and on their common support,
let $F(v)=\sm(\rho_\iota+\delta v,x)+\sm(\rho_\iota-\delta v,x)$.
This function is even and, by~\eqref{eq:momentum},
\begin{equation}
 \label{eq:F-prime}
 -F'(v)=-\delta^2\int_{-v}^v
 \partial_\rho^2\sm(\rho_\iota+\delta s,x)\dd s
 \simeq\delta^2L^{-3/2}v
 \qquad(0<v\le\max(|\fu_i|,|\fu_j|))\,,
\end{equation}
since both momenta are comparable to $\sqrt L$ between the
extreme parameters. By~\eqref{eq:momentum}, the same formula
gives $|\partial_x^mF'(v)|\lesssim\delta^2L^{-3/2-m}v$
for $m=1,2$ in the same range of $v$.
We now integrate between $|\fu_i|$ and $|\fu_j|$, and get $|F(\fu_i)-F(\fu_j)|\simeq\delta^2L^{-3/2}|\fu_i^2-\fu_j^2|$. This tells us which $\sD$ to take in~\eqref{eq:entry}. Since $L\delta^2/(hL^{3/2})=1/(\lambda\vartheta)$, it is
\[
 \sD=\frac{|\fu_i^2-\fu_j^2|}{\lambda\vartheta}\gtrsim\frac\sK{\lambda\vartheta}\bigl||\fu_i|-|\fu_j|\bigr| .
\]
As $F$ is even, we cannot distinguish $\fu_i$ from $-\fu_i$, and we use Schur's test separately for the pairs with $\fu_i\ge0$ and for those with $\fu_i<0$.
Adding the two norms and squaring gives the bound
$C\gamma^{-1}(1+\lambda\vartheta/\sK)$, which is at most
$C\lambda\vartheta/(\gamma\sK)$ since
$\sK\lesssim\lambda\vartheta^2$.
\subsubsection{Sum over the bands}
We begin with $\mathsf s\ge1$, for which it is enough to use Cauchy--Schwarz over the $J$ bands. With the second bound in~\eqref{eq:class} we get the factor $CJ\lambda\vartheta/(\gamma\sK)=C\sqrt{\lambda J}/(\gamma\mathsf s)$. For $\mathsf s<1$ this bound is not sufficient. Instead, let us look at the Gram matrix of the sum over all bands, and use Schur's test on the norms of its blocks, where a block consists of the entries between two bands $\iota,\iota'$. What we can say about a block depends on $m=|\iota-\iota'|$.
For $m\le C_2\mathsf s^2J$, Cauchy--Schwarz and
\eqref{eq:class} bound the norm of each block by
$C\gamma^{-1}\min\{\sK,\lambda\vartheta/\sK\}$.
In a row, these blocks contribute at most
\[
 \frac C\gamma\bigl(1+\mathsf s^2J\bigr)\min\Bigl\{\sK,\frac{\lambda\vartheta}\sK\Bigr\}\lesssim\frac\sK{\gamma\vartheta},
\]
where we used the first bound in the minimum for the isolated term, and the second one together with $\mathsf s^2J=\sK^2/(\lambda\vartheta^2)$ for the others. Suppose now that $m>C_2\mathsf s^2J$: the sums of momenta in the two bands should then be close to their values at the centres, which are far apart. Indeed, the centres are at distance $m\delta/2$, and if we integrate $\partial_\rho\sm$ between them we see that $2\sm(\rho_\iota,x)-2\sm(\rho_{\iota'},x)$ has size $H=m\delta/\sqrt L=\sqrt\gamma\,m/(\lambda\vartheta)$.
Integrating \eqref{eq:F-prime} between $0$ and
$|\fu_i|$, we see that each sum differs from its value
at the centre by $O(\delta^2\sK^2L^{-3/2})$.
The ratio of this error to $H$ is $O(\mathsf s^2J/m)$, which is small if $C_2$ is large.
By~\eqref{eq:momentum} and the derivative bounds on $F'$,
each $x$ derivative yields a factor $L^{-1}$,
and we get~\eqref{eq:entry} with $\sD=cLH/h=cm\vartheta$. Therefore each entry is $O(\gamma^{-1}(1+m\vartheta)^{-2})$, each block has norm $O(\sK\gamma^{-1}(1+m\vartheta)^{-2})$, and we may sum over $m$ to get $O(\sK/(\gamma\vartheta))$.
For $\mathsf s<1$ we thus obtain the factor
$C\sK/(\gamma\vartheta)=C\mathsf s\sqrt{\lambda J}/\gamma$
in the squared norm.
\subsubsection{Sum over the classes}
We first fix $\mathsf s$ and sum over $\vartheta$. A given pair belongs to the class~\eqref{eq:classes} for at most two values of $\vartheta$, because $1+|\fu_i|$ does not depend on $\vartheta$. For each $\vartheta$ the norm on $\R_+$ is at most the norm on $\R$, which we have just estimated. Moreover, on $x\ge0$ the sums obtained for different $\vartheta$ have supports with bounded overlap.
Indeed, we have $x_*(\rho_\iota,1)-x\simeq\gamma\vartheta^2$ on these supports, and the centres $x_*(\rho_\iota,1)$ vary by $O(J\delta)\lesssim\gamma\thst^2$ with the band. If $\vartheta\ge C_3\thst$, all centres may therefore be replaced by one of them, and there is only a bounded number of smaller values of $\vartheta$. This allows us to sum the squares over $\vartheta$. It remains to add the norms for all $\mathsf s$: we have a factor $\mathsf s^{1/2}$ for $\mathsf s<1$ and $\mathsf s^{-1/2}$ for $\mathsf s\ge1$, and both series converge. This proves Lemma~\ref{lem:gram}.\qed

\subsection{Almost orthogonality}

\begin{lemma}\label{lem:almost-orth}
Let $D_0$ be a self-adjoint operator, $\delta>0$, and let $(v_k)$ be finitely many vectors with $\|v_k\|\le C_0$ and $\|(D_0-s_k)v_k\|\le C_0\delta$, where every interval of length $\delta$ contains at most $C_0$ of the real numbers $s_k$. Then $\|\sum_kc_kv_k\|\le C(\sum_k|c_k|^2)^{1/2}$, with $C$ depending only on $C_0$.
\end{lemma}
\begin{proof}
Let $P_j$ be the spectral projector of $D_0$ on $[j\delta,(j+1)\delta)$ and let $i_k$ be the integer part of $s_k/\delta$. As $(D_0-s_k)v_k$ is $O(\delta)$, the main part of $v_k$ comes from the $P_j$ with $j$ close to $i_k$. To make this precise we set $\beta_{jk}=(1+|j-i_k|)\|P_jv_k\|$, and we have $\sum_j\beta_{jk}^2\lesssim1$. Then Cauchy--Schwarz gives
\[
 \Bigl\|\sum_kc_kP_jv_k\Bigr\|^2\le\sum_k|c_k|^2\beta_{jk}^2\cdot\sum_k(1+|j-i_k|)^{-2}\lesssim\sum_k|c_k|^2\beta_{jk}^2 ,
\]
where we used that every interval of length $\delta$ contains at most $C_0$ of the $s_k$. It remains to sum over $j$.
\end{proof}

\section{Two norms of a product and the sum over the angles}\label{sec:apertures}

Throughout this section, $c_0h^{2/3}\le\gamma\le\gamma_0$, $\lambda=\lgam$, $\delta=\dg$, and
\begin{equation}\label{eq:s-theta}
 s=\min(q,2),\qquad \theta_n=1-\frac sq,\qquad C_s(b)=h^{-d+\frac{d+1}s}\,b^{\,d-\frac{d+2}s}\quad(\sqrt h\le b\le1).
\end{equation}
Thus $s=q$ and $\theta_n=0$ if $n\ge4$, while $s=2$, $\theta_n=\frac1{11}$ and $C_2(b)=b^{-1/2}$ if $n=3$; in all cases the weights~\eqref{eq:weights} are $w_n(\gamma)=\lambda^{-\frac\kap2+\frac{\theta_n}4}+\gamma^{\frac\kap2}$.

\subsection{The sum over the angles}
Both $u_\gamma$ and, in the Friedlander model, $\sU_\tau[c]$ depend linearly on functions of a \emph{direction}. A direction is a point of $S^d$ for plane waves and an oriented great circle of $S^{n-1}$ on the ball. The directions form a manifold of dimension $D=d$ or $D=2d$, on which we shall use charts, and the following lemma is stated in this setting. Let $\mathcal X$ be a measure space and $Q_0\subset\R^D$ a cube of dyadic side $b_0\le1$. Suppose that to every measurable $A\subset Q_0$ are associated a function $U_A$ on $\mathcal X$ and a number $\E_A\ge0$, with $U_{A\cup B}=U_A+U_B$ and $\E_{A\cup B}^2=\E_A^2+\E_B^2$ for disjoint $A$ and $B$. Fix $0<\epsilon_1\le1$. For a dyadic number $b\in[\sqrt h,b_0]$, a pair $(A,B)$ of subsets of $Q_0$ is \emph{admissible at the angle $b$} if $A$ and $B$ have diameters at most $\epsilon_1b$, $A\cup B$ has diameter at most $4\sqrt D\,b$, and either $\dist(A,B)\ge b$ or $b<2\sqrt h$.

\begin{lemma}[Sum over the angles]\label{lem:sum}
Let $2\sqrt h\le b_0$. Assume that, for every dyadic $b\in[\sqrt h,b_0]$ and every pair $(A,B)$ admissible at the angle $b$,
\begin{equation}\label{eq:pair}
 h^{2\sigma_n}\|U_AU_B\|_{L^q(\mathcal X)}\le C_6\Bigl(\frac h\gamma\Bigr)^{6\kap}b^{-4\kap}\,\G_\gamma(b^2)^{6\kap-\theta_n}\,\lambda^{\theta_n}\,\E_A\E_B .
\end{equation}
Here $C_6$ is a constant independent of $b$ and $h$. Then $\|U_{Q_0}\|_{L^p(\mathcal X)}\le Ch^{-\sigma_n}\bigl(\lambda^{-\frac\kap2+\frac{\theta_n}4}+\gamma^{\frac\kap2}\bigr)\E_{Q_0}$, where $C$ depends only on $n$, $D$, $\epsilon_1$, $C_6$ and $c_0$.
\end{lemma}

The pair bound~\eqref{eq:pair} will be deduced from two estimates of the product,
\begin{equation}\label{eq:pair-s}
 \|U_AU_B\|_{L^s(\mathcal X)}\lesssim\Bigl(\frac{\G_\gamma(b^2)}\gamma\Bigr)^{1-\frac1s}C_s(b)\,\E_A\E_B,\qquad
 \|U_AU_B\|_{L^\infty(\mathcal X)}\lesssim\frac\lambda\gamma\Bigl(\frac bh\Bigr)^{d}\E_A\E_B ,
\end{equation}
where we only need the second one for $n=3$. Let us check that~\eqref{eq:pair-s} implies~\eqref{eq:pair}.
If $n\ge4$, then $1-\frac1q=6\kap$, $2\sigma_n-d+\frac{d+1}q=6\kap$ and $d-\frac{d+2}q=-4\kap$, so the first bound in~\eqref{eq:pair-s} is just~\eqref{eq:pair}. If $n=3$, we have to interpolate: H\"older's inequality $\|F\|_{11/5}\le\|F\|_2^{10/11}\|F\|_\infty^{1/11}$ gives the factor $(\G_\gamma(b^2)/(\gamma b))^{5/11}(\lambda b/(\gamma h))^{1/11}$, which is the right side of~\eqref{eq:pair} divided by $h^{2\sigma_3}=h^{7/11}$.

\begin{proof}[Proof of Lemma~\ref{lem:sum}]
We use a Whitney decomposition of $Q_0\times Q_0$ away from the diagonal, and we stop at the smallest scale $b_{\min}$ in $\mathcal D=\{2^{-j}b_0:j\ge1,\ 2^{-j}b_0\ge\sqrt h\}$. For $b\in\mathcal D$, let $\mathcal W_b$ consist of pairs of dyadic cubes of side $b$ with disjoint closures whose parents have intersecting closures. We denote by $\mathcal W_*$ the pairs of side $b_{\min}<2\sqrt h$ whose closures meet. If we take half-open cubes, including the outer faces belonging to $Q_0$, the products $A\times B$ partition $Q_0\times Q_0$. For $(A,B)\in\mathcal W_b$ we have $\dist(A,B)\ge b$. In both cases, with $b=b_{\min}$ for $\mathcal W_*$, $\operatorname{diam}(A\cup B)\le4\sqrt D\,b$ and each cube has at most $6^D$ partners. The diameter of these cubes is $\sqrt D\,b$, whereas admissible pairs consist of sets of diameter at most $\epsilon_1b$. We therefore divide each cube of side $b$ into $N_1^D$ equal cubes of diameter at most $\epsilon_1b$.
Then each product $U_AU_B$ is the sum of $N_1^{2D}$ products $U_{A'}U_{B'}$ of pairs admissible at the angle $b$, with $\sum\E_{A'}\E_{B'}\le N_1^D\E_A\E_B$. Moreover, $\sum_{(A,B)\in\mathcal W_b}\E_A\E_B\le6^D\E_{Q_0}^2$ by the Cauchy--Schwarz inequality, and similarly for $\mathcal W_*$.
We may now write
\[
 U_{Q_0}^2=\sum_{b\in\mathcal D}\ \sum_{(A,B)\in\mathcal W_b}U_AU_B+\sum_{(A,B)\in\mathcal W_*}U_AU_B ,
\]
and we use the triangle inequality in $L^q(\mathcal X)$ and~\eqref{eq:pair} to get
\[
 h^{2\sigma_n}\|U_{Q_0}\|_{L^p(\mathcal X)}^2=h^{2\sigma_n}\|U_{Q_0}^2\|_{L^q(\mathcal X)}\lesssim\sum_{b\in\mathcal D}\beta(b)\,\E_{Q_0}^2,\qquad
 \beta(b)=\Bigl(\frac h\gamma\Bigr)^{6\kap}b^{-4\kap}\,\G_\gamma(b^2)^{6\kap-\theta_n}\lambda^{\theta_n} .
\]
Recall that $h\lambda=\gamma^{3/2}$ and $\lambda\delta=\gamma$, and suppose first that $\lambda\ge1$. By the definition~\eqref{eq:gram} of $\G_\gamma$,
\[
 \beta(b)=\begin{cases}
 \lambda^{-\kap+\frac{\theta_n}2}\,(b/\sqrt h)^{-4\kap},&\sqrt h\le b\le\sqrt\delta\quad(\G_\gamma(b^2)=\sqrt\lambda),\\[2pt]
 \gamma^{\kap}\,(b/\sqrt\gamma)^{2\kap-\theta_n},&\sqrt\delta\le b\le\sqrt\gamma\quad(\G_\gamma(b^2)=\lambda b/\sqrt\gamma),\\[2pt]
 \gamma^{\kap}\,(b/\sqrt\gamma)^{-4\kap},&b\ge\sqrt\gamma\quad(\G_\gamma(b^2)=\lambda).
 \end{cases}
\]
Since $\theta_n\le\kap$, we have $2\kap-\theta_n>0$,
and summing the three geometric series gives
$\sum_b\beta(b)\lesssim\beta(\sqrt h)+\beta(\sqrt\gamma)
=\lambda^{-\kap+\frac{\theta_n}2}+\gamma^{\kap}$.
If $c_0^{3/2}\le\lambda<1$, then $\G_\gamma\le\lambda\lesssim\sqrt\lambda$ and the first line holds for all $b$, up to a constant. Taking square roots proves the lemma.
\end{proof}

\subsection{Two norms of the same product}
To apply Lemma~\ref{lem:gram} we group the pairs $(k,l)$
according to $\rho_k+\rho_l$. The Fourier localisation of
the products $Y_kY_l$ near $(\rho_k+\rho_l)/h$ in one tangential variable
$\sigma$ allows us to sum over these groups using the
following lemma.
\begin{lemma}[Spectra in a grid]\label{lem:grid}
  Let $1<s\le2$, $\Lambda>0$, $C_0\ge1$, $\mathcal H$ be a
Hilbert space and $\mathbb T$ be either $\R$ or $\R/2\pi\Z$.
Suppose that $(F_j)_{j\in\Z}$ is a finitely supported family
in $L^s(\mathbb T;\mathcal H)$ and that the Fourier transform
or Fourier coefficients of each $F_j$ are supported in
$[(j-C_0)\Lambda,(j+C_0)\Lambda]$. Then
\[
 \Bigl\|\sum_jF_j\Bigr\|_{L^s(\mathbb T;\mathcal H)}\le C\,\Bigl\|\Bigl(\sum_j\|F_j\|_{\mathcal H}^2\Bigr)^{1/2}\Bigr\|_{L^s(\mathbb T)},\qquad C=C(s,C_0).
\]
\end{lemma}
\begin{proof}
We look for operators $S_j$ with $S_jF_j=F_j$. Let $\varphi\in C_c^\infty(\R)$ be real, equal to one near $[-C_0,C_0]$, and let $\psi_\Lambda(y)=\frac1{2\pi}\int_\R e^{iy\xi}\varphi(\xi/\Lambda)\dd\xi$. If we see functions on the circle as periodic functions on $\R$, we may take, on $\R$ and on the circle, for $G\in L^{s'}(\mathbb T;\mathcal H)$,
\[
 S_jG(\sigma)=\int_\R e^{ij\Lambda y}\psi_\Lambda(y)G(\sigma-y)\dd y ,
\]
which is the Fourier multiplier with symbol $\varphi((\xi-j\Lambda)/\Lambda)$ and is self-adjoint, as $\varphi$ is real. By our assumption on the Fourier supports, $S_jF_j=F_j$.

Let us fix $\sigma$, outside a set of measure zero. The functions $e^{ij\Lambda y}$ are periodic, with period $2\pi/\Lambda$. We therefore write the integral over $\R$ as an integral over one period, of the sum over $m\in\Z$ of the values at $y_m=y+2\pi m/\Lambda$, and by Parseval's identity
\[
 \sum_j\|S_jG(\sigma)\|_{\mathcal H}^2=\frac{2\pi}\Lambda\int_0^{2\pi/\Lambda}\Bigl\|\sum_{m\in\Z}\psi_\Lambda(y_m)G(\sigma-y_m)\Bigr\|_{\mathcal H}^2\dd y .
\]
Since $|\psi_\Lambda(y)|\le C\Lambda(1+\Lambda|y|)^{-2}$, the sum of the $|\psi_\Lambda(y_m)|$ is at most $C\Lambda$. We may use Cauchy--Schwarz in $m$ and go back to an integral over $\R$:
\[
 \sum_j\|S_jG(\sigma)\|_{\mathcal H}^2\le C\int_\R|\psi_\Lambda(y)|\,\|G(\sigma-y)\|_{\mathcal H}^2\dd y .
\]
We take the norm in $L^{s'/2}(\mathbb T)$, which we can do under the integral as $s'\ge2$. The norm of $\psi_\Lambda$ in $L^1$ is bounded, and we get $\|(\sum_j\|S_jG\|_{\mathcal H}^2)^{1/2}\|_{s'}\le C\|G\|_{s'}$.

This proves the lemma by duality. Indeed, we have
\[
 \Bigl|\int_{\mathbb T}\Bigl\langle\sum_jF_j,G\Bigr\rangle_{\mathcal H}\dd\sigma\Bigr|=\Bigl|\int_{\mathbb T}\sum_j\langle F_j,S_jG\rangle_{\mathcal H}\dd\sigma\Bigr|
 \le C\,\Bigl\|\Bigl(\sum_j\|F_j\|_{\mathcal H}^2\Bigr)^{1/2}\Bigr\|_{s}\,\|G\|_{s'} .
\]
\end{proof}

\begin{lemma}[Two norms]\label{lem:twonorms}
Let $1<s\le2$, let $\mathbb T$ be $\R$ or $\R/2\pi\Z$ and let $(\mathcal Z,\dd z)$ be a measure space.
Let $(g_k)$ and $(g'_l)$ be finite families in $L^2(\R_+)$ with bounded synthesis, as in \emph{(G4)}, let $\rho_k,\rho'_l$ be real numbers, and let $W\ge h$ and $\mathsf G>0$ be such that
\begin{equation}\label{eq:G-hyp}
 \Bigl\|\sum_{(k,l)\in\mathcal P}c_{kl}\,g_kg'_l\Bigr\|_{L^2(\R_+)}^2\le\mathsf G\sum_{(k,l)\in\mathcal P}|c_{kl}|^2
\end{equation}
for all coefficients, whenever the numbers $\rho_k+\rho'_l$, $(k,l)\in\mathcal P$, lie in an interval of length $W$.
Let $Y_k$, $Y'_l$ and $\chi$ be functions on $\mathbb T\times\mathcal Z$ which are band-limited with respect to the first variable $\sigma\in\mathbb T$, with respective Fourier supports contained in $\frac{\rho_k}h+[-\frac{C_0W}h,\frac{C_0W}h]$, in $\frac{\rho'_l}h+[-\frac{C_0W}h,\frac{C_0W}h]$ and in $[-\frac{C_0W}h,\frac{C_0W}h]$. For $\mathbb T=\R$ the Fourier supports are understood in the sense of tempered distributions in $\sigma$. Then
\[
 \Bigl\|\chi\sum_{k,l}g_k(x)\,g'_l(x)\,Y_k\,Y'_l\Bigr\|_{L^s(\R_+\times\mathbb T\times\mathcal Z)}\le C\,\mathsf G^{1-\frac1s}\,\bigl\|\chi\,|Y|_{\lt}|Y'|_{\lt}\bigr\|_{L^s(\mathbb T\times\mathcal Z)} .
\]
\end{lemma}
\begin{proof}
  We may assume that the right hand side is finite, so that $\chi Y_kY'_l\in L^s(\mathbb T\times\mathcal Z)$ for each $k,l$. Let  $M=|Y|_{\lt}|Y'|_{\lt}$ and $F=\chi\sum_{k,l}g_kg'_lY_kY'_l$.
We first bound $F$ in $L^1(\dd x)$: we fix $(\sigma,z)$, use the Cauchy--Schwarz inequality in $x$ and the bounded synthesis of the two families,
and get $\|F\|_{L^1(\dd x)}\le C|\chi|M$. Since $M\ge0$,
we obtain
$\|F\|_{L^s(\mathbb T\times\mathcal Z;L^1(\dd x))}
\le C\|\chi M\|_{L^s(\mathbb T\times\mathcal Z)}$.
To bound $F$ in $L^2(\dd x)$ we use~\eqref{eq:G-hyp}, which only holds when the numbers $\rho_k+\rho'_l$ lie in an interval of length $W$.
We therefore let $\mathcal P_j$ be the set of the pairs with $\rho_k+\rho'_l\in[jW,(j+1)W)$, and $F_j$ be the corresponding part of $F$. As a function of $\sigma$ with values in $\mathcal H=L^2(\R_+,\dd x)$, $F_j$ has its spectrum in $\frac Wh[j-3C_0,j+3C_0+1]$, and we may apply Lemma~\ref{lem:grid} with $\Lambda=W/h$, for each $z$. Then~\eqref{eq:G-hyp} at each point $(\sigma,z)$ gives
\[
 \|F\|_{L^s(\mathbb T\times\mathcal Z;L^2(\dd x))}\le C\Bigl\|\Bigl(\sum_j\|F_j\|_{L^2(\dd x)}^2\Bigr)^{1/2}\Bigr\|_{L^s(\mathbb T\times\mathcal Z)}\le C\,\mathsf G^{1/2}\,\|\chi M\|_{L^s(\mathbb T\times\mathcal Z)} \,.
\]
Interpolating between the two mixed norms, with
$\theta=2-2/s$, we obtain
\[
 \|F\|_{L^s}\le
 \|F\|_{L^s_{\sigma,z}L^1_x}^{1-\theta}
 \|F\|_{L^s_{\sigma,z}L^2_x}^{\theta}
 \lesssim\mathsf G^{1-1/s}\|\chi M\|_{L^s_{\sigma,z}},
\]
which concludes our proof.
\end{proof}

\section{The Friedlander model in dimension three}\label{sec:dim3}
Here $n=3$, $d=1$, $p=\frac{22}5$, $q=\frac{11}5$ and $s=2$.
As in the previous section we write $\lambda=\lgam$
and $\delta=\dg$.
Let $u=u_\gamma$ be given by~\eqref{eq:cell}, with coefficients $f_k=f_{\gamma,k}$ supported in the sets
\[
 \mathcal A_k=\bigl\{\eta\in\R^2:\ E_k(|\eta|)\in I,\ \gamma\le\alpha_k(|\eta|)<2\gamma\bigr\}.
\]
By~\eqref{eq:flux}, $\mathcal A_k$ is contained in an annulus of width $O(h)$ around the circle of radius $\rho_k(1)$. By the triangle inequality we may assume that all $f_k$ vanish unless $\arg\eta$ belongs to an interval $Q_0$ of small dyadic length $b_0$. For $A\subset Q_0$ we set $f_k^A=f_k\mathbf 1_{\arg\eta\in A}$ and $\E_A^2=\sum_k\|f_k^A\|_2^2$. Replacing $f_k$ by $f_k^A$ in $u$ defines $u_A$. We are in the setting of Lemma~\ref{lem:sum} with $\mathcal X=\Omega_3$, $D=1$, $U_A=u_A$ and $\epsilon_1=1$, and it suffices to prove~\eqref{eq:pair-s}: for a pair $(A,B)$ admissible at the angle $b$,
\begin{equation}\label{eq:dim3}
 \|u_A\|_{L^\infty}^2\lesssim\frac{\sqrt\gamma\,b}{h^2}\,\E_A^2,\qquad
 \|u_Au_B\|_{L^2(\Omega_3)}^2\lesssim\frac{\G_\gamma(b^2)}{\gamma\,b}\,\E_A^2\E_B^2 .
\end{equation}
Indeed $(\lambda/\gamma)(b/h)=\sqrt\gamma\,b/h^2$.

\subsection{The supremum}
By the Cauchy--Schwarz inequality, polar coordinates and the change of variables $\rho=\rho_k(\tau)$,
\[
 |u_A(x,y)|^2\le\frac{\E_A^2}{(2\pi h)^2}\sum_k\int_{\mathcal A_k,\ \arg\eta\in A}|e_k(x,|\eta|)|^2\dd\eta
 \lesssim\frac{\E_A^2}{h^2}\,b\int_{I}\sum_{\gamma\le\alpha_k^\tau<2\gamma}|e_k^\tau(x)|^2\dd\tau\lesssim\frac{\E_A^2}{h^2}\,b\,h\,\frac\lambda\gamma ,
\]
by the density bound~\eqref{eq:density}, since $A$ is contained in an interval of length $4b$. This is the first bound in~\eqref{eq:dim3}.

\subsection{Separated directions}
Since $\dist(A,B)\ge b$ and both $A$ and $B$ have diameter at most $b$, we may assume, up to exchanging $A$ and $B$, that
$$
 b\le\arg\eta'-\arg\eta\le4b
$$
for $\arg\eta\in A$ and $\arg\eta'\in B$. By Plancherel's formula in the tangential variable $y$, we have $\|u_Au_B\|_{L^2}^2=\int\|\Fh(u_Au_B)(\cdot,\zeta)\|_{L^2(\dd x)}^2\dd\zeta$, where
\[
 \Fh(u_Au_B)(x,\zeta)=\frac1{2\pi h}\sum_{k,l}\int f_k^A(\eta)\,f_l^B(\zeta-\eta)\,e_k(x,|\eta|)\,e_l(x,|\zeta-\eta|)\dd\eta .
\]
We fix $\zeta$, $k$ and $l$, and we would like to take the two frequencies as new variables in this integral. On the support of the integrand the map
\[
 \eta\longmapsto(\tau,\tau')=\bigl(E_k(|\eta|),E_l(|\zeta-\eta|)\bigr)\in I\times I
\]
is injective. Indeed, $E_k$ and $E_l$ are strictly increasing, and if we know $(\tau,\tau')$ we know the two radii $|\eta|=\rho_k(\tau)$ and $|\zeta-\eta|=\rho_l(\tau')$. In other words, $\eta$ belongs to the intersection of two circles. When this intersection contains two distinct points, they are symmetric with respect to the line $\R\zeta$, hence $\det(\eta,\zeta-\eta)$ is positive at one of them and negative at the other one. On the support of the integrand this determinant is positive, and there is only one possible $\eta$. The Jacobian in absolute value is $\mathcal J_{kl}=E_k'E_l'\,|\sin\angle(\eta,\zeta-\eta)|\simeq b$. We may now change variables, and as the square $I^2$ has area $4C_*^2h^2$, Cauchy--Schwarz gives
\[
 \|\Fh(u_Au_B)(\cdot,\zeta)\|_{L^2(\dd x)}^2\lesssim\iint_{I^2}\Bigl\|\sum_{k,l}c_{kl}\,e_k^\tau\,e_l^{\tau'}\Bigr\|_{L^2(\dd x)}^2\dd\tau\dd\tau',
 \qquad c_{kl}=\frac{f_k^A(\eta)f_l^B(\zeta-\eta)}{\mathcal J_{kl}},
\]
with $\eta=\eta_{kl}(\tau,\tau')$, and $c_{kl}=0$ outside the image of the change of variables. At this point $\tau$ and $\tau'$ are fixed, and we claim that the sums $\rho_k(\tau)+\rho_l(\tau')$ which occur here all lie in a short interval. Indeed, if $c_{kl}\ne0$, then $|\eta|=\rho_k(\tau)$, $|\zeta-\eta|=\rho_l(\tau')$ and the angle $\phi$ between $\eta$ and $\zeta-\eta$ belongs to $[b,4b]$. The law of cosines reads $(\rho_k+\rho_l)^2-|\zeta|^2=2\rho_k\rho_l(1-\cos\phi)$, with $\rho_k(\tau),\rho_l(\tau')\simeq1$ and $1-\cos\phi\lesssim b^2$. Therefore
$$
 \rho_k(\tau)+\rho_l(\tau')\in[|\zeta|,|\zeta|+Cb^2].
$$
By Remark~\ref{rem:gram-F}, $(e_k^\tau)_k$ and $(e_l^{\tau'})_l$ are two families of profiles, at frequencies $\tau$ and $\tau'$. We are in a position to use Lemma~\ref{lem:gram} with $W=Cb^2$, and then we go back to the variable $\eta$:
\[
 \|\Fh(u_Au_B)(\cdot,\zeta)\|_{L^2(\dd x)}^2\lesssim\frac{\G_\gamma(b^2)}\gamma\sum_{k,l}\int\frac{|f_k^A(\eta)f_l^B(\zeta-\eta)|^2}{\mathcal J_{kl}}\dd\eta
 \lesssim\frac{\G_\gamma(b^2)}{\gamma\,b}\sum_{k,l}\int|f_k^A(\eta)f_l^B(\zeta-\eta)|^2\dd\eta .
\]
It remains to integrate in $\zeta$, and we get the second bound in~\eqref{eq:dim3}.

\subsection{Neighbouring directions}
Let now $b<2\sqrt h$. Then $A\cup B$ lies in an interval of length $O(\sqrt h)$ and the Jacobian above degenerates: we compensate for this degeneracy by exploiting the small
measure of the sets over which we integrate. For fixed $\zeta$, let $\Lambda_{kl}$ be the set of the $\eta$ with $f_k^A(\eta)f_l^B(\zeta-\eta)\ne0$: $\Lambda_{kl}$ is contained in the intersection of an annulus of width $O(h)$ and of a sector of angle $O(\sqrt h)$, so $|\Lambda_{kl}|\lesssim h^{3/2}$. Moreover, by the law of cosines again, if $\Lambda_{kl}\ne\emptyset$ then $|\rho_k(1)+\rho_l(1)-|\zeta||\lesssim h\le\delta$.
To take advantage of this small measure, we need~\eqref{eq:gram}
uniformly in the choice of $\eta\in\Lambda_{kl}$ for each
pair $(k,l)$. Since the angle between $\eta$ and $\zeta-\eta$
is $O(\sqrt h)$, we have
$0\le|\eta|+|\zeta-\eta|-|\zeta|\lesssim h$,
so we may take $W=Ch$. For each $i=(k,l)$ with $\Lambda_{kl}\ne\emptyset$ we choose
$\eta_{kl}\in\Lambda_{kl}$, set
$$
 \rho_i=|\eta_{kl}|,\quad \rho'_i=|\zeta-\eta_{kl}|,\quad
 g_i=e_k(\cdot,\rho_i),\quad g'_i=e_l(\cdot,\rho'_i),\quad
 \tau_i=E_k(\rho_i),\quad \tau'_i=E_l(\rho'_i)\,,
$$
and we check that these are two families of profiles: by~\eqref{eq:flux}, $\rho_i=\rho_k(1)+O(h)$ and
$\rho'_i=\rho_l(1)+O(h)$, with
$\alpha_k^1,\alpha_l^1\simeq\gamma$. As we have seen,
$\rho_k(1)+\rho_l(1)=|\zeta|+O(h)$. Since the distinct
radii $\rho_k(1)$ are separated by at least $c\delta$
(Section~\ref{sec:modes}) and $h\le\delta$, there are only
$O(1)$ choices of $l$ for each $k$, and conversely.
Thus every interval of length $\delta$ contains a bounded
number of the $\rho_i$ and of the $\rho'_i$, counting
multiplicities, which proves \emph{(G1)}.
 For \emph{(G2)} and \emph{(G3)} we argue as in Remark~\ref{rem:gram-F}.

The last property, \emph{(G4)}, is not a consequence of~\eqref{eq:ortho}, because now $\tau_i$ varies with $i$, and we use Lemma~\ref{lem:almost-orth} instead. In $H=L^2(\R_+,(1+x)\dd x)$ we consider the self-adjoint Dirichlet realisation of $D_0=(1+x)^{-1}(1+h^2\partial_x^2)$: we have $\|g_i\|_H\simeq1$ by~\eqref{eq:ortho}, and by~\eqref{eq:mode-ode},
$$
 (D_0-\rho_i^2)g_i=\frac{1-\tau_i^2}{1+x}g_i=O_H(h)\,.
 $$
 Since $\rho_i\simeq1$, \emph{(G1)} implies that each interval
of length $\delta$ contains a bounded number of the $\rho_i^2$.
As $h\le\delta$, Lemma~\ref{lem:almost-orth} gives bounded
synthesis in $H$, hence in $L^2(\R_+)$, which proves
\emph{(G4)} for the $g_i$. We argue similarly for the $g'_i$.

Since the two profiles associated with each choice of
$\eta_{kl}$ have the same index $i=(k,l)$, we apply
Lemma~\ref{lem:gram} with $W=Ch$ and diagonal coefficients
$c_{ij}=c_i\mathbf 1_{i=j}$. As $h\le\delta$, we have
$\G_\gamma(Ch)\lesssim\sqrt\lambda$, hence by duality,
for $\|g\|_{L^2(\R_+)}=1$,
$$
 \sum_i|\langle g_i g'_i,g\rangle|^2
 \lesssim\frac{\sqrt\lambda}{\gamma}.
$$
The points $\eta_{kl}\in\Lambda_{kl}$ may be chosen arbitrarily and independently of each other, and the bound is uniform in these choices. We may therefore take the supremum over $\Lambda_{kl}$ in each term of the finite sum on the left. Let $B_{kl}(\eta)=\langle e_k(\cdot,|\eta|)e_l(\cdot,|\zeta-\eta|),g\rangle$. We obtain
$$
 \sum_{k,l}\int_{\Lambda_{kl}}|B_{kl}(\eta)|^2\dd\eta
 \le\sum_{k,l}|\Lambda_{kl}|\sup_{\eta\in\Lambda_{kl}}|B_{kl}(\eta)|^2
 \lesssim h^{3/2}\frac{\sqrt\lambda}{\gamma}.
$$
By Cauchy--Schwarz in $(k,l,\eta)$ we obtain
$$
 \big|\langle\Fh(u_Au_B)(\cdot,\zeta),g\rangle\big|^2
 \lesssim\frac{h^{3/2}}{h^2}\frac{\sqrt\lambda}{\gamma}
 \sum_{k,l}\int_{\Lambda_{kl}}|f_k^A(\eta)f_l^B(\zeta-\eta)|^2\dd\eta .
$$
We take the supremum over $g$ and integrate in $\zeta$: this yields $\|u_Au_B\|_2^2\lesssim h^{-1/2}\sqrt\lambda\,\gamma^{-1}\E_A^2\E_B^2$. For $b^2\le4h\le4\delta$ we have $\G_\gamma(b^2)\simeq\sqrt\lambda$, and $h^{-1/2}\lesssim b^{-1}$, hence we have obtained the second bound in~\eqref{eq:dim3} for $b<2\sqrt h$ as well. We may now apply Lemma~\ref{lem:sum}, which proves Theorem~\ref{th:cells} for $\Omega_3$, and~\eqref{eq:main} for $\Pgl(I)$ follows when we sum over $\gamma$. \qed

\section{A bilinear estimate for transversal families of waves}\label{sec:trans}

In Section~\ref{sec:trans} and the first two subsections of Section~\ref{sec:flat}, and in Section~\ref{sec:sphere-n}, $n\ge4$; thus $d\ge2$. Until the end of the proof of Proposition~\ref{prop:bilinear} we allow $q$ to vary. After rescaling, the tangential factors associated with two sets of directions at angle $b$ are families of waves on $\R^{1+d}$ with group velocities in two separated balls. Their phases may depend on the normal mode and, on the sphere, on the space-time location. We formulate the bilinear estimate under four assumptions, \emph{(W1)--(W4)}, covering both cases.

\subsection{Setting and statement}
Points of $\R^{1+d}$ are denoted by $X=(T,Z)$, and we call $T$ the time. We are given $C_0\ge1$, a small number $\epsilon>0$, $R\in[1,\infty]$, two points $v_1,v_2\in\R^d$ with $|v_i|\le C_0$ and $|v_1-v_2|\ge C_0^{-1}$, and two finite sets $\mathcal K_1$, $\mathcal K_2$. When the same indices occur in both families, we take two disjoint copies of the index set, so that $U_k$ always refers to the operator of the family under consideration. For $i=1,2$ and $k\in\mathcal K_i$ we are given a Hilbert space $\mathsf H_k$, a linear map $U_k$ from $\mathsf H_k$ to the continuous functions on $\R^{1+d}$ which vanish for $|T|>R$ and, for $c\in\R^{1+d}$ and $w\in B(v_i,4\epsilon)$, a point $p_k(c,w)=(-\varpi_k(c,w),\eta_k(c,w))$ of $\R\times\R^d$, smooth in $w$, with
\begin{equation}\label{eq:freq}
 |\partial_w^\beta p_k|\le C_\beta,\qquad |\partial_w\eta_k-\varrho_kI|\le\epsilon,\qquad \partial_w\varpi_k=(\partial_w\eta_k)^{\mathsf T}w,
\end{equation}
for some numbers $\varrho_k\in[C_0^{-1},C_0]$. The last relation says that $\Sigma_{k,c}=\{p_k(c,w):|w-v_i|\le3\epsilon\}$ is a piece of a graph $\{(-Q(\eta),\eta)\}$ on which $\nabla Q(\eta_k(c,w))=w$: the point $p_k(c,w)$ is the space-time frequency, near $c$, of the waves of the family which travel with the velocity $w$. We write $\mathcal H_i=\bigoplus_{k\in\mathcal K_i}\mathsf H_k$, with norm $\|a\|^2=\sum_k\|a_k\|^2$, and $|Ua|_{\lt}^2=\sum_k|U_ka_k|^2$. The properties are the following, for $i=1,2$ and $k\in\mathcal K_i$, with constants independent of $k$, of $R$ and of the number of elements of $\mathcal K_i$.
\begin{itemize}
\item[(W1)] \emph{Fixed time.} $\|U_ka(T,\cdot)\|_{L^2(\R^d)}+\|U_ka(T,\cdot)\|_{L^\infty(\R^d)}\le C_0\|a\|$ for all $T$ and $a\in\mathsf H_k$.
\end{itemize}
Then $U_ka(X)=\langle a,\mathsf e_{k,X}\rangle$ with $\|\mathsf e_{k,X}\|\le C_0$, and $K_k(X,X')=\langle\mathsf e_{k,X'},\mathsf e_{k,X}\rangle$ is the kernel of $U_kU_k^*$. For $R=\infty$ we define $U_k^*$ by duality on $L^2$ functions with compact support in time.
\begin{itemize}
\item[(W2)] \emph{Decay.} For all $\varsigma>0$ and $N$, $|K_k(X,X')|\le C_{N,\varsigma}(1+|X-X'|)^{-N}$ whenever $|Z-Z'-(T-T')v|\ge\varsigma|X-X'|$ for all $v\in B(v_i,2\epsilon)$.
\item[(W3)] \emph{Kernel between two cubes.} For every $\vartheta\in(0,1]$ there is $r_\vartheta$ such that, if $r_\vartheta\le r\le\sqrt{2R}$ and $c,c'\in\R^{1+d}$ satisfy $\vartheta r^2\le|T_c-T_{c'}|\le2r^2$ and $w=(Z_c-Z_{c'})/(T_c-T_{c'})\in B(v_i,3\epsilon)$, then
\[
 K_k(c+ru,c'+ru')=r^{-d}\,e^{ir(p_k(c,w)\cdot u-p_k(c',w)\cdot u')}\,B(u,u'),\qquad u,u'\in[-1,1]^{1+d},
\]
where $B$, which depends on $k,c,c',r$, satisfies $|\partial^\beta B|\le C_{\beta,\vartheta}$.
\item[(W4)] \emph{Localisation.} There is $\chi\in\mathcal S(\R^{1+d})$ with $|\chi|\ge1$ on $[-\frac12,\frac12]^{1+d}$ and the following property. For $c\in\R^{1+d}$, $r\ge1$ and $g\in\mathcal H_i$, let $\chi_c=\chi((\cdot-c)/r)$ and
\[
 \mathsf n_c(g)^2=\sum_{j\in\mathcal K_i}\int\bigl(1+r\dist(\Xi,\Sigma_{j,c})\bigr)^2\,\bigl|\widehat{\chi_cU_jg_j}(\Xi)\bigr|^2\dd\Xi .
\]
Let $1\le r\le\sqrt{2R}$, $H\ge r$, $\varsigma>0$, and let $\mathcal C$ be a finite subset of $r\Z^{1+d}$ such that
\begin{equation}\label{eq:transv}
 |Z_c-Z_{c'}-(T_c-T_{c'})v|\ge\varsigma|c-c'|\quad\text{for all }v\in B(v_i,2\epsilon),\ \text{whenever }c,c'\in\mathcal C,\ |c-c'|\ge H .
\end{equation}
Then $\sum_{c\in\mathcal C}\mathsf n_c(g)^2\le C_\varsigma H\|g\|^2$.
\end{itemize}
Here $\widehat f(\Xi)=(2\pi)^{-(1+d)/2}\int e^{-iX\cdot\Xi}f(X)\dd X$. Let us explain the meaning of~\eqref{eq:transv}. Consider a line of velocity $v\in B(v_i,2\epsilon)$, and the centres in $\mathcal C$ of the cubes of side $r$ which meet this line. For two such centres the left hand side of~\eqref{eq:transv} is $O(r)$, and $r\le H$. Hence these centres form a set of diameter $O_\varsigma(H)$.

For plane waves we will choose $\widehat\chi$ compactly supported.
The weight in the definition of $\mathsf n_c$ is then bounded on the support of $\widehat{\chi_cU_jg_j}$, and \emph{(W4)} follows from the local energy estimate of Lemma~\ref{lem:local} below. For spherical harmonics the characteristic surface $\Sigma_{j,c}$ depends on $c$, and we will also need to control the distance to it. We will use \emph{(W4)} in the proof of~\eqref{eq:main-cross}, with $r=\sqrt L$ and $H=C\mathsf d\,r$. There $L$ is the time separation, and $\mathsf d/r$ is the dyadic scale at which we estimate the distance to the characteristic surface.

\begin{prop}\label{prop:bilinear}
Let $d\ge2$ and $\frac{d+3}{d+1}<q\le\infty$. There is $\epsilon_0>0$, depending only on $d$ and $C_0$, such that if $\epsilon\le\epsilon_0$ and \emph{(W1)--(W4)} hold for both families, then, for all $a\in\mathcal H_1$ and $g\in\mathcal H_2$,
\begin{equation}\label{eq:bilinear}
 \bigl\||Ua|_{\lt}\,|Ug|_{\lt}\bigr\|_{L^q(\R^{1+d})}\le C\,\|a\|\,\|g\| ,
\end{equation}
where $C$ depends only on $d$, $q$, $C_0$, $\epsilon$ and the constants in~\eqref{eq:freq} and \emph{(W2)--(W4)}.
\end{prop}

Consider the paraboloid, with a single phase $Q(\xi)=|\xi|^2/2$ in each family. For two disjoint compact subsets, the estimate in this open range is due to Tao~\cite[Theorem~1.1]{Tao}, following Wolff's work on the cone~\cite{Wolff}. In our applications we need $q=\frac p2=\frac{3d+8}{3d+2}$, which is strictly larger than $\frac{d+3}{d+1}$. We refer to Tao, Vargas and Vega~\cite{TVV} for the bilinear approach to restriction, to Lee~\cite{Lee} for variable coefficients, and to~\cite{Bej} for bilinear estimates on general hypersurfaces under a transversality assumption. Candy~\cite[Theorem~1.2 and Remark~1.3]{Candy} treats vector-valued waves, with one phase for all the components of each wave. For two nondegenerate Hamiltonian flows, under their wave packet and transversality assumptions, Schippa and Tataru~\cite[Theorem~2.13]{ST} obtain a local estimate at $\frac{d+3}{d+1}$, with an arbitrarily small positive power of the radius, for fixed transversality.

Before we turn to the proof of the proposition, we derive from \emph{(W1)} and \emph{(W2)} a local energy estimate. We will use it in both models to verify \emph{(W4)}.

\begin{lemma}[Local energy]\label{lem:local}
Assume \emph{(W1)} and \emph{(W2)}. Let $r\ge1$, $H\ge r$, $\varsigma>0$, and let $\mathcal C\subset r\Z^{1+d}$ satisfy~\eqref{eq:transv}.
Then, for $j\in\mathcal K_i$ and $g\in\mathsf H_j$,
$$
 \sum_{c\in\mathcal C}\|U_jg\|_{L^2(c+[-r,r]^{1+d})}^2\le C_\varsigma H\|g\|^2 .
$$
\end{lemma}
\begin{proof}
By monotone convergence we may assume that $\mathcal C$ is finite, as long as our constants do not depend on the number of cubes. These cubes have bounded overlap, hence it is enough to estimate $\|U_jg\|_{L^2(E)}^2$, where $E$ is their union. By the usual $TT^*$ argument, we have to bound the norm of $\mathbf 1_{E}U_jU_j^*\mathbf 1_{E}$, whose kernel is $K_j(X,X')$ restricted to $E\times E$. Where $|T-T'|\le C_3H$ we do not need any decay: by \emph{(W1)}, for fixed $T$ and $T'$ this kernel defines an operator of norm at most $C_0^2$ on $L^2(\R^d)$, and Schur's test in the time variable gives $O(H)$. Let now $X,X'\in E$ with $|T-T'|>C_3H$, and let $c,c'\in\mathcal C$ be centres of cubes containing $X$ and $X'$ respectively. If $C_3$ is large, depending on $d$, $C_0$ and $\varsigma$, then $|c-c'|\ge\frac12|X-X'|\ge H$, and from~\eqref{eq:transv} we get $|Z-Z'-(T-T')v|\ge\frac\varsigma4|X-X'|$ for $v\in B(v_i,2\epsilon)$. We may then use \emph{(W2)}, and by Schur's test this part of the kernel has norm $O(1)$.
\end{proof}

\subsection{Duality and a Cotlar--Stein type summation argument}
We first consider $\frac{d+3}{d+1}<q\le2$. For a bounded function $F=(F_{kj})$ on $\R^{1+d}$ with compact support and with values in $\lt(\mathcal K_1\times\mathcal K_2)$, let $A_F:\mathcal H_2\to\mathcal H_1$ be the operator defined by
\[
 \langle A_Fg,a\rangle_{\mathcal H_1}=\int_{\R^{1+d}}\sum_{k,j}F_{kj}\;U_jg_j\;\overline{U_ka_k}\dd X ,
\]
and let $\|F\|_\nu$ be the norm of $L^\nu(\R^{1+d};\lt)$. In other words,
$$
 (A_Fg)_k=U_k^*\left(\sum_j F_{kj}U_jg_j\right).
$$
Since
$$
 |Ua|_{\lt}^2|Ug|_{\lt}^2=\sum_{k,j}|U_jg_j\,\overline{U_ka_k}|^2,
$$
duality in $L^q(\R^{1+d};\lt(\mathcal K_1\times\mathcal K_2))$ shows that~\eqref{eq:bilinear} is equivalent to $\|A_F\|\le C\|F\|_{q'}$.

We need a best constant which is finite a priori. When $R=\infty$ we therefore restrict all test functions in the definitions of $\mathsf B$ and $\mathsf D(L)$ below to $|T|\le R_1<\infty$, and when $R<\infty$ we simply take $R_1=R$. Let $\mathsf B$ be the supremum of $\|A_F\|/\|F\|_{q'}$ over these functions $F\ne0$. For each $T$, \emph{(W1)} tells us that the product $|Ua|_{\lt}|Ug|_{\lt}$ has norm at most $C_0^2\|a\|\|g\|$ in $L^1(\R^d)$ and in $L^\infty(\R^d)$. Hence, if $F$ vanishes for $T$ outside an interval $I$,
\begin{equation}\label{eq:apriori}
 \|A_F\|\le C_0^2|I|^{1/q}\|F\|_{q'},\qquad \|A_F\|\le C_0^2|I|\,\|F\|_\infty .
\end{equation}
In particular $\mathsf B\le C_0^2(2R_1)^{1/q}<\infty$, but this bound blows up with $R_1$, and we have to prove that $\mathsf B$ is in fact bounded independently of $R_1$. Let us choose an integer $m$ such that $2m\ge q'$. We will need this in the proof of Lemma~\ref{lem:summation}, when we sum over the time intervals and use that $\ell^{q'}\subset\ell^{2m}$. We also set $\vartheta=1/(16m)$. For $L\ge2$ let $\mathsf D(L)$ be the least number such that
\[
 \|A_F^*A_{F'}\|+\|A_FA_{F'}^*\|\le\mathsf D(L)^2\|F\|_{q'}\|F'\|_{q'}
\]
whenever $F$ and $F'$ vanish for $T$ outside $I$ and $I'$ respectively, where $I$ and $I'$ are intervals contained in an interval of length $L$, with $\dist(I,I')\ge\vartheta L$.

\begin{lemma}[Summation over the durations]\label{lem:summation}
$\mathsf B^2\le C\bigl(1+\sum_{j\ge0}\mathsf D(2^{j+1})^2\bigr)$, with $C$ depending only on $m$ and $C_0$.
\end{lemma}
\begin{proof}
We write $A_F=\int A_F(T)\dd T$, where $A_F(T)$ is defined by integration in $Z$ at time $T$. We would like to expand $(A_F^*A_F)^m$ as an integral over $2m$ time variables. After pairing with two vectors of $\mathcal H_2$, the integrand is a finite sum of products of entries of $F$ or their conjugates, kernels $K_k$, $k\in\mathcal K_1$, and $K_j$, $j\in\mathcal K_2$, and two evaluations of the waves. The kernels are separately continuous, and all these factors are bounded, by \emph{(W1)} and our assumptions on $F$. As $F$ has compact support, we may use Fubini's theorem to get, in the weak sense,
\[
 (A_F^*A_F)^m=\int A_F(T_1)^*A_F(T_2)\cdots A_F(T_{2m-1})^*A_F(T_{2m})\dd T_1\cdots\dd T_{2m}.
\]
In such a product we would like to find two consecutive factors whose times are well separated, and for this we use a Whitney-type decomposition of $\R^{2m}$ away from the diagonal. For $L\in\{1,2,4,\dots\}$ we call \emph{$L$-intervals} the intervals $[jL,(j+1)L)$, $j\in\Z$, and we denote by $J^+$ the right neighbour of an $L$-interval $J$. The \emph{class} of $(T_1,\dots,T_{2m})$ is the smallest $L$ such that all the $T_i$ lie in $J\cup J^+$ for some $L$-interval $J$. For a set $E$ of times let $F_E=F\mathbf 1_{T\in E}$.

\emph{Class $1$.} We integrate over the union of the sets $(J\cup J^+)^{2m}$, where $J$ is a unit interval. Two of these sets can only meet if the intervals $J$ are consecutive, and then they meet along $(J^+)^{2m}$, which we have to subtract. The part of the integral over the tuples of class $1$ is therefore $\sum_J(A_{F_{J\cup J^+}}^*A_{F_{J\cup J^+}})^m-\sum_J(A_{F_J}^*A_{F_J})^m$. On such short intervals~\eqref{eq:apriori} is all we need, and the norm is at most
\[
 2\bigl(C_0^2\,2^{1/q}\bigr)^{2m}\sum_J\|F_{J\cup J^+}\|_{q'}^{2m}\le C\|F\|_{q'}^{2m},
\]
where we used that $\sum_J\|F_{J\cup J^+}\|_{q'}^{q'}=2\|F\|_{q'}^{q'}$ and $2m\ge q'$.

\emph{Class $L>1$.} Let $J$ be an $L$-interval. We cut $J\cup J^+$ into $32m$ consecutive half-open intervals of length $\vartheta L$, so that each of the four $\frac L2$-intervals consists of $8m$ of them. Consider the products $I_1\times\cdots\times I_{2m}$ of such intervals. We retain those for which the $I_i$ are not all contained in two adjacent $\frac L2$-intervals: as dyadic intervals are nested, we have excluded precisely the tuples of smaller class. Moreover, each of $J$ and $J^+$ contains at least one of the $I_i$, hence we recover $J$ from the smallest time. When $J$ varies, the products which we retained are thus disjoint, and together they form the set of all tuples of class $L$.

Let $t_i$ be the centre of $I_i$. Since at least one entire
$\frac L2$-interval separates the leftmost and rightmost
of the $I_i$, we have
\[
 \frac L2\le\max_i t_i-\min_i t_i
 \le\sum_{i=1}^{2m-1}|t_{i+1}-t_i|.
\]
Thus $|t_{i+1}-t_i|>4\vartheta L$ for some $i$, since
$\vartheta=1/(16m)$. As each interval has length $\vartheta L$,
we get $\dist(I_i,I_{i+1})>3\vartheta L$. The same pair works
throughout the product of intervals, and the separation suffices
to apply the definition of $\mathsf D(2L)$.

For each $J$ there are at most $(32m)^{2m}$ such products of intervals, and we have to bound the norm of the operator $A_{F_{I_1}}^*A_{F_{I_2}}\cdots A_{F_{I_{2m}}}$ for each of them. We use $\mathsf D(2L)$ for our two consecutive factors, and for the $2m-2$ other ones we use the definition of $\mathsf B$. This norm is therefore at most
\[
 \mathsf B^{2m-2}\mathsf D(2L)^2\prod_i\|F_{I_i}\|_{q'}\le\mathsf B^{2m-2}\mathsf D(2L)^2\|F_{J\cup J^+}\|_{q'}^{2m}.
\]
We sum over $J$ as we did for the class $1$, and then over the classes, to get
\[
 \|A_F\|^{2m}=\|(A_F^*A_F)^m\|\le C\Bigl(1+\mathsf B^{2m-2}\sum_{j\ge0}\mathsf D(2^{j+1})^2\Bigr)\|F\|_{q'}^{2m}.
\]
Now we take the supremum over $F$, and we have $\mathsf B^{2m}$ on the left. If the first term on the right is the larger one, then $\mathsf B^2\lesssim 1$. If not, we divide by $\mathsf B^{2m-2}$, which we may do because $\mathsf B$ is finite, and because there is nothing to prove if it is zero.
\end{proof}
\begin{rmq}
    Notice that $(A_F^*A_F)^m$ is expanded for a single integer $m$, with $2m\ge q'$.
In a product of time intervals of class $L>1$ we only use the separation for one pair of consecutive factors, in the order $A_F^*A_{F'}$ or $A_FA_{F'}^*$, for which we have the bound $\mathsf D(2L)^2$. For each of the other factors we use $\mathsf B$, and for class $1$ we use~\eqref{eq:apriori}. We never need an estimate at intermediate time scales.
  \end{rmq}

\subsection{Almost orthogonality for time-separated intervals}

\begin{lemma}[Almost orthogonality]\label{lem:crossed}
Assume \emph{(W1)--(W4)} for both families, with $\epsilon\le\epsilon_0(d,C_0)$, and let $\vartheta\in(0,1]$. There are $L_\vartheta$ and $C_\vartheta$, depending only on $\vartheta$, $d$, $C_0$, $\epsilon$ and the constants in~\eqref{eq:freq} and \emph{(W2)--(W4)}, with the following property. Let $I_1,I_2\subset[-R,R]$ be intervals, let $L$ be the length of the smallest interval containing both, and assume that $L\ge L_\vartheta$ and $\dist(I_1,I_2)\ge\vartheta L$. If $F_1$ and $F_2$ vanish for $T$ outside $I_1$ and $I_2$ respectively, then
\[
 \|A_{F_1}^*A_{F_2}\|+\|A_{F_1}A_{F_2}^*\|\le C_\vartheta\,L^{\frac{1-d}2}\,\|F_1\|_2\,\|F_2\|_2 .
\]
\end{lemma}

In this bound, the factor $L^{-d/2}$ comes from the dispersion of one family over the time $L$. For the other family we use transversality, which allows us to replace the trivial factor $L$ by $L^{1/2}$.

\begin{proof}
Let $g_1,g_2\in\mathcal H_2$ be two unit vectors. We estimate $\langle A_{F_2}g_2,A_{F_1}g_1\rangle$, and this takes care of $A_{F_1}^*A_{F_2}$. The operator $A_{F_1}A_{F_2}^*$ is dealt with in the same way, once we have exchanged the two families: the kernels are then the $K_j$, $j\in\mathcal K_2$, and we apply \emph{(W4)} to the first family. For $k\in\mathcal K_1$ we set $G_{i,k}=\sum_jF_{i,kj}\,U_jg_{i,j}$. Then $(A_{F_i}g_i)_k=U_k^*G_{i,k}$ and, by \emph{(W1)} for the second family,
\begin{equation}\label{eq:GG}
 \langle A_{F_2}g_2,A_{F_1}g_1\rangle=\sum_{k\in\mathcal K_1}\iint K_k(X,X')\,G_{2,k}(X')\,\overline{G_{1,k}(X)}\dd X\dd X',\qquad
 \sum_k\|G_{i,k}\|_{L^2}^2\le C_0^2\|F_i\|_2^2 .
\end{equation}
Let $r=\sqrt L$. We cut $\R^{1+d}$ into the cubes $\mathsf q_c=c+[-\frac r2,\frac r2)^{1+d}$, $c\in r\Z^{1+d}$, and we only have to consider the pairs $(c,c')$ such that $\mathsf q_c$ meets the support of $F_1$ and $\mathsf q_{c'}$ that of $F_2$. For such a pair we have $\frac\vartheta2r^2\le|T_c-T_{c'}|\le2r^2$ if $L_\vartheta$ is large, and we may define $w_{cc'}=(Z_c-Z_{c'})/(T_c-T_{c'})$.

\emph{Pairs with $w_{cc'}\notin B(v_1,3\epsilon)$.} None of the waves of the first family travels with such a velocity. More precisely, for $X\in\mathsf q_c$ and $X'\in\mathsf q_{c'}$ the assumption of \emph{(W2)} holds with some $\varsigma=\varsigma(\epsilon,C_0,\vartheta)$, and we also have $|X-X'|\ge\frac\vartheta8(L+|Z-Z'|)$.
By Schur's test and~\eqref{eq:GG}, all these pairs together contribute $O_N(L^{-N})\|F_1\|_2\|F_2\|_2$.

\emph{Pairs with $w=w_{cc'}\in B(v_1,3\epsilon)$.} Here we have to use \emph{(W3)}, with $\frac\vartheta2$. We do not know much about $B$, except that all its derivatives are bounded. This is enough to separate the variables $u$ and $u'$. Indeed, let $\beta\in C_c^\infty((-1,1)^{1+d})$ be equal to one on $[-\frac12,\frac12]^{1+d}$. We may expand $\beta(u)\beta(u')B(u,u')$ in a Fourier series of period $2$ in each variable, whose coefficients $\widehat B_{\mu\mu'}$, $\mu,\mu'\in\Z^{1+d}$, are $O_N((1+|\mu|+|\mu'|)^{-N})$, uniformly. In~\eqref{eq:GG}, the pair $(c,c')$ and the index $k$ then give $r^{-d}\sum_{\mu,\mu'}\widehat B_{\mu\mu'}\,\overline{\mathcal I_1}\,\mathcal I_2$, where
\[
 \mathcal I_1=\int_{\mathsf q_c}e^{-i(p_k(c,w)+\pi\mu/r)\cdot(X-c)}\,G_{1,k}(X)\dd X ,\qquad
 \mathcal I_2=\int_{\mathsf q_{c'}}e^{-i(p_k(c',w)-\pi\mu'/r)\cdot(X-c')}\,G_{2,k}(X)\dd X .
\]
We only deal with the first integral, as the second one has the same form. In \emph{(W4)} we control the waves multiplied by $\chi_c$, and we would like to make this function appear.
This is possible because $|\chi_c|\ge1$ on $\mathsf q_c$: if we set $\widetilde F_{kj}=\mathbf 1_{\mathsf q_c}e^{-i\pi\mu\cdot(X-c)/r}F_{1,kj}/\chi_c$, then $|\widetilde F_{kj}|\le|F_{1,kj}|\mathbf 1_{\mathsf q_c}$ and we have $e^{-i\pi\mu\cdot(X-c)/r}G_{1,k}=\sum_j\widetilde F_{kj}\cdot\chi_cU_jg_{1,j}$ on $\mathsf q_c$. By Plancherel's formula,
\[
 |\mathcal I_1|=\Bigl|\sum_j\int\widehat{\widetilde F_{kj}}\bigl(p_k(c,w)-\Xi\bigr)\,\widehat{\chi_cU_jg_{1,j}}(\Xi)\dd\Xi\Bigr| .
\]
We know how to control $\widehat{\chi_cU_jg_{1,j}}$ far from the characteristic surface, with the weight from the definition of $\mathsf n_c$, and this suggests cutting the integral according to the distance from $\Xi$ to $\Sigma_{j,c}$. For dyadic $\mathsf d\ge1$, we restrict to $1+r\dist(\Xi,\Sigma_{j,c})\in[\mathsf d,2\mathsf d)$ and use Cauchy--Schwarz in $(j,\Xi)$. Defining $\mathsf f_{1,c,\mathsf d}$ by
\[
 \mathsf f_{1,c,\mathsf d}(w)^2=\sum_j\int_{r\dist(\Xi,\Sigma_{j,c})\le2\mathsf d}\bigl|\widehat{\widetilde F_{kj}}\bigl(p_k(c,w)-\Xi\bigr)\bigr|^2\dd\Xi ,
\]
we get $|\mathcal I_1|\le\mathsf n_c(g_1)\sum_{\mathsf d}\mathsf d^{-1}\mathsf f_{1,c,\mathsf d}(w)$. Replacing $F_1$, $\mu$ and $c$ by $F_2$, $-\mu'$ and $c'$ in these definitions, we also get $|\mathcal I_2|\le\mathsf n_{c'}(g_2)\sum_{\mathsf d}\mathsf d^{-1}\mathsf f_{2,c',\mathsf d}(w)$.

\emph{The main inequality.} Let us fix $k$, $\mu$ and $\mathsf d$. We claim that, if we sum over the pairs considered here,
\begin{equation}\label{eq:main-cross}
 \sum_{c,c'}\mathsf f_{1,c,\mathsf d}(w_{cc'})^2\,\mathsf n_{c'}(g_2)^2\le C\,\mathsf d\,r\sum_j\|F_{1,kj}\|_{L^2}^2 .
\end{equation}
We change variables and set $\Xi'=p_k(c,w_{cc'})-\Xi$. The left side becomes
\[
 \sum_c\sum_j\int\bigl|\widehat{\widetilde F_{kj}}(\Xi')\bigr|^2\sum_{c'\in\mathcal C}\mathsf n_{c'}(g_2)^2\dd\Xi' ,
\]
where $\mathcal C=\mathcal C(c,j,\Xi')$ is the finite set of those $c'$ for which $(c,c')$ is one of the pairs considered here and $r\dist(p_k(c,w_{cc'})-\Xi',\Sigma_{j,c})\le2\mathsf d$.
Notice that $p_k(c,w_{cc'})$ and $\Sigma_{j,c}$ refer to the same centre $c$. Suppose that we know~\eqref{eq:transv} for this set and for $v\in B(v_2,2\epsilon)$, with $H=C\mathsf d r$ and $\varsigma=\varsigma(C_0)$. Then we may apply \emph{(W4)} to the full vector $g_2$, which tells us that the inner sum is at most $C\mathsf d r$, uniformly in $c,j,\Xi'$. Since $\sum_c\sum_j\|\widetilde F_{kj}\|_2^2\le\sum_j\|F_{1,kj}\|_2^2$, \eqref{eq:main-cross} follows from Plancherel's formula. We are thus reduced to proving~\eqref{eq:transv} for each of these sets.

All points of $\mathcal C$ are at distance at most $C_4L$ from $c$. If $\mathsf d\ge\epsilon r$ there is nothing to prove, as we may take $H=3C_4\mathsf dr/\epsilon$, which is larger than the diameter of $\mathcal C$. Let $\mathsf d<\epsilon r$ and let $c'_1,c'_2\in\mathcal C$, with slopes $w_1,w_2\in B(v_1,3\epsilon)$. As $\Sigma_{j,c}$ is compact, there are $w'_1,w'_2$ with $|w'_a-v_2|\le3\epsilon$ and $|p_k(c,w_a)-\Xi'-p_j(c,w'_a)|\le2\mathsf d/r$, $a=1,2$. We take the difference, so that $\Xi'$ disappears:
\[
 \bigl|\bigl[p_k(c,w_1)-p_k(c,w_2)\bigr]-\bigl[p_j(c,w'_1)-p_j(c,w'_2)\bigr]\bigr|\le4\mathsf d/r .
\]
Let $\Delta\eta=\eta_k(c,w_1)-\eta_k(c,w_2)$ and $\Delta\eta'=\eta_j(c,w'_1)-\eta_j(c,w'_2)$. If we integrate~\eqref{eq:freq} on the segments, we see that the first bracket is $(-v_1\cdot\Delta\eta+O(\epsilon|\Delta\eta|),\Delta\eta)$, while the second one is $(-v_2\cdot\Delta\eta'+O(\epsilon|\Delta\eta'|),\Delta\eta')$. Looking at the last $d$ components we get $|\Delta\eta-\Delta\eta'|\le4\mathsf d/r$, and then the first component gives $|(v_1-v_2)\cdot\Delta\eta|\lesssim\epsilon|\Delta\eta|+\mathsf d/r$. We also know that $\Delta\eta=\varrho_k(w_1-w_2)+O(\epsilon|w_1-w_2|)$.
With $e=(v_1-v_2)/|v_1-v_2|$, we have therefore proved that
\begin{equation}\label{eq:e-w}
 |e\cdot(w_1-w_2)|\le C\bigl(\epsilon|w_1-w_2|+\mathsf d/r\bigr).
\end{equation}
This is what we need to go back to the cubes. By definition of the slopes, $Z_{c'_a}-Z_c=(T_{c'_a}-T_c)w_a$. Let $\Delta T$, $\Delta Z$ be the components of $c'_1-c'_2$. For $v\in B(v_2,2\epsilon)$ we have
\[
 \Delta Z-\Delta T\,v=(T_{c'_1}-T_c)(w_1-w_2)+\Delta T\,(w_2-v),\qquad w_2-v=v_1-v_2+O(\epsilon),
\]
where $|T_{c'_1}-T_c||w_1-w_2|=|\Delta Z-\Delta T\,w_2|\lesssim|c'_1-c'_2|$ and $|T_{c'_1}-T_c|\le2r^2$. We take the scalar product with $e$, and~\eqref{eq:e-w} gives
\[
 |\Delta Z-\Delta T\,v|\ge C_0^{-1}|\Delta T|-C\epsilon|c'_1-c'_2|-C\mathsf dr .
\]
If $|\Delta Z|\ge2(C_0+1)|\Delta T|$ we do not even need this, as $|\Delta Z-\Delta T\,v|\ge\frac12|\Delta Z|\ge\frac13|c'_1-c'_2|$. If not, then $|c'_1-c'_2|\lesssim|\Delta T|$, and for $\epsilon\le\epsilon_0(d,C_0)$ the last inequality gives~\eqref{eq:transv} as soon as $|c'_1-c'_2|\ge C\mathsf dr$. This proves~\eqref{eq:main-cross}. We will also need the sum of $\mathsf f_{2,c',\mathsf d'}(w_{cc'})^2\mathsf n_c(g_1)^2$. For this one we fix $c',j,\Xi'$ and sum over $c$ such that
$$
 r\dist\bigl(p_k(c',w_{cc'})-\Xi',\Sigma_{j,c'}\bigr)\le2\mathsf d'.
$$
We have $w_{c'c}=w_{cc'}$, and we may repeat the same argument, where $p_k$ and $p_j$ are now evaluated at $c'$.
We get~\eqref{eq:main-cross} with $F_2$ and $\mathsf d'$ in place of $F_1$ and $\mathsf d$.

\emph{Conclusion.} We use Cauchy--Schwarz over the pairs $(c,c')$, in such a way that each $\mathsf f$ goes with the factor $\mathsf n$ of the other cube, and then~\eqref{eq:main-cross}:
\[
 \sum_{c,c'}|\mathcal I_1||\mathcal I_2|\le\sum_{\mathsf d,\mathsf d'}\frac{C\sqrt{\mathsf d\mathsf d'}\,r}{\mathsf d\mathsf d'}\Bigl(\sum_j\|F_{1,kj}\|_2^2\Bigr)^{1/2}\Bigl(\sum_j\|F_{2,kj}\|_2^2\Bigr)^{1/2}
 \lesssim r\Bigl(\sum_j\|F_{1,kj}\|_2^2\Bigr)^{1/2}\Bigl(\sum_j\|F_{2,kj}\|_2^2\Bigr)^{1/2}.
\]
It remains to sum over $\mu,\mu'$ and $k$. The previous bound is uniform in $\mu,\mu'$, and the coefficients satisfy $r^{-d}|\widehat B_{\mu\mu'}|\le C_Nr^{-d}(1+|\mu|+|\mu'|)^{-N}$, uniformly in $c,c'$ and $k$. We may therefore sum over $\mu,\mu'$ if we take $N>2(1+d)$. For the sum over $k$ we use Cauchy--Schwarz again. This gives the bound $Cr^{1-d}\|F_1\|_2\|F_2\|_2$, and at no point did we have to count the waves.
\end{proof}

\begin{proof}[Proof of Proposition~\ref{prop:bilinear}]
We have $2\le q'<(d+3)/2$. We first estimate $\mathsf D(L)$ for $L\ge L_\vartheta/\vartheta$. Let $F,F'$ be as in its definition, and intersect $I$ and $I'$ with $[-R_1,R_1]$; we may assume that both intersections are nonempty. These two intervals are still at distance at least $\vartheta L$, and the smallest interval which contains them has length $L'\in[\vartheta L,L]$. Let $g,g'$ be unit vectors. For the form $\langle A_{F'}g',A_Fg\rangle$ we have two bounds. Lemma~\ref{lem:crossed} gives $C_\vartheta L'^{\frac{1-d}2}\|F\|_2\|F'\|_2\le C'L^{\frac{1-d}2}\|F\|_2\|F'\|_2$, and~\eqref{eq:apriori} gives $C_0^4L^2\|F\|_\infty\|F'\|_\infty$. If $q'=2$ the first one is enough. If $q'>2$ we interpolate between the two: this is the three lines lemma applied to $z\mapsto\langle A_{F'_z}g',A_{F_{\bar z}}g\rangle$, with $F_z=|F|_{\lt}^{q'z/2-1}F$ where $|F|_{\lt}>0$ and $F_z=0$ elsewhere, and likewise for $F'$. We get the bound $CL^{2(1-\frac2{q'})+\frac{1-d}{q'}}\|F\|_{q'}\|F'\|_{q'}$, and the same holds for $A_FA_{F'}^*$. Hence $\mathsf D(L)^2\lesssim L^{2-(d+3)/q'}$, where the exponent is negative. For $2\le L<L_\vartheta/\vartheta$ we just use that $\mathsf D(L)\lesssim L^{1/q}$, by~\eqref{eq:apriori}. The series in Lemma~\ref{lem:summation} therefore converges, and $\mathsf B\le C$ independently of $R_1$. If $R=\infty$, we may now let $R_1$ tend to infinity.

For $2<q\le\infty$, \eqref{eq:bilinear} follows from the case $q=2$ and the $L^\infty$ bound in \emph{(W1)}.
\end{proof}

From now on $q=\frac p2$ and $q'=\frac1{6\kap}=\frac{3d+8}6$. Let us say a word about the constants. In both applications $C_0$ is given by the bounds on the velocities, on their separation and on the numbers $\varrho_k$, and we fix it before we choose $\epsilon$. If the sum of the two norms in \emph{(W1)} is only bounded by $M\|a\|$, with $M\ge1$, we apply Proposition~\ref{prop:bilinear} to the operators multiplied by $\min(1,C_0/M)$. The kernels and the squares $\mathsf n_c(g)^2$ are multiplied by the square of this factor, hence~\eqref{eq:bilinear} holds for the original operators as well, with a constant which also depends on $M$. In both applications $M$ does not depend on the modes or on the scales.

\subsection{Plane waves}\label{sec:planewaves}
Let $C_0\ge2$, $0<b\le b_0$ and, for $k\in\mathcal K_1\cup\mathcal K_2$, let $\rho_k\in[\frac12,2]$. For $b|\xi|<\rho_k$ we set
\begin{equation}\label{eq:Qk}
 Q_k(\xi)=\frac{\rho_k-\sqrt{\rho_k^2-b^2|\xi|^2}}{b^2},\qquad \nabla Q_k(\xi)=\frac\xi{\sqrt{\rho_k^2-b^2|\xi|^2}},\qquad
 \xi_k(w)=\frac{\rho_kw}{\sqrt{1+b^2|w|^2}},
\end{equation}
so that $\nabla Q_k(\xi)=w$ if and only if $\xi=\xi_k(w)$. Let $v_1,v_2$ be as above and let $\chi_i\in C_c^\infty(B(v_i,\frac32\epsilon))$. We extend $\chi_i(\nabla Q_k(\xi))$ by zero for $b|\xi|\ge\rho_k$. For $k\in\mathcal K_i$ and $a\in L^2(\R^d)$ we define
\begin{equation}\label{eq:Uk-flat}
 U_ka(T,Z)=\frac1{(2\pi)^{d/2}}\int_{b|\xi|<\rho_k}e^{i(Z\cdot\xi-TQ_k(\xi))}\,\chi_i\bigl(\nabla Q_k(\xi)\bigr)\,a(\xi)\dd\xi .
\end{equation}

\begin{lemma}\label{lem:planewaves}
If $b_0$ is small enough, depending on $\epsilon$ and $C_0$, after the above normalisation the operators~$U_{k}$ defined by~\eqref{eq:Uk-flat} satisfy \emph{(W1)--(W4)} with $R=\infty$ and $p_k(c,w)=(-Q_k(\xi_k(w)),\xi_k(w))$, with constants depending only on $d$, $C_0$, $\epsilon$ and $\chi_1,\chi_2$.
Therefore~\eqref{eq:bilinear} holds for the operators $U_{k}$ if $\epsilon\le\epsilon_0$.
\end{lemma}
\begin{proof}
We first check that~\eqref{eq:freq} holds. The $Q_k$ are smooth functions on $|\xi|\le4C_0$, uniformly, and $\partial^2Q_k=\rho_k^{-1}I+O(b^2)$ as well as $\partial_w\xi_k=\rho_kI+O(b^2)$.
Since $\nabla Q_k(\xi_k(w))=w$, differentiating yields $\partial_w[Q_k(\xi_k(w))]=(\partial_w\xi_k)^{\mathsf T}w$, thus~\eqref{eq:freq} holds with $\varrho_k=\rho_k$.

The bounds in \emph{(W1)} follow from Plancherel's formula
and Cauchy--Schwarz, since the support in $\xi$ is contained
in $|\xi|\le 2(C_0+3\epsilon/2)$. For the remaining properties we will need the kernel of $U_kU_k^*$
\[
 K_k(X,X')=\frac1{(2\pi)^d}\int e^{i[(Z-Z')\cdot\xi-(T-T')Q_k(\xi)]}\,\bigl|\chi_i(\nabla Q_k(\xi))\bigr|^2\dd\xi\,.
\]
Since $\nabla Q_k(\xi)\in B(v_i,3\epsilon/2)$ on the support
of the amplitude, the geometric assumption in \emph{(W2)}
gives a lower bound on the gradient of the phase,
$|Z-Z'-(T-T')\nabla Q_k(\xi)|\ge\varsigma|X-X'|$.
All higher order derivatives of the phase are $O(|X-X'|)$,
so \emph{(W2)} follows by repeated integration by parts.
To prove \emph{(W3)}, let $\xi_w=\xi_k(w)$ be the critical
point of the phase when $X=c$ and $X'=c'$. Set $p=p_k(c,w)$
and $\phi(\xi)=w\cdot(\xi-\xi_w)-Q_k(\xi)+Q_k(\xi_w)$.
For $X=c+ru$ and $X'=c'+ru'$, the phase may be written as
\[
 (c-c')\cdot p+r(u-u')\cdot p+(T_c-T_{c'})\,\phi(\xi)+r(u-u')\cdot\bigl[(-Q_k(\xi),\xi)-p\bigr]\,.
\]
Here the first term is independent of $u,u'$ and the second one is the phase required by \emph{(W3)}. We provide an elementary stationary phase argument in order
to keep track of derivatives with respect to $u$ and $u'$: since $\nabla Q_k(\xi_w)=w$, $\phi$ vanishes at second order at $\xi_w$, and $|\nabla\phi(\xi)|=|w-\nabla Q_k(\xi)|\simeq|\xi-\xi_w|$ by uniform convexity. Let $M_\vartheta$ be a sufficiently large constant depending
on $\vartheta$: on the region $r|\xi-\xi_w|\le M_\vartheta$
we estimate the integral by absolute values, which gives
$O_\vartheta(r^{-d})$. On the region $r|\xi-\xi_w|\simeq M\ge M_\vartheta$ we take $r\xi$ as a variable: by our choice of $M_\vartheta$, the gradient of the phase is at least $c\vartheta M$, while its derivatives of order at least two are bounded, and integrations by parts give $O_{N,\vartheta}(r^{-d}M^{d-N})$. Each derivative in $u$ or $u'$ brings a factor $r[(-Q_k(\xi),\xi)-p]=O(M)$: for $j$ derivatives we take $N>d+j$, and we may sum over dyadic $M$. This proves \emph{(W3)}. For \emph{(W4)} we choose $\chi\in\mathcal S(\R^{1+d})$ such that $|\chi|\ge1$ on the unit cube and $\widehat\chi$ is supported in the unit ball.
Recall that in the present case $\Sigma_{j,c}$ is independent
of $c$ and is given by
$
 \Sigma_{j,c}=\{(-Q_j(\xi),\xi):|\nabla Q_j(\xi)-v_i|
 \le3\epsilon\}
$.
The Fourier transform of $U_jg_j$ is supported on the subset
of this graph where $\nabla Q_j(\xi)\in\supp\chi_i$ and when we multiply by $\chi_c$ we get a function whose Fourier transform is supported in a neighbourhood of size $\frac1r$ of this graph, hence $\mathsf n_c(g)^2\le4\sum_j\|\chi_cU_jg_j\|_2^2$.
Now, $\chi$ is a Schwartz function, and~\eqref{eq:transv} does not change if we translate $\mathcal C$ by $r\nu$, $\nu\in\Z^{1+d}$. By Lemma~\ref{lem:local}, for $N>d+1$,
\[
 \sum_{c\in\mathcal C}\|\chi_cU_jg_j\|_2^2
 \lesssim_N\sum_{\nu\in\Z^{1+d}}(1+|\nu|)^{-N}
 \sum_{c\in\mathcal C}\|U_jg_j\|_{L^2(\mathsf q_{c+r\nu})}^2
 \lesssim H\|g_j\|^2 ,
\]
which is \emph{(W4)}. The last assertion now follows from Proposition~\ref{prop:bilinear}.
\end{proof}

Since $Q_k(\xi)=|\xi|^2/(\rho_k+\sqrt{\rho_k^2-b^2|\xi|^2})$, we may also take $b=0$ in Lemma~\ref{lem:planewaves}. With $\rho_k=1$ and a single phase in each family, this gives Tao's estimate for the paraboloid, for every $q>(d+3)/(d+1)$: we only have to partition the two disjoint compact sets into finitely many caps of diameter at most $\epsilon$.

\section{Completion of the proof for the Friedlander model}\label{sec:flat}

\subsection{The extension estimate on unit cubes}
Let $n\ge4$. By~\eqref{eq:band-bound}, the first bound of
Theorem~\ref{th:cells} follows from the estimate
\begin{equation}\label{eq:flat-goal}
 \|\sU_\tau[c]\|_{L^p(\R_+\times K)}\le Ch^{-\sigma_n}\bigl(\lgam^{-\kap/2}+\gamma^{\kap/2}\bigr)\|c\|,
\end{equation}
uniformly in $\tau\in I$ and in the axis-parallel unit cube $K\subset\R^{n-1}$, for the extensions~\eqref{eq:extension} at frequency $\tau$. We fix $\tau$ and write $\rho_k=\rho_k(\tau)$. Let $y_K$ be the centre of $K$, fix $\chi_0\in\mathcal S(\R)$ with $|\chi_0|\ge1$ on $[-\frac12,\frac12]$ and $\widehat{\chi_0}$ supported in $[-\frac1{2n},\frac1{2n}]$, and put $\chi_K(y)=\prod_i\chi_0(y_i-y_{K,i})$. Then
\begin{equation}\label{eq:loc}
 \|\sU_\tau[c]\|_{L^p(\R_+\times K)}^2\le\bigl\|\chi_K^2\,\sU_\tau[c]^2\bigr\|_{L^q(\Omega_n)},
\end{equation}
and the restriction of $\chi_K^2$ to any line has its spectrum in $[-1,1]$. We take $b_0$ dyadic and $2\sqrt{h_0}\le b_0$.
Covering $S^d$ by finitely many caps, we may assume that the functions $c_k$ vanish outside a cap of diameter $\frac12b_0$, which we identify, by the orthogonal projection onto the tangent plane at its centre, with a subset of a cube $Q_0\subset\R^d$ of side $b_0$; this identification changes the distances by a factor $1+O(b_0^2)$.
We are in the setting of Lemma~\ref{lem:sum} with $\mathcal X=\Omega_n$, $D=d$, $U_A=\chi_K\sU_\tau[c\mathbf 1_A]$ and $\E_A=\|c\mathbf 1_A\|$. By~\eqref{eq:loc} and Lemma~\ref{lem:sum}, the estimate~\eqref{eq:flat-goal} follows from the first bound in~\eqref{eq:pair-s}:

\begin{prop}\label{prop:flat-pair}
There is $\epsilon_1>0$, depending only on $n$, such that, if $b_0$, $\gamma_0$ and $h_0$ are small enough, then for every dyadic $b\in[\sqrt h,b_0]$ and every pair $(A,B)$ admissible at the angle $b$,
\[
 \bigl\|\chi_K^2\,\sU_\tau[c\mathbf 1_A]\,\sU_\tau[c\mathbf 1_B]\bigr\|_{L^q(\Omega_n)}\le C\Bigl(\frac{\G_\gamma(b^2)}\gamma\Bigr)^{6\kap}C_q(b)\,\|c\mathbf 1_A\|\,\|c\mathbf 1_B\| .
\]
\end{prop}
\begin{proof}
\emph{Coordinates.} We intersect $A$ and $B$ with the projection of the cap and identify them with their inverse images on $S^d$. We may assume that both are nonempty, and we fix a direction $e\in A$. We write $y=\sigma e+z$ and $\theta=\sqrt{1-|\vartheta|^2}\,e+\vartheta$ with $z,\vartheta\in e^\perp\cong\R^d$. On $A\cup B$ we have $|\vartheta|\le5\sqrt d\,b$, and $\dd\theta=(1-|\vartheta|^2)^{-1/2}\dd\vartheta$. Then $\sY_k[c_k\mathbf 1_A](y)=e^{i\sigma\rho_k/h}V_k(\sigma,z)$ with
\[
 V_k(\sigma,z)=\frac1{(2\pi h)^{d/2}}\int e^{\frac ih\rho_k\left(z\cdot\vartheta-\sigma\left(1-\sqrt{1-|\vartheta|^2}\right)\right)}\,(c_k\mathbf 1_A)(\theta)\,\frac{\dd\vartheta}{\sqrt{1-|\vartheta|^2}} ,
\]
and the spectrum of $V_k$ in $\sigma$ is contained in $[-Cb^2/h,0]$. We define $V'_l$ in the same way from $c_l\mathbf 1_B$, with the same $e$.

\emph{The normal variable.} We are going to use Lemma~\ref{lem:twonorms} with $s=q$, $\mathbb T=\R$, $\mathcal Z=\R^d$ and $W=b^2\ge h$. The profiles are $g_k=g'_k=e_k^\tau$, with the parameters $\rho_k$, and by~\eqref{eq:ortho} their synthesis is bounded. By Lemma~\ref{lem:gram} and Remark~\ref{rem:gram-F} we also have~\eqref{eq:G-hyp}, with $\mathsf G=C\G_\gamma(b^2)/\gamma$.
For the tangential factors we take $Y_k=e^{i\sigma\rho_k/h}V_k$, $Y'_l=e^{i\sigma\rho_l/h}V'_l$ and $\chi=\chi_K^2$. We have just seen that the spectra of $V_k$ and $V'_l$ in $\sigma$ are contained in $[-CW/h,0]$, and that of $\chi_K^2$ is contained in $[-1,1]\subset[-W/h,W/h]$.
Since $1-\frac1q=6\kap$, the lemma gives
\begin{equation}\label{eq:after-mixed}
 \bigl\|\chi_K^2\,\sU_\tau[c\mathbf 1_A]\,\sU_\tau[c\mathbf 1_B]\bigr\|_{L^q(\Omega_n)}\le C\Bigl(\frac{\G_\gamma(b^2)}\gamma\Bigr)^{6\kap}\|\chi_K^2M\|_{L^q(\R^{1+d})},\qquad M=|V|_{\lt}|V'|_{\lt} .
\end{equation}

\emph{The tangential variables, $\dist(A,B)\ge b$.} Put $(T,Z)=(b^2\sigma/h,bz/h)$ and $\rho_k\vartheta=b\xi$. With the notation~\eqref{eq:Qk},
\[
 V_k(\sigma,z)=\Bigl(\frac bh\Bigr)^{d/2}\frac1{(2\pi)^{d/2}}\int e^{i(Z\cdot\xi-TQ_k(\xi))}a_k(\xi)\dd\xi,\qquad
 a_k(\xi)=\frac{b^{d/2}}{\rho_k^{d}}\,\frac{(c_k\mathbf 1_A)(\theta)}{\sqrt{1-|\vartheta|^2}},\quad \|a_k\|_{L^2}\le C\|c_k\mathbf 1_A\| ,
\]
and the velocity $\nabla Q_k(\xi)=\vartheta/(b\sqrt{1-|\vartheta|^2})$ is the same for all modes of direction $\theta$. We take $v_1=0$, and for $v_2$ we take the velocity of a direction in $B$. Then the velocities of the data $a_k$ lie in the ball $B(0,2\epsilon_1)$, and those of the data $a'_l$ defined from $c_l\mathbf 1_B$ lie in $B(v_2,2\epsilon_1)$ with $\frac12\le|v_2|\le5\sqrt d$. Let $C_0=5\sqrt d$. We choose $\epsilon_1$ such that $\epsilon=2\epsilon_1$ is the number $\epsilon_0$ of Proposition~\ref{prop:bilinear}, and for $\chi_i$ we take the translates by $v_i$ of a fixed smooth function equal to one on $B(0,\epsilon)$ and supported in $B(0,3\epsilon/2)$. The integrals above are now the functions $U_ka_k$, $U_la'_l$ of~\eqref{eq:Uk-flat}, and Lemma~\ref{lem:planewaves} gives $\||Ua|_{\lt}|Ua'|_{\lt}\|_{L^q(\R^{1+d})}\le C\|a\|\|a'\|$.
We go back to the variables $(\sigma,z)$ and get
\[
 \|M\|_{L^q(\R^{1+d})}\le C\Bigl(\frac bh\Bigr)^{d}\Bigl(\frac{h^{d+1}}{b^{d+2}}\Bigr)^{1/q}\|a\|\|a'\|\le C\,C_q(b)\,\|c\mathbf 1_A\|\,\|c\mathbf 1_B\| .
\]
With~\eqref{eq:after-mixed} and $|\chi_K|\le C$ this proves the proposition in this case.

\emergencystretch=2em
\emph{The tangential variables, $b<2\sqrt h$.} Here $A$ and $B$ need not be separated, but $b^2/h<4$, and it is enough to use the size of $A$ and $B$. For every $\sigma$, Plancherel's formula in $z$ gives $\||V(\sigma,\cdot)|_{\lt}\|_{L^2(\R^d)}\le C\|c\mathbf 1_A\|$. As the measure of $A$ is $O(b^d)$, we also have $|V|_{\lt}\le C(b/h)^{d/2}\|c\mathbf 1_A\|$ by the Cauchy--Schwarz inequality. We may then interpolate the product between $L^1$ and $L^\infty$, and get $\|M(\sigma,\cdot)\|_{L^q(\R^d)}\le C(b/h)^{d(1-\frac1q)}\|c\mathbf 1_A\|\|c\mathbf 1_B\|$ for every $\sigma$. It remains to integrate in $\sigma$, and here we use the localisation to $K$: we have $|\chi_K(\sigma e+z)|\le C_N(1+|\sigma-y_K\cdot e|)^{-N}$ uniformly in $z,e,y_K$. Since $(b/h)^{d(1-\frac1q)}=(b^2/h)^{1/q}C_q(b)\le4C_q(b)$, the proposition follows from~\eqref{eq:after-mixed} in this case too.
\end{proof}

This proves Theorem~\ref{th:cells} for the Friedlander model.

\subsection{From local to global estimates}\label{sec:global}
We now prove~\eqref{eq:main} for $\Pgl(I)$ in the Friedlander model and $n\ge4$ with $\tau_0=C_*=1$. Let $\gamma_0$ be given by Theorem~\ref{th:cells}. Summing over dyadic $\gamma\le\gamma_0$ as explained after Theorem~\ref{th:cells}, we get, for every axis-parallel unit cube $K$ and every $u$ with modes satisfying $\tau\in I$ and $\alpha\le\gamma_0$,
\begin{equation}\label{eq:local-thm}
 \|u\|_{L^p(\R_+\times K)}\le Ch^{-\sigma_n}\|u\|_{L^2(\Omega_n)} .
\end{equation}
Since $P_{h/\tau}=\tau^{-2}P_h$, and since for each $k$ both $e_k(\cdot,\rho)$ and $\alpha_k(\rho)$ in~\eqref{eq:modes} depend only on $\rho/h$, after decreasing $h_0$ by a factor two the bound~\eqref{eq:local-thm} also holds, uniformly in $\tau\in[\frac12,2]$, for the functions whose modes satisfy $|E_k(|\eta|)-\tau|\le\frac h2$ and $\alpha_k(|\eta|)\le\gamma_0$. Let $u$ be in the range of $\Pgl(I)$ with $\alpha_{\max}=\gamma_0/2$, let $\chi\in\mathcal S(\R^{n-1})$ with $|\chi|\ge1$ on $[0,1]^{n-1}$ and $\widehat\chi$ supported in the unit ball and, for $j\in\Z^{n-1}$, let $\chi_j=\chi(\cdot-j)$, $K_j=j+[0,1]^{n-1}$ and $v_j=\chi_ju$. Put $B_h=h^{-1}(P_h-1)$. We claim that
\begin{equation}\label{eq:glob-claims}
 \sum_j\bigl(\|v_j\|_2^2+\|B_hv_j\|_2^2\bigr)\le C\|u\|_2^2,\qquad \|v_j\|_{L^p(\R_+\times K_j)}\le Ch^{-\sigma_n}\bigl(\|v_j\|_2+\|B_hv_j\|_2\bigr).
\end{equation}
Suppose that we know~\eqref{eq:glob-claims}. We have $|u|\le|v_j|$ on $\R_+\times K_j$ and $p\ge2$, so we may sum the second estimate over $j$ and use the first one to get~\eqref{eq:main} for $\Pgl(I)$. We are thus reduced to proving the two claims.

\emph{First claim.} In the sense of distributions we have $B_hv_j=\chi_jB_hu-(1+x)\bigl(2h\nabla\chi_j\cdot\nabla_yu+h(\Delta\chi_j)u\bigr)$, and $\sum_j|\partial^\beta\chi_j|^2\le C_\beta$.
Therefore the left side is at most $C(\|u\|^2+\|B_hu\|^2+\|(1+x)h\nabla_yu\|^2+\|(1+x)u\|^2)$, where $\|B_hu\|\lesssim\|u\|$, and in the last two terms we have to control the weight $1+x$. For fixed $\eta$, with $\rho=|\eta|\le2$, let $w=\sum_ke_k(\cdot,\rho)f_k(\eta)$, and let $H_\rho=-h^2\partial_x^2+\rho^2(1+x)$ with the Dirichlet condition.
Since $E_k(\rho)^2=\rho^2(1+\alpha_k(\rho))\le2\rho^2$
for the modes occurring in $w$, orthogonality gives
$\|H_\rho w\|\le2\rho^2\|w\|$, while by integrating by parts and
using the Dirichlet condition,
we get
\[
 \|H_\rho w\|^2=\|h^2w''\|^2+\|\rho^2(1+x)w\|^2+2h^2\rho^2\int_0^\infty(1+x)|w'|^2\dd x\,.
\]
Hence $\|(1+x)w\|\le2\|w\|$. Since $\rho\le2$,
Plancherel's formula in $y$ gives
$\|(1+x)u\|+\|(1+x)h\nabla_yu\|\lesssim\|u\|$,
which proves the first claim.
Since $v_j$ belongs to the Dirichlet form domain and $P_hv_j\in L^2$, it belongs to the domain of $P_h$, and we will need this for the second claim.

\emph{Second claim.} Let $v=v_j$. To apply~\eqref{eq:local-thm}
to the modes of $v$ with $\tau$ close to $1$, we first check
that they satisfy $\alpha\le\gamma_0$. Multiplication by $\chi_j$
does not preserve the spectral localisation to $I$, but shifts
the tangential frequencies by at most $h$. Hence, on the support
of $\Fh v$, we have
$|\eta|\ge(1-h)(1+\frac12\gamma_0)^{-1/2}-h$.
As $(1+\gamma_0/8)^2(1+\gamma_0/2)=1+3\gamma_0/4+O(\gamma_0^2)$, we see that a mode of $v$ with $E_k(|\eta|)\le1+\frac18\gamma_0$ has $\alpha_k(|\eta|)=E_k^2/|\eta|^2-1\le\gamma_0$ if we take first $\gamma_0$ small, which we may do since Theorem~\ref{th:cells} remains true for smaller $\gamma_0$, and then $h_0$ small compared with $\gamma_0$.
We therefore write $v=v'+v''$, where $v'$ is the part of $v$ in the spectral subspace $|\sqrt{P_h}-1|<\frac18\gamma_0$, and decompose $v'=\sum_mv'_m$ according to $\sqrt{P_h}\in[1+(m-\frac12)h,1+(m+\frac12)h)$. By the remark following~\eqref{eq:local-thm},
\[
 \|v'\|_{L^p(\R_+\times K_j)}\le Ch^{-\sigma_n}\sum_m\|v'_m\|_2\le Ch^{-\sigma_n}\Bigl(\sum_m(1+m^2)\|v'_m\|_2^2\Bigr)^{1/2}\le C'h^{-\sigma_n}\bigl(\|v\|_2+\|B_hv\|_2\bigr)\,,
\]
where we used that
$|\tau^2-1|\ge|\tau-1|\ge(|m|-\frac12)h$
on the spectral support of $v'_m$.
On the spectral support of $v''$ we have
$|\tau-1|\ge\gamma_0/8$, hence
$1+\tau^2\lesssim(\tau^2-1)^2$.
Since $P_h\ge-h^2\Delta$ in the sense of quadratic forms,
the spectral theorem gives
\[
 \|v''\|_2^2+\|h\nabla v''\|_2^2\le\langle(P_h+1)v'',v''\rangle\le C\|(P_h-1)v\|_2^2=Ch^2\|B_hv\|_2^2\,,
\]
and if we extend $v''$ by zero we get a function in $H^1(\R^n)$. Since $n(\frac12-\frac1p)=3n\kap<1$ we may use the Sobolev inequality, and $\|v''\|_{L^p}\le Ch^{-3n\kap}(\|v''\|_2+\|h\nabla v''\|_2)\le Ch^{2\kap}\|B_hv\|_2$. This proves~\eqref{eq:glob-claims}, and hence~\eqref{eq:main} for $\Pgl(I)$ in the Friedlander model. \qed

\subsection{The modes with \texorpdfstring{$\alpha>\alpha_{\max}$}{alpha above the glancing cutoff}}\label{sec:away}
For $n\ge3$ and $\tau_0=C_*=1$, let $u$ consist of the modes
with $E_k\in I$ and $\alpha_k>\alpha_{\max}$. By density we
may assume that only finitely many indices $k$ occur.
We use~\eqref{eq:modes} to extend $u$ to a function
$\widetilde u$ on $x>-1/2$. Let us first estimate $\widetilde u$.
Since $\alpha_k>\alpha_{\max}$ we have $E_k^2-\rho^2\simeq1$, hence $\omega_k\simeq h^{-2/3}\rho^{-4/3}$, and then~\eqref{eq:airy-facts} gives $|e_k|\lesssim(\rho/h)^{1/3}\omega_k^{-1/2}\lesssim\rho$ on $-1/2<x<0$. We also get $E_{k+1}^2-E_k^2\simeq h\rho^2$, hence there are $O(\rho^{-2})$ terms for each $\rho>0$. By Cauchy--Schwarz and Plancherel, $\|(P_h-1)^j\widetilde u\|_{L^2(x>-1/2)}\lesssim_j h^j\|u\|_2$ for $j=0,1,\ldots$, with derivatives taken in distributions.

For dyadic $R\ge1$ we would like to estimate $\widetilde u$ where $1+x\sim R$, and we rescale. We set $X=(1+x)/R$, $Y=y/R^{3/2}$, $b=h/R$ and $v(X,Y)=J^{1/2}\widetilde u(x,y)$ with Jacobian $J=R^{(3n-1)/2}$. On $U'=\{5/8<X<13/4\}$, $P_h-1$ becomes $D=b^2Q-1$, where $Q=-\partial_X^2-X\Delta_Y$, and we extend $X$ from $U'$ to a smooth positive periodic function of $X$ alone. For $U=\{3/4<X<3\}$, interior elliptic estimates at scale $b$ give
$$
 \|D^jv\|_{H_b^{2l}(U)}\lesssim_{j,l}\sum_{r=0}^l\|D^{j+r}v\|_{L^2(U')}\lesssim_{j,l} h^j\|u\|_2 .
$$
Here $\|w\|_{H_b^m(U)}^2=\sum_{|\beta|\le m}\|(b\partial)^\beta w\|_{L^2(U)}^2$, and we use this bound for $j\le n+1$ with $2l\ge n+1$.
The integer translates $\chi_i$ in $Y$ of a suitable $\chi\in C^\infty_0(U)$ sum to one on $1\le X\le2$. Each successive commutator with $D$ introduces a factor $b\le h$ and at most one derivative $b\partial$, so $\sum_i\|D^j(\chi_i v)\|_2^2\lesssim_j h^{2j}\|u\|_2^2$.

Let $s=p_n$ or $\infty$, $\delta=1/2-1/s$ and $\sigma=n\delta-1/2$.
We transfer each $\chi_i v$ by translation to a fixed torus. On $aR\le|\sqrt Q-b^{-1}|<(a+1)R$, $a=0,1,\ldots$, Sogge's estimate~\cite{Sogge} (see~\cite[(1.3)]{SS}) and Cauchy--Schwarz over the intersections with $O(R)$ disjoint unit intervals give the bound $C R^{1/2}b^{-\sigma}(1+a)^\sigma$ from $L^2$ to $L^s$. Since $|D|\ge ah$, summing squares in $i$ with $j=0,n+1$ and then summing in $a$ gives
$$
 \|u\|_{L^s(R\le1+x\le2R)}\lesssim J^{-\delta}R^{1/2}b^{-\sigma}\|u\|_2
 \sum_{a\ge0}(1+a)^{\sigma-n-1}\lesssim h^{-\sigma}R^{-(n-1)\delta/2}\|u\|_2 ,
$$
summable in $R$.
\qed

\section{Radial profiles of the ball}\label{sec:ball-modes}

\subsection{The radial equation}
With $r=e^{-x}$ as in Section~\ref{sec:intro}, we have
$r^2\Delta=\partial_x^2-d\,\partial_x+\Delta_{S^{n-1}}$.
For a spherical harmonic $Y$ of degree $\ell$ we have
$-\Delta_{S^{n-1}}Y=\ell(\ell+d)Y$, and we look for
eigenfunctions of the form $f=r^{-d/2}v(x)Y(\omega)$,
where the factor $r^{-d/2}$ removes the first-order term: $-h^2\Delta f=\tau^2f$ if and only if
\begin{equation}\label{eq:radial}
 -h^2v''+\bigl(\rho^2-\tau^2e^{-2x}\bigr)v=0,\qquad \rho=h\bigl(\ell+\tfrac d2\bigr),
\end{equation}
and we have $\int_{B^n}|f|^2=\int_0^\infty|v|^2e^{-2x}\dd x\int_{S^{n-1}}|Y|^2\dd\omega$.
The Dirichlet eigenfunctions of degree $\ell$ correspond to
the solutions of~\eqref{eq:radial} with $v(0)=0$ which decay
as $x\to\infty$. For each fixed eigenfunction we have
$|v(x)|+|v'(x)|=O(e^{-(\ell+d/2)x})$, since the Taylor
expansion at $r=0$ has no spherical harmonic component of
degree $\ell$ in powers of $r$ lower than $\ell$.

We index these radial profiles by the degree and the spectral
frequency, $k=(\ell_k,\tau_k)$, and choose $v_k$ real and
normalised by $\int_0^\infty v_k(x)^2e^{-2x}\dd x=1$.
For a given degree, profiles with distinct frequencies are
orthogonal in $L^2(e^{-2x}\dd x)$. We set
$\rho_k=h(\ell_k+\frac d2)$ and, as in~\eqref{eq:defect},
$\alpha_k=\tau_k^2/\rho_k^2-1$.
The modes on the ball introduced in Section~\ref{sec:intro} are then the functions $r^{-d/2}v_k(-\log r)Y(\omega)$, where $Y$ is a harmonic of degree $\ell_k$. For $k\ne k'$ they are orthogonal, and this gives the formula for $\E_\gamma$ in~\eqref{eq:cell-ball}. Notice that~\eqref{eq:radial} is $-h^2v''=Vv$ for the second potential in~\eqref{eq:potentials}, whose zero is $x_k=\log(\tau_k/\rho_k)=\frac12\log(1+\alpha_k)$. We may also write it as
\begin{equation}\label{eq:radial2}
 \bigl(-h^2\partial_x^2+\mathsf V\bigr)v=Ev,\qquad \mathsf V(x)=\tau^2(1-e^{-2x}),\quad E=\tau^2-\rho^2=\rho^2\alpha_k .
\end{equation}
We fix $x_0=1$ in the assumptions of Section~\ref{sec:G}; the potential $\tau^2e^{-2x}-\rho^2$ satisfies \emph{(G2)} on a fixed neighbourhood $\mathcal N$ of $(1,1)$. For $\tau_k\in I$ and $\alpha_k\sim\gamma$ we have $\rho_k=\tau_k(1+\alpha_k)^{-1/2}=1+O(h+\gamma)$, so $(\rho_k,\tau_k)\in\mathcal N$ for $\gamma_0,h_0$ sufficiently small.

\begin{lemma}\label{lem:apriori}
Let $k$ be such that $\tau_k\in I$. Then $\alpha_k\ge ch^{2/3}$ and $1\le\|v_k\|_{L^2(\dd x)}^2\le1+\alpha_k$.
If moreover $\alpha_k\le2\gamma_0$ and $\gamma_0$ is small enough, then
\begin{equation}\label{eq:tails}
 \|v_k\|_{L^2(x\ge x_0)}+\|hv_k'\|_{L^2(x\ge x_0)}+\sup_{x\ge x_0}e^{dx/2}|v_k(x)|\le Ce^{-c/h}.
\end{equation}
\end{lemma}
\begin{proof}
Multiplying~\eqref{eq:radial} by $v=v_k$ and integrating gives $\|hv'\|^2+\rho^2\|v\|^2=\tau^2\int e^{-2x}v^2=\tau^2$, and $\|v\|^2\ge\int e^{-2x}v^2=1$. We get $\rho<\tau$, $\|v\|^2\le\tau^2/\rho^2$ and $\|hv'\|^2\le E$. We have $\mathsf V\ge c\min(x,1)$. For $0<s<1$, $\int_0^sv^2\le\frac{s^2}2\|v'\|^2$ because $v(0)=0$, and $\int_s^\infty v^2\le(cs)^{-1}\int\mathsf Vv^2$. With $s=h^{2/3}$ and~\eqref{eq:radial2} we get $\|v\|^2\le Ch^{-2/3}(\|hv'\|^2+\int\mathsf Vv^2)=Ch^{-2/3}E\|v\|^2$, hence $E\gtrsim h^{2/3}$. For a bounded Lipschitz function $\varphi$,~\eqref{eq:radial2} gives
\[
 \|h(e^{\varphi/h}v)'\|^2+\int(\mathsf V-E-\varphi'^2)\,e^{2\varphi/h}v^2\dd x=0 .
\]
We take $\varphi=\min\{c'(x-\frac{x_0}4)_+,M\}$, with $c'$ small and $M>0$. If $\gamma_0$ is small, then $\mathsf V-E-\varphi'^2\ge c$ for $x\ge\frac{x_0}4$, while $\mathsf V-E\ge-C\gamma_0$ elsewhere. Using $he^{\varphi/h}v'=h(e^{\varphi/h}v)'-\varphi'e^{\varphi/h}v$ and letting $M$ tend to infinity, we get by Fatou's lemma
$$
 \int_{x\ge x_0/2} e^{2c'(x-x_0/4)/h}\bigl(v^2+h^2v'^2\bigr)\dd x\lesssim1 .
$$
For $x\ge x_0$ and $h$ small enough, $2c'(x-x_0/4)/h\ge dx+c'x_0/(2h)$.
Hence~\eqref{eq:tails} follows from the last bound and $e^{dx}v(x)^2\le2\int_x^\infty e^{dy}|vv'|\dd y$.
\end{proof}

\subsubsection{The centre of the ball}
By Proposition~\ref{prop:profiles}(a),~\eqref{eq:cell-ball} has $O(h^{-1})$ terms. Since $\|Y_k\|_\infty\lesssim(1+\ell_k)^{d/2}\|Y_k\|_2$ and $\ell_k\lesssim h^{-1}$, Cauchy--Schwarz and~\eqref{eq:tails} give
\begin{equation}\label{eq:interior}
 \|u_\gamma\|_{L^\infty(|z|\le e^{-x_0})}\le Ce^{-c/h}\,\E_\gamma .
\end{equation}
It remains to consider $0<x<x_0$, where $e^{dx/2}\simeq e^{-nx}\simeq1$.

\subsection{Radial profiles for \texorpdfstring{$\alpha_k\sim\gamma$}{\unichar{945}\unichar{8342} \unichar{8764} \unichar{947}}}

\begin{prop}[Radial profiles]\label{prop:profiles}
Let $c_0h^{2/3}\le\gamma\le\gamma_0$ and let $\mathcal K_\gamma$ be the set of indices $k$ with $\tau_k\in I$ and $\gamma\le\alpha_k<2\gamma$. If $\gamma_0$ and $h_0$ are small enough, then:
\begin{itemize}
\item[(a)] every interval of length $\dg$ contains $\rho_k$ for $O(1)$ indices $k\in\mathcal K_\gamma$; in particular $\mathcal K_\gamma$ has $O(\lgam)$ elements;
\item[(b)] the family $(v_k)_{k\in\mathcal K_\gamma}$ has bounded synthesis in $L^2(\R_+,\dd x)$;
\item[(c)] $v_k=v_k^\sharp+v_k^\flat$, where $v_k^\sharp$ has the form of $g_k^\sharp$ in \emph{(G3)}, for the potential $\tau^2e^{-2x}-\rho^2$ and the parameters $(\rho_k,\tau_k)$, and $\sum_k\|v_k^\flat\|_{L^2}^2+\sup_x\sum_k|v_k^\flat(x)|^2\lesssim1$.
\end{itemize}
Consequently $(\rho_k,\tau_k,v_k)_{k\in\mathcal K_\gamma}$ is a family of profiles in the sense of Section~\ref{sec:G}, with constants independent of $h$ and $\gamma$, and
\begin{equation}\label{eq:ball-gram}
 \sup_{x>0}\sum_{k\in\mathcal K_\gamma}|v_k(x)|^2\lesssim\frac\lgam\gamma,\qquad
 \Bigl\|\sum_{k,l}c_{kl}\,v_kv_l\Bigr\|_{L^2(\R_+)}^2\lesssim\frac{\G_\gamma(W)}\gamma\sum_{k,l}|c_{kl}|^2
\end{equation}
for all $W>0$ and all coefficients which vanish unless $\rho_k+\rho_l$ belongs to a given interval of length $W$.
\end{prop}

We retain $\tau_k$ in both (b) and (c). The bounds in~\eqref{eq:ball-gram} follow from the estimate after~\eqref{eq:env-g} and Lemma~\ref{lem:gram}.

\begin{proof}
We write $\lambda=\lgam$, $\delta=\dg$. Fix $k$, let $y(x)=\zeta(\rho_k,\tau_k,x)$ be the Langer variable~\eqref{eq:langer}, so that $y\,y'^2=\rho_k^2-\tau_k^2e^{-2x}$ and $y'\simeq1$ on $|x|\le2x_0$, and let $e=-y(0)$. To estimate $e=e(\rho_k,\tau_k)$ we set $s=\tau e^{-x}$ in the action at $x=0$. For $\tau>\rho$ this gives
$$
 \frac23 e(\rho,\tau)^{3/2}
 =\int_\rho^\tau\frac{\sqrt{s^2-\rho^2}}s\dd s
 =\sqrt{\tau^2-\rho^2}-\rho\arccos(\rho/\tau) .
$$
For $k\in\mathcal K_\gamma$ we have $e(\rho_k,\tau_k)\simeq x_k\simeq\gamma$. Differentiating for $(\rho,\tau)\in\mathcal N$ with $\tau^2/\rho^2-1\simeq\gamma$ gives
\begin{equation}\label{eq:e-der}
 -\partial_\rho e=\frac{\arccos(\rho/\tau)}{\sqrt e}\simeq1,\qquad
 \partial_\tau e=\frac{\sqrt{\tau^2-\rho^2}}{\tau\sqrt e}\simeq1 .
\end{equation}
We now change variables in~\eqref{eq:radial}.
Let $\chi_0$ be smooth, equal to one on $[0,x_0]$ and to zero on $[\frac32x_0,\infty)$. We define $w$ on $\R_+$ by $w(t)=y'(x)^{1/2}\chi_0(x)v_k(x)$ for $t=y(x)+e$, and $w=0$ elsewhere. For $\mathsf a=y'^{-1/2}$ we have $2\mathsf a'y'+\mathsf ay''=0$, hence $(\mathsf a\,w\circ t)''=\mathsf a''\,w\circ t+\mathsf a\,y'^2\,w''\circ t$, and~\eqref{eq:radial} becomes
\[
 (H-e)w=h^2\frac{\mathsf a''}{\mathsf a\,y'^2}\,w+r,\qquad
 H=-h^2\partial_t^2+t\ \text{ on }\R_+\text{ with the Dirichlet condition},
\]
where $r$ contains the derivatives of $\chi_0$ and is $O(e^{-c/h})$ in $L^2$ by~\eqref{eq:tails}. Thus $\|(H-e)w\|\lesssim h^2$ and $\|w\|\simeq1$, which means that $w$ is a quasimode of $H$. The normalised eigenfunctions of $H$ are $\mathsf A_j(t)=h^{-1/3}|\Ai'(-\omega_j)|^{-1}\Ai(h^{-2/3}t-\omega_j)$, with the eigenvalues $h^{2/3}\omega_j$. By~\eqref{eq:airy-facts}, near $e\simeq\gamma$ the distance between consecutive eigenvalues is comparable to $\delta$, and $\delta\gg h^2$. So there is exactly one $j=j(k)$ with $|h^{2/3}\omega_j-e|\lesssim h^2$, and $w$ has to be close to a multiple of $\mathsf A_j$. We write $w=c_k\mathsf A_j+z$ with $z\perp\mathsf A_j$, and by the spectral theorem we get $|c_k|\simeq1$ and
\begin{equation}\label{eq:z-bounds}
 \|z\|_2\lesssim\frac{h^2}\delta,\qquad \|hz'\|_2^2\le\langle Hz,z\rangle\lesssim\gamma\frac{h^4}{\delta^2},\qquad
 \|z\|_\infty^2\le2\|z\|_2\|z'\|_2\lesssim\frac{\sqrt\gamma}h\,\frac{h^4}{\delta^2}=\lambda h^2 .
\end{equation}
For the second bound we used that $\|(H-e)z\|_2\lesssim h^2$, hence $\langle Hz,z\rangle\le e\|z\|_2^2+Ch^2\|z\|_2\lesssim\gamma h^4/\delta^2$ since $\delta\lesssim\gamma$.

\emph{Proof of} (a). For every integer $j$ between
$\min_{k\in\mathcal K_\gamma}j(k)$ and
$\max_{k\in\mathcal K_\gamma}j(k)$, we have
$h^{2/3}\omega_j\simeq\gamma$ and we denote by $\varrho_j$
the solution of $e(\varrho_j,1)=h^{2/3}\omega_j$.
If $j(k)=j$, then
$|e(\rho_k,\tau_k)-h^{2/3}\omega_j|\lesssim h^2$ and
$\tau_k\in I$, hence $|\rho_k-\varrho_j|\lesssim h$
by~\eqref{eq:e-der}. Moreover, by~\eqref{eq:airy-facts}
and~\eqref{eq:e-der},
$|\varrho_{j+1}-\varrho_j|\simeq
h^{2/3}j^{-1/3}\simeq\delta$.
As the numbers $\rho=h(\ell+\frac d2)$ form a grid of step $h$, each $j$ corresponds to $O(1)$ degrees. Could there be, for the same degree, two distinct indices $k,k'$ with $j(k)=j(k')$? We claim that this is impossible for $h$ small. Suppose that it happens.
Then $|\tau_k-\tau_{k'}|\lesssim h^2$ by~\eqref{eq:e-der}, and as $\zeta$ is smooth in $(\rho,\tau,x)$ the two changes of variable $x\mapsto t$, which we denote by $t_k,t_{k'}$, differ by $O(h^2)$ in $C^1$, and the two factors $y'^{-1/2}$ by $O(h^2)$ in $C^0$. We have
$$
 \mathsf A_j(t_k)-\mathsf A_j(t_{k'})
 =(t_k-t_{k'})\int_0^1\mathsf A_j'\bigl((1-s)t_{k'}+st_k\bigr)\dd s .
$$
The derivative in $x$ of $(1-s)t_{k'}+st_k$ is bounded from below by a positive constant uniformly in $s$, and $\|\mathsf A_j'\|_2\le h^{-1}(h^{2/3}\omega_j)^{1/2}\lesssim\sqrt\gamma/h$. Hence the two functions $\mathsf A_j\circ t$ differ by $O(h\sqrt\gamma)$ in $L^2(0,x_0)$. With~\eqref{eq:z-bounds} and~\eqref{eq:tails} we get $\|v_k-(c_k/c_{k'})v_{k'}\|_{L^2(\R_+)}=o(1)$. But $v_k$ and $v_{k'}$ are orthogonal in $L^2(e^{-2x}\dd x)$ and have norm one there, and we get a contradiction. Each $j$ therefore corresponds to $O(1)$ indices $k$, and an interval of length $\delta$ meets $O(1)$ of the intervals around the $\varrho_j$.

\emph{Proof of} (b). Let $D_0=-h^2\partial_x^2+1-e^{-2x}$
on $L^2(\R_+)$ with the Dirichlet condition.
By~\eqref{eq:radial},
$(D_0-(1-\rho_k^2))v_k=(\tau_k^2-1)e^{-2x}v_k=O_{L^2}(h)$,
since $\tau_k\in I$ and $\|v_k\|_2\lesssim1$ by
Lemma~\ref{lem:apriori}. By (a) and $\rho_k\simeq1$,
each interval of length $\delta$ contains a bounded number
of the $1-\rho_k^2$.
As $h\le\delta$, the result follows from Lemma~\ref{lem:almost-orth}.

\emph{Proof of} (c). On $[0,x_0]$ we have $v_k=y'^{-1/2}\bigl(c_k\mathsf A_j(y+e)+z(y+e)\bigr)$. Let
\[
 v_k^\sharp(x)=\mathbf 1_{[0,x_0]}(x)\,c_k\,y'(x)^{-1/2}h^{-1/3}|\Ai'(-\omega_j)|^{-1}\Ai\bigl(h^{-2/3}y(x)\bigr),\qquad v_k^\flat=v_k-v_k^\sharp .
\]
We have $|\Ai'(-\omega_j)|\simeq\omega_j^{1/4}\simeq h^{-1/6}\gamma^{1/4}$, hence $v_k^\sharp$ has the form required in \emph{(G3)}, with an amplitude $A_k$ bounded in $C^2$. It remains to estimate $v_k^\flat$. For $x>x_0$ it is equal to $v_k$ and we may use~\eqref{eq:tails}. Suppose now that $x\le x_0$. If we compare $\mathsf A_j(y+e)$ with the Airy function in $v_k^\sharp$, the arguments differ by $h^{-2/3}|e-h^{2/3}\omega_j|\lesssim h^{4/3}$, and we have $|\Ai'|\lesssim\omega_j^{1/4}$ there. Therefore $|v_k^\flat|\lesssim|z\circ(y+e)|+h$ on $[0,x_0]$, and from~\eqref{eq:z-bounds} we get $\|v_k^\flat\|_2\lesssim h$ and $\|v_k^\flat\|_\infty^2\lesssim\lambda h^2$. As there are $O(\lambda)$ indices, the two sums are $O(\lambda h^2+\lambda^2h^2)=O(\gamma^3)$, which proves (c).

It remains to check that $(\rho_k,\tau_k,v_k)_{k\in\mathcal K_\gamma}$ is a family of profiles.
We get \emph{(G1)} from (a), $\tau_k\in I$ and $\rho_k=1+O(\gamma)$, and \emph{(G2)} from $x_k=\frac12\log(1+\alpha_k)$. Finally, \emph{(G3)} is (c) and \emph{(G4)} is (b).
\end{proof}

\section{Products of spherical harmonics}\label{sec:sphere}

\subsection{Coherent states on great circles}
Let $\mathcal Y_\ell$ be the space of spherical harmonics of degree $\ell$ on $S^{n-1}$, and let $D_\ell=\dim\mathcal Y_\ell\simeq(1+\ell)^{d}$. We denote by $\mathbb G$ the manifold of the oriented two-dimensional subspaces of $\R^n$, which has dimension $2d$, and by $\dd\Pi$ its rotation invariant probability measure. To each $\Pi\in\mathbb G$ we associate a harmonic which is concentrated near the great circle of $\Pi$.
For this we choose, measurably, a positively oriented orthonormal basis $(v,w)$ of $\Pi$, and set
\[
 g_{\ell,\Pi}(\omega)=c_\ell\,\bigl(\omega\cdot(v+iw)\bigr)^\ell,\qquad c_\ell^2=\frac{\Gamma(\ell+1+\frac d2)}{2\pi^{1+d/2}\,\Gamma(\ell+1)},\qquad
 T_\ell F(\Pi)=D_\ell^{1/2}\,\langle F,g_{\ell,\Pi}\rangle_{L^2(S^{n-1})}\quad(F\in\mathcal Y_\ell).
\]
Of course $g_{\ell,\Pi}$ depends on the basis, but if we take another one it is just multiplied by a constant of modulus one, and $T_\ell F(\Pi)\,g_{\ell,\Pi}$ remains the same. We write $\omega=(\omega',\omega'')\in\R^2\times\R^d$ and use the coordinates
\[
 \omega=\bigl(\sqrt{1-|\omega''|^2}\cos\sigma,\ \sqrt{1-|\omega''|^2}\sin\sigma,\ \omega''\bigr),\qquad \sigma\in\R/2\pi\Z,\quad|\omega''|<1,\qquad \dd\omega=\dd\sigma\dd\omega'',
\]
where the formula for $\dd\omega$ holds because the metric has no mixed terms in $\sigma,\omega''$, and because the determinants of its two blocks are $1-|\omega''|^2$ and $(1-|\omega''|^2)^{-1}$.
In these coordinates the rotations of the plane $P_0=\R^2\times\{0\}$ are just the translations of $\sigma$. The \emph{azimuthal frequencies} of a function on the sphere are those of its Fourier series in $\sigma$. We also need a chart of $\mathbb G$ near $P_0$. For $M=(M_1,M_2)\in\R^d\times\R^d$ let $\Pi_M\in\mathbb G$ be the plane spanned by $(1,0,M_1)$ and $(0,1,M_2)$, in this order. Then $\Pi_0=P_0$, and $\dd\Pi=J(M)\dd M$ with $J$ smooth and positive. Let $\mathsf m$ be the root close to $i$ of $(1+|M_1|^2)+2M_1\cdot M_2\,\mathsf m+(1+|M_2|^2)\mathsf m^2=0$ and
\[
 \mathsf a_M=\mathsf c\,(1,\mathsf m,M_1+\mathsf mM_2),\qquad \mathsf c>0,\quad|\mathsf a_M|^2=2 .
\]
Since $\mathsf a_M\cdot\mathsf a_M=0$ by definition of
$\mathsf m$ and $|\mathsf a_M|^2=2$, the real and imaginary
parts of $\mathsf a_M$ form an orthonormal basis of $\Pi_M$,
positively oriented since $\operatorname{Im}\mathsf m>0$.
We may therefore take
$g_{\ell,\Pi_M}=c_\ell(\omega\cdot\mathsf a_M)^\ell$
on this chart.
\begin{lemma}\label{lem:coherent}
Let $\ell\ge1$.
\begin{itemize}
\item[(a)] $g_{\ell,\Pi}\in\mathcal Y_\ell$ has norm one, $|g_{\ell,\Pi}(\omega)|^2=c_\ell^2\bigl(1-\dist(\omega,\Pi)^2\bigr)^\ell$, and $c_\ell^2\le C\ell^{d/2}$.
\item[(b)] $T_\ell^*T_\ell=I$ on $\mathcal Y_\ell$: $F=D_\ell^{1/2}\int_{\mathbb G}T_\ell F(\Pi)\,g_{\ell,\Pi}\dd\Pi$ and $\|T_\ell F\|_{L^2(\mathbb G)}=\|F\|_{L^2(S^{n-1})}$.
\item[(c)] If $|M|\le1$, the azimuthal frequencies of $g_{\ell,\Pi_M}$ are at most $\ell$ and, for $j\ge0$, its Fourier coefficient at the frequency $\ell-j$ is bounded by $c_\ell\exp\bigl(C\ell|M|^2-\frac14\ell|\omega''|^2-j\bigr)$.
\end{itemize}
\end{lemma}
\begin{proof}
(a) Let $\mathsf a=v+iw$. We have $\mathsf a\cdot\mathsf a=0$, so that $(\omega\cdot\mathsf a)^\ell$ is a harmonic polynomial, and $|\omega\cdot\mathsf a|^2=(\omega\cdot v)^2+(\omega\cdot w)^2=1-\dist(\omega,\Pi)^2$. By rotation invariance, it is enough to compute the norm for $\Pi=P_0$. Here $1-\dist(\omega,\Pi)^2=1-|\omega''|^2$, and $\int(1-|\omega''|^2)^\ell\dd\sigma\dd\omega''=2\pi\cdot\pi^{d/2}\Gamma(\ell+1)/\Gamma(\ell+1+\frac d2)$, which is $c_\ell^{-2}$.

(b) If $\mathsf R$ is a rotation, then $g_{\ell,\Pi}\circ\mathsf R^{-1}$ and $g_{\ell,\mathsf R\Pi}$ only differ by a phase, and as $\dd\Pi$ is rotation invariant we see that $T_\ell^*T_\ell$ commutes with $SO(n)$. Now, $\mathcal Y_\ell$ is irreducible for $n\ge3$~\cite{Faraut}, and Schur's lemma tells us that $T_\ell^*T_\ell=cI$. To find $c$ we take traces: $cD_\ell=D_\ell\int_{\mathbb G}\|g_{\ell,\Pi}\|_2^2\dd\Pi=D_\ell$.

(c) Since $\mathsf m=i+O(|M|^2)$, we may write $\mathsf a_M=\alpha_+(1,i,0)+\alpha_-(1,-i,0)+(0,0,\mathsf a_0)$ with $\alpha_+=1+O(|M|^2)$, $\alpha_-=O(|M|^2)$ and $|\mathsf a_0|=O(|M|)$. Therefore $\omega\cdot\mathsf a_M=e^{i\sigma}P(e^{-i\sigma})$, where
\[
 P(\zeta)=\sqrt{1-|\omega''|^2}\,\alpha_++(\omega''\cdot\mathsf a_0)\,\zeta+\sqrt{1-|\omega''|^2}\,\alpha_-\,\zeta^2 ,
\]
and if we expand $P^\ell$ we see that the coefficient we are looking for is $c_\ell$ times the coefficient of $\zeta^j$. We estimate it with Cauchy's formula on the circle $|\zeta|=e$, on which we have $|P(\zeta)|\le1-\frac12|\omega''|^2+C|M||\omega''|+C|M|^2\le\exp(C'|M|^2-\frac14|\omega''|^2)$.
\end{proof}

\subsection{Sets of planes}
In this section $(Y_k)_{k\in\mathcal K}$ is a finite family with $Y_k\in\mathcal Y_{\ell_k}$ and $\rho_k=h(\ell_k+\frac d2)\in[\frac12,2]$. We take $h\le1/(2d)$, so that $\frac1{4h}\le\ell_k\le\frac2h$. We would like to keep only the coherent states $g_{\ell_k,\Pi}$ for which $\Pi$ belongs to a given set. For a measurable set $A\subset\mathbb G$ we therefore put
\[
 Y_{k,A}=D_{\ell_k}^{1/2}\int_AT_{\ell_k}Y_k(\Pi)\,g_{\ell_k,\Pi}\dd\Pi,\qquad \E_A^2=\sum_k\int_A|T_{\ell_k}Y_k|^2\dd\Pi,\qquad
 |Y_A|_{\lt}=\Bigl(\sum_k|Y_{k,A}|^2\Bigr)^{1/2}.
\]
If $A=\mathbb G$ then Lemma~\ref{lem:coherent}(b) gives $Y_{k,\mathbb G}=Y_k$ and $\E_{\mathbb G}^2=\sum_k\|Y_k\|^2$, and for general $A$ we have $\||Y_A|_{\lt}\|_{L^2}\le\E_A$, because $T_{\ell_k}^*$ has norm at most one by the same lemma. If we apply the same rotation to the functions $Y_k$ and to $A$, the functions $Y_{k,A}$ are rotated and $\E_A$ does not change. We will also need to cut the harmonics according to their azimuthal frequencies. In the rest of the paper, for $\sqrt h\le b\le b_0$ we write $R=b^2/h$. With a large constant $C_7$, we set $\mathsf J_0=[0,C_7R]$ and $\mathsf J_i=(2^{i-1}C_7R,2^iC_7R]$ for $i\ge1$.
For $Y\in\mathcal Y_\ell$ we denote by $Y^{(i)}$ the sum of the Fourier components of $Y$ whose azimuthal frequency is $\ell-j$ with $j\in\mathsf J_i$, and we write $Y_{k,A}^{(i)}=(Y_{k,A})^{(i)}$.

\begin{lemma}\label{lem:blocks}
Let $C_4\ge1$. If $C_7$ is large enough and $b_0$ small enough, then for $\sqrt h\le b\le b_0$ and every measurable $A\subset\{\Pi_M:|M|\le C_4b\}$,
\begin{align*}
 |Y_A|_{\lt}(\omega)&\le C\Bigl(\frac bh\Bigr)^{d/2}\exp\Bigl(-\frac1{16h}\inf_{\Pi\in A}\dist(\omega,\Pi)^2\Bigr)\E_A,\\
 |Y_A^{(i)}|_{\lt}(\omega)&\le C\,R^{d/2}h^{-d/4}\exp\Bigl(-\frac{|\omega''|^2}{16h}-2^{i+1}R\Bigr)\E_A\qquad(i\ge1).
\end{align*}
Consequently $\||Y_A^{(i)}|_{\lt}\|_{L^2}\le C\delta_i\E_A$ and $\||Y_A^{(i)}|_{\lt}\|_{L^\infty}\le C\delta_i(b/h)^{d/2}\E_A$ for all $i\ge0$, where $\delta_0=1$ and $\delta_i=e^{-2^iR}$ for $i\ge1$.
\end{lemma}
\begin{proof}
We start with Cauchy--Schwarz and Lemma~\ref{lem:coherent}(a):
\[
 |Y_{k,A}(\omega)|^2\le D_{\ell_k}\int_A|T_{\ell_k}Y_k|^2\dd\Pi\int_A|g_{\ell_k,\Pi}(\omega)|^2\dd\Pi,\qquad |g_{\ell_k,\Pi}(\omega)|^2\le Ch^{-d/2}e^{-\dist(\omega,\Pi)^2/(4h)}.
\]
We use half of the exponent for the infimum over $A$ in the statement, and integrate the remaining Gaussian over $A$.
Suppose that $|\omega''|\le\frac12$. Then the distance from $\omega$ to $\Pi_M$ is comparable to $|\omega''-\sqrt{1-|\omega''|^2}\,N_1|$, where $N_1=M_1\cos\sigma+M_2\sin\sigma$, and if we rotate $(M_1,M_2)$ we may integrate in $N_1$ first. We get $O(h^{d/2})$, and the other variable stays in a set of measure $O(b^d)$, so that $\int_Ae^{-\dist(\omega,\Pi)^2/(8h)}\dd\Pi\lesssim h^{d/2}b^d$. This is also true for $|\omega''|>\frac12$, as the integrand is $O(e^{-c/h})$ there. Now recall that $D_\ell\lesssim h^{-d}$, and we have the first bound.

For the second bound we use Lemma~\ref{lem:coherent}(c). We have $\ell|M|^2\le2C_4^2R$ on $A$. If we sum the absolute values of the coefficients of $g_{\ell_k,\Pi}$ at the frequencies $\ell_k-j$, $j\in\mathsf J_i$, we get at most $Ch^{-d/4}\exp((C-2^{i-1}C_7)R-|\omega''|^2/(16h))$, where $C$ does not depend on $C_7$. This allows us to choose $C_7$ large. As $D_\ell$ times the measure of $A$ is $O(R^d)$, this proves the second bound. We now consider the last assertion. For $i\ge1$ it follows from the second bound, since $R\ge1$ and the $L^2$ norm of the Gaussian is $O(h^{d/4})$. For $i=0$ we write $Y^{(0)}_{k,A}=Y_{k,A}-\sum_{i\ge1}Y^{(i)}_{k,A}$ and use the orthogonality of the Fourier components.
\end{proof}

\begin{prop}\label{prop:sphere}
Let $n\ge3$, $C_4\ge1$ and $c_4>0$. There is $\epsilon_2>0$ such that, if $C_7$ is large enough and $b_0$, $h_0$ are small enough, the following holds for $\sqrt h\le b\le b_0$. Let $A,B\subset\{\Pi_M:|M|\le C_4b\}$ be measurable, and assume either that $R=b^2/h\le4$, or that the sets of the coordinates $M$ of $A$ and of $B$ have diameters at most $\epsilon_2b$ and are at distance at least $c_4b$. Then, for all $i,i'\ge0$,
\begin{equation}\label{eq:sphere}
 \bigl\||Y_A|_{\lt}\,|Y_B|_{\lt}\bigr\|_{L^s(S^{n-1})}\le C\,C_s(b)\,\E_A\E_B,\qquad
 \bigl\||Y_A^{(i)}|_{\lt}\,|Y_B^{(i')}|_{\lt}\bigr\|_{L^s(S^{n-1})}\le C\,\delta_{\max(i,i')}^{1/2}\,C_s(b)\,\E_A\E_B .
\end{equation}
\end{prop}

We begin with the second bound, which follows from the first one and from Lemma~\ref{lem:blocks}.
Indeed, if a product $FG$ satisfies $\|F\|_2\|G\|_2\le\epsilon\,\E_A\E_B$ and $\|F\|_\infty\|G\|_\infty\le\epsilon(b/h)^d\E_A\E_B$, then
\begin{equation}\label{eq:interp-s}
 \|FG\|_{L^s}\le\|FG\|_{L^1}^{1/s}\|FG\|_{L^\infty}^{1-1/s}\le\epsilon\Bigl(\frac bh\Bigr)^{d(1-\frac1s)}\E_A\E_B=\epsilon\,R^{1/s}C_s(b)\,\E_A\E_B .
\end{equation}
For $\max(i,i')\ge1$ we are done, as $\delta_iR^{1/s}\lesssim\delta_i^{1/2}$ for $i\ge1$. For $i=i'=0$ we go back to the whole functions: we have $|Y_A^{(0)}|_{\lt}\le|Y_A|_{\lt}+\sum_{i\ge1}|Y_A^{(i)}|_{\lt}$, and similarly for $B$. We use the first bound for the product $|Y_A|_{\lt}|Y_B|_{\lt}$ and~\eqref{eq:interp-s} for all the others.

It remains to prove the first bound. When $R$ is bounded there is almost nothing to do: by Lemma~\ref{lem:blocks} we may take $\epsilon=C$ in~\eqref{eq:interp-s}, and for $R\le R_0$ we get a constant which depends on $R_0$. This works for any fixed $R_0$. We will choose $R_0\ge4$ large later on, and from now on we assume that $R>R_0$. Then $A,B$ are separated, and of course we may assume that they are nonempty.

\subsection{Proof of Proposition~\ref{prop:sphere} in dimension three}\label{sec:S2}
Here $d=1$, $s=2$ and $C_2(b)=b^{-1/2}$. On surfaces, Burq, G\'erard and Tzvetkov~\cite{BGT} proved a bilinear estimate without angular localisation. In our case an oriented plane is given by its unit normal $\nu$; we write $g_{\ell,\nu}$ for its coherent states and we see $A$ and $B$ as subsets of $S^2$, with the normalised area $\dd\nu$. They lie in a cap of radius $O(b)$, and $|\nu-\mu|\simeq b$ for $\nu\in A$, $\mu\in B$. Since $\||Y_A|_{\lt}|Y_B|_{\lt}\|_2^2=\sum_{k,l}\|Y_{k,A}Y_{l,B}\|_2^2$, we only have to deal with two harmonics at a time. It is therefore enough to prove that, for two degrees $\ell,\ell'\in[\frac1{4h},\frac2h]$ and $F\in L^2(A)$, $G\in L^2(B)$,
\[
 \|T_\ell^*F\cdot T_{\ell'}^*G\|_{L^2(S^2)}\le Cb^{-1/2}\|F\|_2\|G\|_2,\qquad T_\ell^*F=D_\ell^{1/2}\int F(\nu)\,g_{\ell,\nu}\dd\nu .
\]
Let $P_{\nu\mu}=g_{\ell,\nu}\,g_{\ell',\mu}$. The left side is the norm of the image of $F\otimes G$ under an operator from $L^2(A\times B)$ to $L^2(S^2)$, namely the one with kernel $(D_\ell D_{\ell'})^{1/2}P_{\nu\mu}(\omega)$. We apply Schur's test to the Gram matrix of this operator, and we are reduced to proving that
\begin{equation}\label{eq:schur-S2}
 D_\ell D_{\ell'}\int_{A\times B}\bigl|\langle P_{\nu\mu},P_{\nu'\mu'}\rangle\bigr|\dd\nu'\dd\mu'\le\frac Cb\qquad\text{for all }(\nu,\mu)\in A\times B .
\end{equation}
From now on $\nu$ and $\mu$ are fixed.
The two great circles $\nu^\perp$ and $\mu^\perp$ meet at $\pm \omega_*$, where $\omega_*=\nu\times\mu/|\nu\times\mu|$, and Lemma~\ref{lem:coherent}(a) tells us that $|g_{\ell,\nu}(\omega)|\lesssim h^{-1/4}e^{-(\nu\cdot\omega)^2/(8h)}$. The product $P_{\nu\mu}$ should therefore be concentrated near these two points.

\emph{Away from $\pm \omega_*$.} Fix a small $\kappa_0>0$ and suppose that $|\omega-\omega_*|\ge\kappa_0$ and $|\omega+\omega_*|\ge\kappa_0$. As $\nu$ and $\mu$ are two unit vectors of the plane $\omega_*^\perp$, with an angle comparable to $b$ between them, we have $(\nu\cdot\omega)^2+(\mu\cdot\omega)^2\ge cb^2$. We keep half of the Gaussian in $\nu\cdot\omega$ in order to integrate, and we see that the integral of $|P_{\nu\mu}|$ over this region is $O(e^{-cR})$. We may now integrate in $\nu'$ and $\mu'$ first, for each $\omega$: we have $\int_Ae^{-(\nu'\cdot\omega)^2/(8h)}\dd\nu'\lesssim b\sqrt h$, and the same for $B$, hence $D_\ell D_{\ell'}\int_{A\times B}|P_{\nu'\mu'}(\omega)|\dd\nu'\dd\mu'\lesssim h^{-2}h^{-1/2}(b\sqrt h)^2=b^{-1}R^{3/2}$.
This region contributes $O(b^{-1}R^{3/2}e^{-cR})$ to~\eqref{eq:schur-S2}.

\emph{Near $\omega_*$.} Let $e=\nu\times \omega_*$. We take the coordinates $\omega=(\omega_*+te+y\nu)/\sqrt{1+t^2+y^2}$, $|t|,|y|\le2\kappa_0$, and we have $\dd\omega=(1+t^2+y^2)^{-3/2}\dd t\dd y$. As the product is concentrated where $|y|\lesssim\sqrt h$ and $|t|\lesssim\sqrt h/b$, we set $\mathsf t=bt/\sqrt h$, $\mathsf y=y/\sqrt h$. For a unit vector $\varpi$ close to $\nu$ we write $\varpi=a\,\omega_*+\sqrt{1-a^2}(\sin\theta\,e+\cos\theta\,\nu)$, and then $\dd\varpi$ is proportional to $\dd a\dd\theta$.
In these variables we can see why the scalar product of $P_{\nu\mu}$ and $P_{\nu'\mu'}$ is small when $(\nu',\mu')$ is not close to $(\nu,\mu)$. If $a_{\nu'}$ is large compared with $\sqrt h$, so is the distance from $\omega_*$ to the great circle of $\nu'$, and we use the decay of the Gaussians. If only the angles are different, we have to use the oscillations.

We begin with the Gaussians. Let $\varpi$ be one of the four normals $\nu,\mu,\nu',\mu'$. Then $a_\varpi$ and $\theta_\varpi$ are $O(b)$, and for $L_\varpi=\varpi\cdot\omega/\sqrt h$ we have
\[
 \sqrt{1+t^2+y^2}\,L_\varpi
 =\frac{a_\varpi}{\sqrt h}
 +\sqrt{1-a_\varpi^2}\Bigl(\frac{\sin\theta_\varpi}b\,\mathsf t
 +\cos\theta_\varpi\,\mathsf y\Bigr).
\]
For $\varpi=\nu$ the right side is just $\mathsf y$. For $\varpi=\mu$ it is $(\nu\cdot\mu)\mathsf y-(|\nu\times\mu|/b)\mathsf t$, because $\mu=(\nu\cdot\mu)\nu-|\nu\times\mu|e$, and as $|\nu\times\mu|\simeq b$ we get $L_\nu^2+L_\mu^2\simeq\mathsf t^2+\mathsf y^2$. For $\nu'$ and $\mu'$ we only need to know that the coefficients of $\mathsf t$ and $\mathsf y$ are bounded, and we have
\[
 \sum_{\varpi\in\{\nu,\mu,\nu',\mu'\}} L_\varpi^2
 \gtrsim \mathsf t^2+\mathsf y^2+
 \frac{a_{\nu'}^2+a_{\mu'}^2}{h}.
\]
Now the modulus of $P_{\nu\mu}\overline{P_{\nu'\mu'}}$ is $c_\ell^2c_{\ell'}^2$ times the product of four functions $(1-hL_\varpi^2)^{\ell/2}$ or $(1-hL_\varpi^2)^{\ell'/2}$. Since $h\ell$ and $h\ell'$ are comparable to one and $hL_\varpi^2\le1/2$, these functions are bounded by Gaussians in $L_\varpi$, and so are their derivatives in $(\mathsf t,\mathsf y)$, with a smaller constant in the exponent. So the product decreases rapidly in $\mathsf t$ and $\mathsf y$, but also in $a_{\nu'}/\sqrt h$ and $a_{\mu'}/\sqrt h$.

Next, we compute the phase $\Psi$ of $P_{\nu\mu}\overline{P_{\nu'\mu'}}$. For each $\varpi$ we may choose the basis of $\varpi^\perp$, and with $(a,\theta)=(a_\varpi,\theta_\varpi)$ we take $v_\varpi=(\omega_*-a\varpi)/\sqrt{1-a^2}$ and $w_\varpi=\varpi\times v_\varpi$. Then $\Psi=\ell(\varphi_\nu-\varphi_{\nu'})+\ell'(\varphi_\mu-\varphi_{\mu'})$, where $\varphi_\varpi(t,y)$ is the argument of
\[
 (v_\varpi+iw_\varpi)\cdot(\omega_*+te+y\nu)
 =\sqrt{1-a^2}+t(-a\sin\theta+i\cos\theta)
 +y(-a\cos\theta-i\sin\theta).
\]
We would like to integrate by parts against the linear part of $\Psi$ at the origin, which we know since
\[
 \nabla\varphi_\varpi(0,0)=\frac{(\cos\theta,-\sin\theta)}{\sqrt{1-a^2}}.
\]
The second derivatives could be a problem: $\ell$ is of size $1/h$, and two derivatives in $\mathsf t$ only give a factor $h/b^2$. Fortunately there is a cancellation. The above expression, divided by $1+it$, is $1+O(b^2)+y\,O(b)$, and we may differentiate the error terms in $t$. Hence $\varphi_\varpi$ is equal to $\arctan t$, which does not depend on $\varpi$ and disappears from $\Psi$, plus a function whose derivatives are $O(b^2+b|y|)$ if they are only in $t$ and $O(b)$ if there is at least one in $y$. As $\sqrt h\le b$, this tells us that the derivatives of $\Psi$ of order at least two in $(\mathsf t,\mathsf y)$ are $O(1+|\mathsf y|)$.

Let $(\xi,\eta)=h\nabla_{t,y}\Psi(0,0)$. The linear part of $\Psi$ is $\xi\mathsf t/(b\sqrt h)+\eta\mathsf y/\sqrt h$, and if $\mathcal R$ denotes the remainder, the derivatives of $e^{i\mathcal R}$ grow at most polynomially by Taylor's formula. We may then consider $e^{i\mathcal R}$ as a part of the amplitude, which is still rapidly decreasing. We multiply it by a smooth cutoff near $\omega_*$ and integrate by parts. As $\dd\omega\simeq(h/b)\dd\mathsf t\dd\mathsf y$ and $c_\ell^2c_{\ell'}^2\simeq h^{-1}$, we get
\[
 \bigl|\langle P_{\nu\mu},P_{\nu'\mu'}\rangle_{\mathrm{loc}}\bigr|
 \le\frac{C_N}b\Bigl(1+\frac{|a_{\nu'}|+|a_{\mu'}|}{\sqrt h}
 +\frac{|\xi|}{b\sqrt h}+\frac{|\eta|}{\sqrt h}\Bigr)^{-N}.
\]

We are left with the integral in $\nu'$ and $\mu'$. If $|a_{\nu'}|$ or $|a_{\mu'}|$ is larger than $\epsilon_3b$, where $\epsilon_3$ is a small constant, we take $N=4$. As $|A\times B|\lesssim b^4$, we get $O(b^4b^{-1}(\sqrt h/b)^4)=O(h^2/b)$. Suppose now that both are smaller, and fix them. Since $A$ and $B$ are separated and $\epsilon_3$ is small, we have $|\theta_{\nu'}-\theta_{\mu'}|\simeq b$. We take $(\xi,\eta)$ as variables in the place of these two angles. By the formula for the gradient, $(\xi,\eta)$ determines the sum of two vectors of given lengths, comparable to one, and there are at most two such pairs of vectors, because two circles with distinct centres meet in at most two points. Here the centres are distinct, as the sum of the two vectors is not zero. The absolute value of the Jacobian is comparable to $|\sin(\theta_{\nu'}-\theta_{\mu'})|\simeq b$. When we integrate in $\xi,\eta,a_{\nu'},a_{\mu'}$ we get
\[
 O(b^{-2}\cdot b\sqrt h\cdot(\sqrt h)^3)=O(h^2/b),
\]
where one factor $b^{-1}$ comes from the Jacobian and the other one from the bound on the scalar product. By parity the contribution near $-\omega_*$ is the same. Since $D_\ell D_{\ell'}\lesssim h^{-2}$, this proves~\eqref{eq:schur-S2}.\qed
\subsection{Proof of Proposition~\ref{prop:sphere} in dimension \texorpdfstring{$n\ge4$}{n>=4}}\label{sec:sphere-n}
Here $s=q<2$ and we use Proposition~\ref{prop:bilinear}. We work in the chart of the sphere
\begin{equation}\label{eq:chart}
 \omega(t,z)=\frac{(1,t,bz)}{|(1,t,bz)|},\qquad(t,z)\in\R\times\R^d,\qquad \dd\omega=|(1,t,bz)|^{-n}\,b^d\dd t\dd z,
\end{equation}
in which the great circles are straight lines: for $(a,v)\in\R^d\times\R^d$, the great circle of $\Pi_{b(a,v)}$ is the line $z=a+tv$ and we set $\varphi_0(t,z)=\arctan\bigl(t/\sqrt{1+b^2|z|^2}\bigr)$.

\begin{lemma}\label{lem:beam}
Let $C_5\ge1$. If $b_0$ is small enough, then for $\rho=h(\ell+\frac d2)\in[\frac12,2]$, $b\le b_0$, $|a|+|v|\le C_5$, $|t|\le2$ and $|z|\le4C_5$,
\begin{equation}\label{eq:beam}
 g_{\ell,\Pi_{b(a,v)}}(\omega(t,z))=c_\ell\;e^{i\rho\varphi_0(t,z)/h}\;e^{iR\psi(t,z;a,v)}\,\mathsf A(t,z;a,v),\qquad R=\frac{b^2}h,
\end{equation}
where $\psi$ and $\mathsf A$ with all their derivatives in $(t,z,a,v)$ are smooth and bounded, uniformly in $b$ and $\rho$. Moreover,
\begin{itemize}
\item[(i)] $\operatorname{Im}\psi\ge c|z-a-tv|^2$, and $\psi$ and $\partial_z\psi$ are real on the line $z=a+tv$;
\item[(ii)]
$\partial_t\psi+Q_\rho(t,z,\partial_z\psi)=0$, where $Q=Q_\rho(t,z,\eta)$ is the bounded solution of
$$
 \frac{2\rho\,Q}{\sqrt{1+b^2|z|^2}}=\eta\cdot\eta+b^2\bigl[Q^2+(z\cdot\eta-tQ)^2\bigr].
$$
Here $\eta$ varies in a fixed ball in $\mathbb C^d$ containing all the values of $\partial_z\psi$ on the above set. For $b_0$ small enough depending on this ball, $Q_\rho$ is holomorphic in $\eta$, real for real $\eta$, and $Q_\rho=\frac{\eta\cdot\eta}{2\rho}+b^2\mathsf q$ with $\mathsf q$ bounded with all its derivatives;
\item[(iii)] on the line $z=a+tv$, $\partial_\eta Q_\rho(t,z,\partial_z\psi)=v$ and $\partial_z\psi=\rho v+O(b^2)$, and we may differentiate the last relation in $(a,v)$ along the line, that is, with $z=a+tv$.
\end{itemize}
\end{lemma}

\begin{proof}
Let $M=b(a,v)$. We first compute the function $\omega\cdot\mathsf a_M$, and we find
\[
 \omega\cdot\mathsf a_M=\mathsf c\,\frac{1+\mathsf m t+b^2z\cdot(a+\mathsf m v)}{|(1,t,bz)|}.
\]
If $b_0$ is small, its real part is larger than a positive constant, and we may write $\omega\cdot\mathsf a_M=e^{i\Theta}$ with the principal branch of the logarithm. As $\ell=\frac\rho h-\frac d2$, we get~\eqref{eq:beam} with $\psi=\rho(\Theta-\varphi_0)/b^2$ and $\mathsf A=e^{-id\Theta/2}$. We still have to check that $\psi$ is bounded. The difference $\Theta-\varphi_0$ is a smooth function of $(t,z,a,v,b^2)$. If we set $b=0$ in the above formula we have $\mathsf m=i$, $\mathsf c=1$ and $\Theta=\arctan t$, which is also the value of $\varphi_0$. So the difference vanishes at $b=0$, we may divide it by $b^2$, and $\psi$ is smooth up to $b=0$.

\begingroup
\settowidth{\leftmargini}{(iii)\hspace{\labelsep}}
\begin{itemize}
\item[(i)] We have $|\omega\cdot\mathsf a_M|^2=1-\dist(\omega,\Pi_M)^2$, as in Lemma~\ref{lem:coherent}(a), and therefore
\[
 \operatorname{Im}\Theta=-\tfrac12\log\bigl(1-\dist(\omega,\Pi_M)^2\bigr)\ge\tfrac12\dist(\omega,\Pi_M)^2 .
\]
Now $\Pi_M$ is the graph of $M$ over $P_0$, so that $\dist(\omega(t,z),\Pi_M)\simeq b|z-a-tv|$, and this gives the lower bound for $\operatorname{Im}\psi$. On the line $z=a+tv$ we have $\operatorname{Im}\psi=0$. This is the minimum of $\operatorname{Im}\psi$, and its gradient vanishes too.

\item[(ii)] We start with an equation for $\Theta$. Let $\mathsf l(X)=X\cdot\mathsf a_M$ for $X\in\R^n$. This linear function satisfies $\nabla\mathsf l\cdot\nabla\mathsf l=\mathsf a_M\cdot\mathsf a_M=0$. Let $\mathsf g^{-1}$ be the inverse metric of the sphere, extended by complex bilinearity. The radial derivative of $\mathsf l$ on the unit sphere is $\mathsf l$ itself, and if we remove it we get $\mathsf g^{-1}(\dd\mathsf l,\dd\mathsf l)=-\mathsf l^2$. As $\mathsf l=e^{i\Theta}$ there, this means that $\mathsf g^{-1}(\dd\Theta,\dd\Theta)=1$.

The function $\varphi_0$ satisfies the same equation. To see this we use the coordinates $\mathsf y=(t,bz)$, in which $\mathsf g^{-1}=(1+|\mathsf y|^2)(I+\mathsf y\mathsf y^{\mathsf T})$. We find
\[
 \mathsf g^{-1}\dd\varphi_0=\frac{1+|\mathsf y|^2}{\sqrt{1+b^2|z|^2}}\,\partial_t,\qquad \mathsf g^{-1}(\dd\varphi_0,\dd\varphi_0)=1 .
\]
We substitute $\Theta=\varphi_0+\frac{b^2}\rho\psi$ in the equation for $\Theta$. The constant terms cancel, and if we divide what remains by $b^2(1+|\mathsf y|^2)/\rho^2$ we get the equation in (ii), with $Q=-\partial_t\psi$ and $\eta=\partial_z\psi$.

It remains to solve this equation for $Q$. We fix a ball which contains all the values of $\partial_z\psi$. For $b=0$ there is only one solution, $Q=\eta\cdot\eta/(2\rho)$. Since $2\rho\ge1$, we may apply the implicit function theorem, uniformly on the closure of the ball, and for small $b_0$ we get a solution which is holomorphic in $\eta$ and has the expansion in (ii). Is it equal to $-\partial_t\psi$? Any bounded solution is $\eta\cdot\eta/(2\rho)+O(b^2)$, by the equation itself, and there is only one solution so close to $\eta\cdot\eta/(2\rho)$. As $\partial_t\psi$ is bounded, the answer is yes. For the same reason $Q_\rho$ is real if $\eta$ is real, since its complex conjugate is then another bounded solution.

\item[(iii)] If we differentiate the equation $\partial_t\psi+Q_\rho(t,z,\partial_z\psi)=0$ in $z$, we get
\[
 (\partial_t+v\cdot\partial_z)\partial_z\psi
 =-\partial_zQ_\rho+\partial_z^2\psi\,(v-\partial_\eta Q_\rho).
\]
On the line $z=a+tv$ almost everything is real. By (i) $\partial_z\psi$ is real there, and the left side is its derivative along the line. The derivatives of $Q_\rho$ are real by (ii), as we take them at a real $\eta$. The imaginary part of the equation is then $(\operatorname{Im}\partial_z^2\psi)(v-\partial_\eta Q_\rho)=0$. But the lower bound in (i) tells us that the matrix $\operatorname{Im}\partial_z^2\psi$ is positive definite, and we get $\partial_\eta Q_\rho=v$. With the expansion in (ii) this gives $\partial_z\psi=\rho v+O(b^2)$. We may differentiate this in $(a,v)$, with $z=a+tv$, because $\psi$ is a smooth function of $(t,z,a,v,b^2)$.\qedhere
\end{itemize}
\endgroup
\end{proof}
\subsubsection{Reductions}
Let $A=\{\Pi_{b(a,v)}:(a,v)\in\mathcal A\}$ and $B=\{\Pi_{b(a,v)}:(a,v)\in\mathcal B\}$. Here $\mathcal A,\mathcal B\subset\overline{B(0,C_4)}$ have diameters at most $\epsilon_2$, and they contain points $(a_A,v_A)$, $(a_B,v_B)$ with $|a_A-a_B|+|v_A-v_B|\ge c_4$.
We first show that the contribution of points away from
all the great circles under consideration is negligible. Let $C_5=16C_4+6$. If $|\omega''|\ge\frac12C_5b$, then $\dist(\omega,\Pi)\ge\frac12|\omega''|$ for all $\Pi\in A\cup B$, and by Lemma~\ref{lem:blocks} the norm of $|Y_A|_{\lt}|Y_B|_{\lt}$ on this region is at most
\[
 C\Bigl(\frac bh\Bigr)^d\Bigl(\int_{|\omega''|\ge C_5b/2}e^{-q|\omega''|^2/(32h)}\dd\omega''\Bigr)^{1/q}\E_A\E_B\le C\,C_q(b)\,R^{\frac{d+2}{2q}}e^{-cR}\,\E_A\E_B\,.
\]
Let $\mathcal C_0=\{|t|\le1,\ |z|\le C_5\}$.
The rest of the sphere is covered by $\omega(\mathcal C_0)$ and its images under the rotations of $P_0$ of angles $\frac\pi2,\pi,\frac{3\pi}2$.
Since a rotation $O$ of $P_0$ maps $\Pi_M$ to
$\Pi_{MO^{-1}}$, preserving distances in the $M$ coordinates,
it suffices by rotational invariance to work on
$\omega(\mathcal C_0)$, whose measure is $O(b^d)$. Suppose first that $|v_A-v_B|<\frac14c_4$.
In this case the lines $z=a_A+tv_A$ and $z=a_B+tv_B$ do not meet over $|t|\le1$, as $|(a_A+tv_A)-(a_B+tv_B)|\ge\frac12c_4$ there. If $\epsilon_2$ is small, a point of $\omega(\mathcal C_0)$ is then at distance at least $cb$ from all the planes of $A$, or from all those of $B$, and Lemma~\ref{lem:blocks} bounds the norm on $\omega(\mathcal C_0)$ by $C(b/h)^db^{d/q}e^{-cR}\E_A\E_B=C\,C_q(b)R^{\frac{d+1}q}e^{-cR}\E_A\E_B$. From now on we assume that $|v_A-v_B|\ge\frac14c_4$.

\subsubsection{The waves}
Let $C_0=\max(2C_4,4/c_4)$, let $\epsilon\le\epsilon_0(d,C_0)$ be as in Proposition~\ref{prop:bilinear}, and take $\epsilon_2\le\epsilon$, small enough also for the preceding separation of the lines. We fix $\beta_0\in C_c^\infty((-2,2))$ equal to one on $[-1,1]$, $\beta\in C_c^\infty(B(0,1))$ equal to one on $B(0,\frac12)$, and $\chi_1,\chi_2\in C_c^\infty(\R^{2d})$ with $\chi_1=1$ on $\mathcal A$ and $\chi_2=1$ on $\mathcal B$, obtained by translating the same cutoff, equal to one on the ball of radius $\epsilon$ and supported in the ball of radius $\frac32\epsilon$, to $(a_A,v_A)$ and $(a_B,v_B)$, respectively. For $k\in\mathcal K$, $i\in\{1,2\}$ and $f\in L^2(\R^{2d})$ let, with $(t,z)=(T,Z)/R$,
\begin{equation}\label{eq:U-sphere}
 U_k^if(T,Z)=R^{d/4}\int e^{iR\psi_k(t,z;a,v)}\,\mathfrak a_k^i(t,z;a,v)\,f(a,v)\dd a\dd v,\qquad
 \mathfrak a_k^i=\beta_0(t)\,\beta(z-a-tv)\,\mathsf A_k\,J^{1/2}\chi_i,
\end{equation}
where $\psi_k$ and $\mathsf A_k$ are the functions of Lemma~\ref{lem:beam} for $\ell=\ell_k$, and $J$ is taken at $M=b(a,v)$.
Since $\dd\Pi=J\,b^{2d}\dd a\dd v$,~\eqref{eq:beam} gives, for $(t,z)\in\mathcal C_0$,
\[
 Y_{k,A}(\omega(t,z))=\varsigma_k\Bigl(\frac bh\Bigr)^{d/2}e^{i\rho_k\varphi_0/h}\,\bigl(U_k^1f_k+W_k\bigr)(Rt,Rz),\qquad
 f_k=b^dJ^{1/2}\,T_{\ell_k}Y_k(\Pi_{b(a,v)})\,\mathbf 1_{\mathcal A},
\]
where $\varsigma_k=c_{\ell_k}D_{\ell_k}^{1/2}h^{3d/4}\le C$, $\sum_k\|f_k\|^2=\E_A^2$, and $W_k$ is defined as $U_k^1f_k$ with $1-\beta$ in the place of $\beta$; by Lemma~\ref{lem:beam}(i), $|W|_{\lt}\le CR^{d/4}e^{-cR}\E_A$.
We use the same notation with primes for $B$ and $U_k^2$. Now $\dd\omega\le b^dR^{-(1+d)}\dd T\dd Z$, $(b/h)^d(b^dR^{-(1+d)})^{1/q}=C_q(b)$, and the image of $\mathcal C_0$ has volume $O(R^{1+d})$ in the variables $(T,Z)$. Hence the first bound in~\eqref{eq:sphere} follows from the inequality $|U^if|_{\lt}\le C\|f\|$, which is part of \emph{(W1)}, and from
\[
 \bigl\||U^1f|_{\lt}\,|U^2f'|_{\lt}\bigr\|_{L^q(\R^{1+d})}\le C\|f\|\,\|f'\| .
\]
This is Proposition~\ref{prop:bilinear}, which applies by the following lemma.

\begin{lemma}\label{lem:sphere-waves}
If $b_0$ is small and $R_0$ large, after the normalisation following the proof of Proposition~\ref{prop:bilinear} the families $(U_k^i)_{k\in\mathcal K}$, $i=1,2$, satisfy~\eqref{eq:freq} and \emph{(W1)--(W4)}, with $2R$ in the place of $R$, $v_1=v_A$, $v_2=v_B$, $\varrho_k=\rho_k$ and
\[
 p_k(c,w)=\partial_{(t,z)}\psi_k\bigl(t_c,z_c;z_c-t_cw,w\bigr)=\bigl(-Q_{\rho_k}(t_c,z_c,\eta),\eta\bigr),\qquad \eta=\partial_z\psi_k\bigl(t_c,z_c;z_c-t_cw,w\bigr),
\]
where $(t_c,z_c)=c/R$ belongs to a fixed compact neighbourhood $\mathcal Q$ of the supports of the amplitudes. For $c/R\notin\mathcal Q$, in which case $U_k^if$ vanishes on $c+[-r,r]^{1+d}$ for $1\le r\le 2\sqrt R$, we put $p_k(c,w)=(-\frac12\rho_k|w|^2,\rho_kw)$. The constants do not depend on $h$, $b$, $k$ or on the number of elements of $\mathcal K$.
\end{lemma}
\begin{proof}
We begin with the choice of $\mathcal Q$. On the supports of the amplitudes, $t$ belongs to a compact subinterval of $(-2,2)$, $|a|,|v|\le C_4+2\epsilon$ and $|z|\le 3(C_4+2\epsilon)+1$. Hence the parameters $(z-tw,w)$ satisfy $|z-tw|+|w|<C_5$ for $|w-v_i|\le4\epsilon$. There is some room in these inequalities, and we may take a compact convex neighbourhood $\mathcal Q$ of the supports in $(t,z)$ such that, for $|w-v_i|\le4\epsilon$, we still have $|t|<2$, $|z|<4C_5$ and $|z-tw|+|w|<C_5$ on a slightly larger open convex neighbourhood. As $r/R\le2/\sqrt R$, every rescaled cube which meets these supports lies in $\mathcal Q$ if $R_0$ is large enough.

We drop the indices $k$ and $i$ and write $\eta(t,z,v)=\partial_z\psi(t,z;z-tv,v)$. We get~\eqref{eq:freq} from Lemma~\ref{lem:beam}(iii) at $(t_c,z_c,w)$, which gives $\partial_w\eta=\rho I+O(b^2)$ and $\partial_w[Q_\rho(t_c,z_c,\eta)]=(\partial_w\eta)^{\mathsf T}w$. We now turn to the bound in $L^\infty$ of \emph{(W1)}. By Lemma~\ref{lem:beam}(i), $|e^{iR\psi}|\le e^{-cR|z-a-tv|^2}$, and if we integrate the square of this Gaussian in $a$ we get $O(R^{-d/2})$. The bound follows by Cauchy--Schwarz, with a uniform constant. Next, we write the kernel of $UU^*$,
\[
 K(X,X')=R^{d/2}\int e^{iR[\psi(t,z;a,v)-\overline{\psi(t',z';a,v)}]}\,\mathfrak a(t,z;a,v)\,\overline{\mathfrak a(t',z';a,v)}\dd a\dd v .
\]
When we substitute $a=z-tv+y/\sqrt R$ the factor $R^{d/2}$ disappears, and the integrand is bounded by $C\exp(-c|y|^2-c|y+(Z-Z'-(T-T')v)/\sqrt R|^2)$. In particular $|K|\le C$. If moreover the assumption of \emph{(W2)} holds, then $|K|\le Ce^{-c_\varsigma\dXX^2/R}$, where $\dXX=|X-X'|$.

\emph{The phase.} Let $\Phi(v)=R\operatorname{Re}[\psi(t,z;z-tv,v)-\psi(t',z';z-tv,v)]$. We use Taylor's formula at $(t,z)$. At this point the differential of $\psi(\cdot\,;z-tv,v)$ is $(-Q_\rho(t,z,\eta),\eta)$ with $\eta=\eta(t,z,v)$, and with Lemma~\ref{lem:beam}(iii) we get
\begin{equation}\label{eq:H}
 \Phi(v)=(Z-Z')\cdot\eta-(T-T')\,Q_\rho(t,z,\eta)+O(\dXX^2/R),\qquad \partial_v\Phi=(\partial_v\eta)^{\mathsf T}\bigl[Z-Z'-(T-T')v\bigr]+O(\dXX^2/R),
\end{equation}
where the remainders are $O(\dXX^2/R)$ with all their derivatives in $v$. Let us factor out $e^{i\Phi(v)}$ in the integrand. We claim that the derivatives of order $j$ in $v$ of what remains are bounded by
$$
 C_j(1+|y|)^{2j}(1+\dXX/\sqrt R)^j
 \exp\Bigl(-c|y|^2-c\Bigl|y+\frac{Z-Z'-(T-T')v}{\sqrt R}\Bigr|^2\Bigr).
$$
For the real part of the phase, notice that if we move $a$ from $z-tv$ to $z-tv+y/\sqrt R$ we change the real part of $R[\psi(t,z;a,v)-\psi(t',z';a,v)]$ by $O(\dXX|y|/\sqrt R)$, with its derivatives in $v$.
For the imaginary part we use Taylor's formula on the line: $R\operatorname{Im}\psi$ is a quadratic form with smooth coefficients in $\sqrt R(z-a-tv)$. This vector is $-y$ at the first point and $-y-(Z-Z'-(T-T')v)/\sqrt R$ at the second. Each derivative of the latter is bounded by $\dXX/\sqrt R$, and the powers of the two vectors are absorbed in the Gaussians, with a smaller $c$.

\emph{(W2) and (W1).} We have $|K|\le C$, which is all we need for $\dXX\le1$. Let us now make the assumption of \emph{(W2)}. If $1\le\dXX\le c_1R$ with $c_1$ small enough depending on $\varsigma$, then $|\partial_v\Phi|\ge c_\varsigma\dXX$ by~\eqref{eq:H}. We may integrate by parts in $v$ as many times as we wish, and as $\dXX\lesssim R$ on the supports we get $|K|\le C_N(\dXX^{-1}+R^{-1/2})^N\le C'_N\dXX^{-N/2}$. If $\dXX\ge c_1R$ the Gaussian bound is good enough. This proves \emph{(W2)}.
For $T=T'$ we have thus $|K|\le C_N(1+|Z-Z'|)^{-N}$, and Schur's test gives the bound in $L^2$ of \emph{(W1)}.

\emph{(W3).} Let $c,c',r,w$ be as in \emph{(W3)}, and let $L=r^2$, $X=c+ru$, $X'=c'+ru'$. If one of the two cubes does not meet the support of the amplitude, the kernel vanishes and we just take $B=0$. Suppose now that both of them do. Then $c/R,c'/R\in\mathcal Q$. We expect $\Phi$ to be stationary at the velocity $v_0=(Z-Z')/(T-T')$, which is not quite $w$. But if $r_\vartheta$ is large enough,
$$
 \tfrac12\vartheta L\le |T-T'|\le 3L,\qquad
 |v_0-w|\le C_\vartheta/r\le\epsilon,\qquad
 \dXX\le C|T-T'| .
$$
Notice that in the last inequality $C$ does not depend on $\vartheta$, because $v_0$ is bounded independently of $\vartheta$.
We now set $V=r(v-v_0)$. Since $\dd v=r^{-d}\dd V$, we already have the factor $r^{-d}$ of \emph{(W3)}, and we need a bound for the integral in $y,V$ which does not depend on $r$. If $L$ is small compared with $R$ we use the oscillations of $e^{i\Phi}$. If $L$ is comparable to $R$ the Gaussians are enough.

Why is $\Phi$ stationary at $v_0$? The two points $(t,z)$ and $(t',z')$ belong to the same line of velocity $v_0$, that is, $z-tv_0=z'-t'v_0$. If we differentiate the eikonal equation of Lemma~\ref{lem:beam}(ii) in $a,v$, we get $(\partial_t+\partial_\eta Q_\rho\cdot\partial_z)\partial_{a,v}\psi=0$, and on this line $\partial_\eta Q_\rho=v_0$ by part (iii) of the lemma. Hence $\partial_{a,v}\psi$ takes the same value at the two points. In the definition of $\Phi$ we have $a=z-tv$, which also depends on $v$, but as the derivatives in $a$ and in $v$ both cancel we get $\partial_v\Phi(v_0)=0$.

For the second derivatives we use~\eqref{eq:H}, and we recall that $\partial_v\eta=\rho I+O(b^2)$ and $\partial_v^2\eta=O(b^2)$. On the segment from $v_0$ to $v$ we find
\[
 \partial_v^2\Phi=-(T-T')\rho I+
 O\Bigl(b^2|T-T'|+\frac{|T-T'|^2}R\Bigr)\,.
\]
Notice that $\vartheta$ does not appear here. If $b_0$ is small and if $L\le c_2R$ with a small $c_2>0$, the error is at most $\rho|T-T'|/2$, and neither $b_0$ nor $c_2$ depends on $\vartheta$. We integrate along the segment and get $|\partial_v\Phi|\gtrsim|T-T'||v-v_0|$, which means that $|\partial_V\Phi|\gtrsim_\vartheta|V|$. The derivatives of $\Phi$ in $V$ of order at least two are bounded. The amplitude is $O(e^{-c|y|^2})$ with all its derivatives in $V$: this is the estimate following~\eqref{eq:H}, where now $\dXX/(r\sqrt R)\lesssim r/\sqrt R\le2$.

We can now bound $K(X,X')$ for $L\le c_2R$. The region $|V|\le1$ contributes $O(r^{-d})$. If $|V|\simeq\mathsf M$ with $\mathsf M\ge1$ dyadic, we integrate by parts $N>d$ times in $V$ and get $O_{N,\vartheta}(r^{-d}\mathsf M^{d-N})$, and we sum over $\mathsf M$.

Suppose now that $L\ge c_2R$. Then $|T-T'|/(r\sqrt R)\gtrsim_\vartheta1$, and the product of the two Gaussians is
\[
 e^{-c|y|^2-c|y-(T-T')V/(r\sqrt R)|^2}
 \le e^{-c'|y|^2-c_\vartheta|V|^2}.
\]
We integrate in $y$ and $V$, and in both cases we have $|K|\lesssim_\vartheta r^{-d}$.

We also need the derivatives of $B$ in $u$ and $u'$. After we have removed the exponential in \emph{(W3)}, what do we get when we differentiate under the integral sign? We only get factors bounded by powers of $1+|y|+|V|$, and the same is true of their derivatives in $V$ for fixed $y$. Each derivative which falls on $\mathfrak a$ gives a factor $O(r/R)$, and we only have to consider the phase. Let us first fix $(a,v)$. The first derivative in $u$ of the remaining phase is $r(\partial_{(t,z)}\psi(t,z;a,v)-p(c,w))$. We compare the two frequencies in three steps: we replace $a$ by $z-tv$, then $X/R$ by $c/R$, and then $v$ by $w$. For the first two steps Taylor's formula gives
\[
 r\bigl(\partial_{(t,z)}\psi(t,z;a,v)-p(c,v)\bigr)
 =\frac r{\sqrt R}\,\mathsf C_1\cdot\sqrt R\,(z-a-tv)
 +\frac{r^2}R\,\mathsf C_2\cdot u\,,
\]
where the coefficients $\mathsf C_1(t,z,a,v)$ and $\mathsf C_2(X/R,c/R,v)$ are smooth, with uniformly bounded derivatives. For the last one we have $r|p(c,v)-p(c,w)|\lesssim r|v-w|\le|V|+C_\vartheta$. At $X'$ we argue in the same way. Now
\[
 r(z-a-tv)=-\frac r{\sqrt R}y,\qquad
 r(z'-a-t'v)=-\frac r{\sqrt R}y+(t-t')V,
\]
and the first derivatives of the remaining phase in $u$ and in $u'$ are $O_\vartheta(1+|y|+|V|)$. If we differentiate $j\ge2$ times in $u,u'$ we do not need any cancellation: the derivatives of $\psi$ are bounded, and we get $O_j(r^j/R^{j-1})=O_j(1)$. For fixed $y$, both $a$ and $v$ are affine in $V$, with derivatives $O(1/r)$, and all these bounds remain true after differentiation in $V$. So we have the same integral as for $K$, with such factors in the amplitude. The Gaussian in $y$ takes care of the powers of $|y|$. The powers of $|V|$ require more integrations by parts if $L\le c_2R$, and are absorbed by the Gaussian decay in $V$ if $L\ge c_2R$. This proves \emph{(W3)}.

\emph{(W4).} Let $\chi\in C_c^\infty((-1,1)^{1+d})$ be equal to one on $[-\frac12,\frac12]^{1+d}$, and let $\mathcal C$, $H$ be as in \emph{(W4)}. By Lemma~\ref{lem:local} we have $\sum_c\|\chi_cU_jg_j\|_2^2\lesssim H\|g_j\|^2$. It remains to include the weight $r\dist(\Xi,\Sigma_{j,c})$, for $c/R\in\mathcal Q$, as $\chi_cU_jg_j=0$ otherwise. If the weight were $r(\Xi-p(c,v))$, we would differentiate~\eqref{eq:U-sphere} in $X$ and find $r(\partial_{(t,z)}\psi-p(c,v))$, which we already know from the proof of \emph{(W3)}. So we want to factor out $\Xi-p(c,v)$.

Let $E_s=\eta(c/R,\overline{B(v_i,s\epsilon)})$: then $\Sigma_{j,c}$ is the graph of $-Q_\rho(c/R,\cdot)$ over $E_3$. Since $\partial_v\eta=\rho I+O(b^2)$, we can find $\beta_*$ smooth, with values in $[0,1]$, equal to one on $E_2$ and supported in $E_3$, whose derivatives are bounded uniformly in $c,j,b$. Then, if we extend $\beta_*Q_\rho$ by zero,
\[
 \dist(\Xi,\Sigma_{j,c})\lesssim|\mathsf m_1|+|\mathsf m_2|,\qquad \mathsf m_1=\Xi_T+\beta_*(\Xi_Z)Q_\rho(c/R,\Xi_Z),\quad \mathsf m_2=(1-\beta_*(\Xi_Z))\langle\Xi_Z\rangle .
\]
Indeed, if $\Xi_Z\in E_3$ the distance is at most $|\Xi_T+Q_\rho(c/R,\Xi_Z)|$, and this is $|\mathsf m_1|+O(\mathsf m_2)$. If $\Xi_Z\notin E_3$, the right side is larger than a constant times $1+|\Xi|$.

We have bounded the distance by the sum of the moduli of two smooth functions, which both vanish at $p(c,v)$ for $v\in\supp\chi_i$, as $\eta(c/R,v)\in E_2$. If $\mathsf m$ is one of them, we may write $\mathsf m(\Xi)=\mathsf b(\Xi,v)\cdot(\Xi-p(c,v))$, where $\mathsf b$ is the average of $\nabla\mathsf m$, which is bounded with all its derivatives, on the segment from $p(c,v)$ to $\Xi$. All the derivatives of $\mathsf b$ in $v$ are bounded, uniformly in $\Xi,c,j$. We multiply $\mathsf b$ by a smooth function of $v$ supported in $|v-v_i|<2\epsilon$ and equal to one on $\supp\chi_i$, and we expand it in a Fourier series in $v$. The coefficients are Fourier multipliers bounded by $C_N(1+|\kappa|)^{-N}$, and we have to replace $g_j$ by $e^{i\kappa\cdot v}g_j$, which has the same norm and does not depend on $c$.

What happens when we apply $r(D_X-p(c,v))$, with $D_X=-i\partial_X$, to $\chi_ce^{iR\psi}\mathfrak a$? If we differentiate $\chi_c$ we get $O(1)$, and if we differentiate $\mathfrak a$ we get $O(r/R)$. From the exponential we get
\[
 r(\partial_{(t,z)}\psi-p(c,v))=\frac r{\sqrt R}\,\mathsf C_1\cdot\sqrt R(z-a-tv)+\frac{r^2}R\,\mathsf C_2\cdot\frac{X-c}r ,\qquad r\le2\sqrt R .
\]
The first term does not depend on $c$. In the kernel, $\sqrt R(z-a-tv)$ and its derivatives are absorbed by the Gaussians, see the estimate after~\eqref{eq:H}. The second term is bounded, but $\mathsf C_2=\mathsf C_2(X/R,c/R,v)$ and Lemma~\ref{lem:local} is for one operator. After multiplication by a smooth function of $c/R$ equal to one on $\mathcal Q$, we have again a Fourier series
\[
 \mathsf C_2(X/R,c/R,v)=\sum_{\kappa'}e^{i\kappa'\cdot c/R}\,\mathsf C_{2,\kappa'}(X/R,v),\qquad c/R\in\mathcal Q,
\]
and $\mathsf C_{2,\kappa'}$ is $O_N((1+|\kappa'|)^{-N})$ with its derivatives. The functions $e^{i\kappa'\cdot c/R}\chi_c(X)(X-c)/r$ are bounded and supported in the same cube as $\chi_c$.

We now use Lemma~\ref{lem:local} for each term. The terms where we differentiate $\chi_c$ or $\mathfrak a$, and the term with $\mathsf C_1$, do not involve $\kappa'$, and their norms in $\lt(\mathcal C;L^2)$ are at most $C_N(1+|\kappa|)^{-N}\sqrt H\|g_j\|$. For the term with $\mathsf C_2$ and each $\kappa,\kappa'$ we have \emph{(W1)} and \emph{(W2)} for the new amplitudes, with constants $O_N((1+|\kappa'|)^{-N})$ which do not depend on $j$, and the norm of this term in $\lt(\mathcal C;L^2)$ is at most $C_N(1+|\kappa|)^{-N}(1+|\kappa'|)^{-N}\sqrt H\|g_j\|$. We take $N>d+1$, sum over $\kappa,\kappa'$ with the triangle inequality, and then sum the squares over $j$. This proves \emph{(W4)}.
\end{proof}
\section{Proof of the theorems for the ball}\label{sec:ball-proof}

Let $u_\gamma$ be given by~\eqref{eq:cell-ball}, with $k$ in the set $\mathcal K_\gamma$ of Proposition~\ref{prop:profiles}. By~\eqref{eq:interior} it suffices to bound $u_\gamma$ in the layer $0<x<x_0$, where $|u_\gamma|\le C|U|$ and the volume element is at most $\dd x\dd\omega$, with
\[
 U=\sum_{k\in\mathcal K_\gamma}v_k(x)\,Y_k(\omega),\qquad U_A=\sum_{k\in\mathcal K_\gamma}v_k(x)\,Y_{k,A}(\omega)\quad(A\subset\mathbb G).
\]
Thus $U=U_{\mathbb G}$ and $\E_{\mathbb G}=\E_\gamma$. Since $\rho_k=\tau_k(1+\alpha_k)^{-1/2}\in[\frac12,2]$, the notation and the results of Section~\ref{sec:sphere} apply to the family $(Y_k)_{k\in\mathcal K_\gamma}$.

\begin{prop}\label{prop:pair-ball}
Let $C_4\ge1$, $c_4>0$, and let $\epsilon_2$ be given by Proposition~\ref{prop:sphere}. If $b_0$, $\gamma_0$ and $h_0$ are small enough, then for every dyadic $b\in[\sqrt h,b_0]$ and all sets $A,B\subset\{\Pi_M:|M|\le C_4b\}$ which satisfy the assumptions of Proposition~\ref{prop:sphere},
\begin{equation}\label{eq:pair-ball}
 \|U_AU_B\|_{L^s(\R_+\times S^{n-1})}\le C\Bigl(\frac{\G_\gamma(b^2)}\gamma\Bigr)^{1-\frac1s}C_s(b)\,\E_A\E_B,\qquad
 \|U_AU_B\|_{L^\infty}\le C\,\frac{\lgam}\gamma\Bigl(\frac bh\Bigr)^d\E_A\E_B .
\end{equation}
\end{prop}
\begin{proof}
The second bound follows from the Cauchy--Schwarz inequality in $k$, from the first bound in~\eqref{eq:ball-gram} and from Lemma~\ref{lem:blocks}. For the first one we write $U_AU_B=\sum_{i,i'\ge0}U_A^{(i)}U_B^{(i')}$, where $U_A^{(i)}=\sum_kv_kY_{k,A}^{(i)}$ is defined with the azimuthal blocks of Section~\ref{sec:sphere}. We fix $i,i'$, let $i_*=\max(i,i')$, and denote by $K=2^{i_*}C_7R$ the upper bound for $j$ in these two blocks. We would like to apply Lemma~\ref{lem:twonorms} on $\mathbb T\times\mathcal Z=\R/2\pi\Z\times\{|\omega''|<1\}$, in the coordinates $(\sigma,\omega'')$ of the sphere, with $\chi=1$ and $W=hK\ge h$. For both families we take the profiles $(v_k)_{k\in\mathcal K_\gamma}$ with the parameters $\rho_k$, and for the tangential factors the functions $Y_{k,A}^{(i)}$ and $Y_{l,B}^{(i')}$. Let us check the assumptions. The profiles have bounded synthesis by Proposition~\ref{prop:profiles}(b), and~\eqref{eq:G-hyp} holds with $\mathsf G=C\G_\gamma(hK)/\gamma$ by~\eqref{eq:ball-gram}. The azimuthal frequencies of $Y_{k,A}^{(i)}$ lie in $[\ell_k-K,\ell_k]$. Because $\frac{\rho_k}h=\ell_k+\frac d2$, this interval is contained in $\frac{\rho_k}h+[-\frac{C_0W}h,\frac{C_0W}h]$ for $C_0=1+\frac d2$. Since $hK=2^{i_*}C_7b^2$, we have $\G_\gamma(hK)\le(2^{i_*}C_7)^{1/2}\G_\gamma(b^2)$. The lemma and the second bound in~\eqref{eq:sphere} then give
\begin{align*}
 \bigl\|U_A^{(i)}U_B^{(i')}\bigr\|_{L^s(\R_+\times S^{n-1})}&\le C\Bigl(\frac{\G_\gamma(hK)}\gamma\Bigr)^{1-\frac1s}\bigl\||Y_A^{(i)}|_{\lt}|Y_B^{(i')}|_{\lt}\bigr\|_{L^s(S^{n-1})}\\
 &\le C\Bigl(\frac{\G_\gamma(b^2)}\gamma\Bigr)^{1-\frac1s}2^{i_*}\delta_{i_*}^{1/2}\,C_s(b)\,\E_A\E_B .
\end{align*}
There are $2i_*+1$ pairs $(i,i')$ with a given $i_*$, and $R\ge1$, so the sum over $(i,i')$ converges.
\end{proof}

Thus the exponential decay for $i_*\ge1$ allows us to retain the factor $\G_\gamma(b^2)^{1-1/s}$ of the term $i=i'=0$.

\begin{proof}[Proof of Theorem~\ref{th:cells} for the ball]
Let $Q_0=[-\frac{b_0}2,\frac{b_0}2)^{2d}$, with $b_0$ dyadic
and sufficiently small. Since finitely many rotated copies of
$\{\Pi_M:M\in Q_0\}$ cover $\mathbb G$, a partition of $\mathbb G$
subordinate to this covering and rotation invariance reduce
the proof to showing that
\begin{equation}\label{eq:ball-goal}
 \|U_{A_0}\|_{L^p((0,x_0)\times S^{n-1})}
 \le Ch^{-\sigma_n}w_n(\gamma)\,\E_{A_0}
 \qquad\text{for }A_0\subset\{\Pi_M:M\in Q_0\}.
\end{equation}
We apply Lemma~\ref{lem:sum} with
$\mathcal X=(0,x_0)\times S^{n-1}$ and $D=2d$, writing
$U_A$ and $\E_A$ for the contributions of the planes
$\Pi_M\in A_0$ with $M\in A\subset Q_0$.

Since $\operatorname{diam}(A\cup B)\le4\sqrt{2d}\,b$ for an
admissible pair of nonempty sets, rotating one plane to $P_0$
brings all the others within $O(b)$ of $P_0$. We choose $M_0\in A$
and a rotation $\mathsf R(M_0)$ depending smoothly on $M_0$,
with $\mathsf R(M_0)\Pi_{M_0}=P_0$ and $\mathsf R(0)=I$; the coordinate change $\mathsf R(M_0)\Pi_M=\Pi_{\Xi(M)}$
is uniformly bi-Lipschitz on $Q_0$ since $D\Xi=I+O(b_0)$.
Hence $|\Xi(M)|\le C_4b$ on $A\cup B$, and the images are
at distance at least $c_4b$ unless $b<2\sqrt h$, when no
separation is required, and both constants depend only on $d$.

With $\epsilon_2$ now fixed by Proposition~\ref{prop:sphere},
we take $\epsilon_1$ small enough that both images have
diameter at most $\epsilon_2b$. For $b_0$ sufficiently small
and $2\sqrt{h_0}\le b_0$, Proposition~\ref{prop:pair-ball}
together with rotation invariance gives~\eqref{eq:pair-s}
at every scale, hence~\eqref{eq:pair}.
Lemma~\ref{lem:sum} now yields~\eqref{eq:ball-goal},
concluding the proof.
\end{proof}

\begin{proof}[Proof of Theorem~\ref{th:main} for the ball]
For the glancing modes the estimate follows from
Theorem~\ref{th:cells} by orthogonality and Cauchy--Schwarz,
as explained after~\eqref{eq:weights}.

For the remaining modes we extend the eigenfunctions across
the boundary, and to control this extension we first estimate
the normal derivative of a sum $u$ of eigenfunctions with
$\tau_k\in I$ and $\alpha_k>\alpha_{\max}$.
We easily have
$\|(P_h-1)u\|_2\lesssim h\|u\|_2$, and setting
$A=r\partial_r+n/2$, we have $[P_h,A]=2P_h$; Green's formula gives
$$
 \|h\partial_\nu u\|_{L^2(\partial B^n)}^2
 =2\langle P_hu,u\rangle-2\operatorname{Re}\langle Au,(P_h-1)u\rangle
 \lesssim\|u\|_2^2\,,
$$
since $\|h\nabla u\|_2\lesssim\|u\|_2$. We write $h\partial_\nu u=\sum_\ell F_\ell$ in spherical harmonics, and for each degree which occurs in this sum, $\rho_\ell=h(\ell+d/2)\le(1+h)(1+\alpha_{\max})^{-1/2}\le1-c$, where we use that $\alpha_k>\alpha_{\max}$. We then extend $u$ to $-1<x<0$ by
$$
 \chi(x)e^{dx/2}\sum_\ell w_\ell(x)F_\ell(\omega),\qquad
 -h^2w_\ell''=(e^{-2x}-\rho_\ell^2)w_\ell,\quad w_\ell(0)=0,\quad hw_\ell'(0)=-1,
$$
where $\chi\in C^\infty_0((-1,1))$ is equal to one near zero, and by zero for $x\le-1$.
Since $e^{-2x}-\rho_\ell^2\ge c$, the identity
$$
 \partial_x\bigl(|hw_\ell'|^2+(e^{-2x}-\rho_\ell^2)|w_\ell|^2\bigr)=-2e^{-2x}|w_\ell|^2
$$
and Gronwall's inequality, applied backwards from $x=0$, yield $|w_\ell|+|hw_\ell'|\lesssim1$ on $[-1,0]$. By our choice of $w_\ell$, both $u$ and its normal derivative agree across the boundary and by~\eqref{eq:radial} with $\tau=1$, the only terms which remain outside the ball are those where a derivative falls on $\chi$. Hence by orthogonality the extension $\widetilde u$ satisfies
$$
 \|\widetilde u\|_2+h^{-1}\|(-h^2\Delta-1)\widetilde u\|_2\lesssim\|u\|_2.
$$
We may now use the spectral cluster estimate without boundary~\cite{Sogge} on a flat torus containing the support of $\widetilde u$. Its exponent at $p_n$ is $n(1/2-1/p_n)-1/2=\sigma_n$, since $p_n>2(n+1)/(n-1)$. We argue as in the proof of~\eqref{eq:glob-claims} and obtain $\|u\|_{L^p(B^n)}\le Ch^{-\sigma_n}\|u\|_{L^2(B^n)}$. Together with the bound for $\Pgl(I)$, this proves~\eqref{eq:main}.
\end{proof}
\medskip
\noindent\textbf{AI use declaration.}
The authors used OpenAI's ChatGPT for checking proofs and computations, drafting and revising the manuscript, and independently verified its mathematical arguments.

\end{document}